\documentclass{article}
\usepackage{arxiv}
\usepackage[utf8]{inputenc} 
\usepackage[T1]{fontenc}    
\usepackage{hyperref}      
\usepackage{url} 
\usepackage{booktabs}      
\usepackage{amsmath,amssymb}
\allowdisplaybreaks
\usepackage{amsthm}
\usepackage{amsfonts} 
\usepackage{multirow}
\usepackage{mathtools}
\usepackage{microtype}     
\usepackage{graphicx}
\graphicspath{{Paper/Images/}{Images/}}
\usepackage{orcidlink}
\usepackage[dvipsnames]{xcolor}

\usepackage{float}         
\usepackage[font=small,labelfont=bf]{caption}
\usepackage{subcaption}
\usepackage{titlesec}
\titlespacing*{\subsection}{0pt}{10pt}{6pt}
\titlespacing*{\subsubsection}{0pt}{8pt}{4pt}

\numberwithin{equation}{section}
\newcounter{example}
\newcommand{\half}{\frac{1}{2}}
\renewcommand{\theexample}{\arabic{example}}

\newenvironment{example}[1]{%
    \refstepcounter{example}%
    \par\medskip
    \noindent\textit{\textbf{Example \theexample. #1. }}\ignorespaces
}{%
    \par\medskip
}

\newtheorem{theorem}{Theorem}[section]

\newtheoremstyle{iremark}
  {\topsep}  
  {\topsep}  
  {\upshape}  
  {0pt}       
  {\itshape}  
  {.}         
  {5pt plus 1pt minus 1pt}
  {\thmname{#1}\thmnumber{ \itshape#2}\thmnote{ (#3)}} 

\renewcommand{\arraystretch}{1.3}
\theoremstyle{iremark}

\hypersetup{
    colorlinks=true, 
    linkcolor=blue, 
    urlcolor=red, 
    citecolor=blue, 
    linktoc=all 
}

\title{A well balanced MUSCL-Hancock scheme for Shallow water equations}

\author{
Suryaraj B. \orcidlink{0009-0005-1719-8468}\\
School of Mathematics\\
Indian Institute of Science Education and Research\\
Trivandrum-695551, India\\
\texttt{surya21@iisertvm.ac.in} \\
\And
K. Sudarshan~Kumar \orcidlink{0009-0005-1186-4167} \thanks{Corresponding author} \\
School of Mathematics\\
Indian Institute of Science Education and Research\\
Trivandrum-695551, India\\
\texttt{sudarshan@iisertvm.ac.in} \\
}
\begin{document}
\maketitle
\begin{abstract}

A simple, efficient second-order finite volume scheme for the
two-dimensional shallow water equations with variable bottom topography
is proposed and analyzed. The method combines hydrostatic reconstruction
(HR) with the MUSCL-Hancock (MH) framework on Cartesian grids, requiring a single Riemann solve per
interface per time step.
The resulting MH-HR scheme is well balanced for the lake-at-rest equilibrium,
maintains non-negativity of the water depth under the prescribed
time-step restrictions, and achieves formal second-order accuracy
in smooth, strictly wet regions. The bed-slope contribution in the
Hancock predictor is discretized to preserve the lake-at-rest
equilibrium, while positivity-preserving corrections are introduced in
the reconstruction, predictor, and corrector steps.
The theoretical analysis is carried out for the two-dimensional
formulation, with the one-dimensional case following as a special case.
Numerical experiments, including lake-at-rest configurations, smooth
accuracy tests, dam-break problems with wet-dry interfaces,
oscillating lakes, solitary-wave run-up on a sloping beach, and
solitary-wave interaction with complex bathymetry, demonstrate the
accuracy and robustness of the proposed scheme. Comparisons with the standard second-order  MUSCL reconstruction with Runge-Kutta time scheme indicate comparable or better
accuracy at a reduced computational cost, making the proposed method
an efficient alternative for shallow water simulations.
\end{abstract}

\section{Introduction}

Many physical transport phenomena involving mass, momentum, and energy
are governed by systems of hyperbolic conservation laws. Among these,
the shallow water equations (SWE) play a central role in modelling
free-surface flows such as rivers, estuaries, coastal currents,
tsunami propagation, storm surges, and dam-break problems
\cite{saintvenant1871,chalfen1986,garcia2019}.
Owing to their wide range of engineering and geophysical applications
\cite{giraldo2002,akbar2013,bonev2018,qian2024},
the development of accurate, robust, and efficient numerical methods
for the SWE remains an active area of research.

One of the principal numerical challenges in solving the SWE arises
from the bed-slope source term. Standard discretizations may fail to
maintain the delicate balance between the flux gradients and the source
term, producing nonphysical oscillations even when the exact solution
is a steady equilibrium. In particular, preserving the classical
lake-at-rest solution,
\[
u=0,\qquad h+z=\mathrm{constant},
\]
requires specially designed well-balanced schemes
\cite{audusse2004,noelle2006,michel2016}. Another important
difficulty occurs in the presence of wetting and drying, where the
numerical method must preserve non-negative water depths while
accurately tracking moving shorelines. The development of robust
positivity-preserving wet--dry treatments has therefore remained an
active area of research, with significant advances in reconstruction
strategies and numerical treatments for partially flooded cells
\cite{kurganov2007,bollermann2013,liu2018,hwang2026}.

Finite volume methods are particularly well suited for solving
hyperbolic conservation laws because of their conservative formulation,
their ability to capture discontinuities through approximate
Riemann solvers, and their flexibility for problems involving complex
geometries and source terms. Consequently, they have become one of the
most widely used approaches for solving the SWE,
where conservation, stability, and robustness are of primary importance
\cite{leveque2002,toro2001, toro2009,godlewski1996}.
The development of high-resolution finite volume methods has progressed
significantly over the past several decades. Van Leer introduced the
MUSCL approach to obtain second-order spatial accuracy while
controlling spurious oscillations through nonlinear limiters
\cite{vanleer1979}. Central finite volume schemes were later proposed by
Nessyahu and Tadmor \cite{nessyahu1990} and subsequently improved by
Kurganov and Tadmor \cite{kurganov2000}. Approximate Riemann solvers,
including the Roe and HLL solvers, further established Godunov-type
finite volume methods as efficient and robust techniques for solving
hyperbolic systems of conservation laws
\cite{roe1981,hll1983,toro2009}.

Among Godunov-type finite volume methods, the MUSCL--Hancock (MH)
predictor--corrector formulation \cite{vanleer1985,toro2009} combines
MUSCL reconstruction with a Taylor-series-based half-time predictor to
achieve second-order accuracy in space and time for smooth solutions.
The method requires a single reconstruction per cell and a single
Riemann solve per interface per time step, compared with two for MUSCL
schemes employing the second-order strong stability preserving
Runge--Kutta (SSP-RK2) method \cite{gottlieb1998}. This provides a
potential computational advantage over the two-stage formulation.
Owing to its simplicity and efficiency, the MH framework
has been applied to a wide variety of hyperbolic conservation laws.
Developments include the analysis of $L^1$ stability
\cite{berthon2006}, applications to shallow water sensitivity equations
and shear shallow water models
\cite{guinot2012,chandrashekar2020}, positivity- and
bound-preserving MH schemes
\cite{waagan2009,tong2023,tong2024}, and recent extensions to
non-local conservation laws
\cite{nikhil2025MH}.

For shallow water flows over variable bathymetry, additional care is
required to balance the flux gradients and source terms.
Berm\'udez and V\'azquez introduced the concept of the C-property
\cite{bermudez1994}, while LeVeque proposed the quasi-steady
wave-propagation method for balancing source terms within Godunov-type
schemes \cite{leveque1998}. Surface-gradient reconstruction methods
\cite{zhou2001sgm,zhou2002} provide a simple treatment of bathymetry.
A major advance was the hydrostatic reconstruction (HR) technique of
Audusse \textit{et al.} \cite{audusse2004}, which preserves
lake-at-rest equilibria while maintaining non-negative water depths
under appropriate conditions. Subsequent developments include
arbitrary high-order well-balanced finite volume schemes
\cite{noelle2006}, positivity-preserving central-upwind methods
\cite{kurganov2007,liu2018}, extensions to more general steady states
\cite{michel2016}, hybrid surface-gradient and HR
strategies \cite{chen2022}, and recent robust wet-dry
reconstruction techniques \cite{hwang2026}. MH has previously been combined with the surface-gradient method for the SWE with discontinuous bed topography \cite{zhou2002}, and a well-balanced, positivity-preserving MH central-upwind scheme for the one-dimensional SWE with topography was developed by Wang \textit{et al.} \cite{wang2021mh}.
For the verification and validation of numerical methods, the SWASHES
library \cite{Delestre2013SWASHES} provides a comprehensive collection
of analytical benchmark solutions for the SWE.

In this work, we develop a well-balanced and positivity-preserving
second-order finite volume scheme for the SWE by combining the
MH predictor--corrector method with HR, hereafter referred to as
the MH--HR scheme. The bed-slope contribution within the
Hancock predictor is discretized to maintain the lake-at-rest
equilibrium, and positivity-preserving corrections are introduced
in the reconstruction, predictor, and corrector steps.
Nonlinear slope limiters are employed to suppress spurious
oscillations, while a wet-dry treatment is incorporated to handle
moving shorelines. The scheme is formulated in two dimensions using a finite volume approach on Cartesian grids, with the
one-dimensional formulation recovered as a special case. The theoretical analysis establishes the lake-at-rest
well-balanced property and positivity preservation under the
prescribed time-step restrictions, together with formal second-order
consistency in smooth, strictly wet regions.
The proposed method is assessed through a comprehensive set of
one- and two-dimensional benchmark problems, including lake-at-rest
equilibria, smooth accuracy tests, dam-break flows, oscillating lakes,
solitary-wave run-up on a sloping beach, and solitary-wave interaction
with a conical island. Comparisons with the MUSCL--SSP-RK2 formulation demonstrate
comparable or better accuracy at a reduced computational cost.

The remainder of this paper is organized as follows.
Section~\ref{sec:gov} introduces the governing shallow water equations.
Section~\ref{sec:mhhr} presents the proposed MH--HR scheme
in two dimensions.
Section~\ref{sec:theory} establishes the well-balanced and
positivity-preserving properties of the proposed scheme and examines
its formal second-order consistency.
Numerical results in one and two dimensions are presented in
Section~\ref{sec:results}.
Finally, Section~\ref{sec:conclusion} concludes the paper.
\section{Governing equations}
\label{sec:gov}
The shallow water model provides a reduced description of free-surface flows when the fluid depth is small compared with the  horizontal length scale. Under this long-wave approximation, the vertical variation of the flow is neglected and the governing equations are obtained by averaging the Navier-Stokes equations over the fluid depth. For an inviscid fluid subject to gravity and moving over a non-uniform bed, the resulting equations describe the evolution of the fluid depth and the depth-averaged horizontal velocity. In two space dimensions, these equations are represented by the Saint-Venant system \cite{saintvenant1871}:
\begin{equation}
\partial_t\mathbf{U}
+
\partial_x\mathbf{F}(\mathbf{U})
+
\partial_y\mathbf{G}(\mathbf{U})
=
\mathbf{S}(\mathbf{U},\nabla z),
\label{eq:swe-2d}
\end{equation}
where
\begin{equation}
\mathbf{U}
=
\begin{pmatrix}
h\\
hu\\
hv
\end{pmatrix},
\qquad
\mathbf{F}(\mathbf{U})
=
\begin{pmatrix}
hu\\
hu^2+\frac{1}{2}gh^2\\
huv
\end{pmatrix},
\qquad
\mathbf{G}(\mathbf{U})
=
\begin{pmatrix}
hv\\
huv\\
hv^2+\frac{1}{2}gh^2
\end{pmatrix},
\label{eq:fluxes-2d}
\end{equation}
and
\begin{equation}
\mathbf{S}(\mathbf{U},\nabla z)
=
\begin{pmatrix}
0\\
-ghz_x\\
-ghz_y
\end{pmatrix}.
\label{eq:source-2d}
\end{equation}
Here $h=h(x,y,t)\geq 0$ is the water depth,
$u$ and $v$ are the depth-averaged velocity components in
the $x$- and $y$- directions, respectively. The constant  $g$ denotes the
acceleration due to gravity. The flow is considered in a spatial domain $\Omega\subset\mathbb{R}^2$ and $z=z(x,y)$ represents the prescribed, time-independent bottom topography. The conservative variables $hu$ and $hv$ represent the discharges in the $x-$ and $y-$ directions, respectively. 

At a dry state, where $h=0,$ the momenta are taken to vanish, so that $hu=hv=0$ and hence $u=v=0.$ Accordingly, for the zero state $U=0,$ both flux vectors are taken to be zero.
The set of physically admissible states is therefore defined by
\begin{equation}
\mathcal{G}
=
\left\{
\mathbf{U}=(h,hu,hv)^T:
h\geq 0,\quad hu=hv=0 \text{ whenever } h=0
\right\}.
\label{eq:admissible-states-2d}
\end{equation}

Further, we denote the free-surface elevation  by
\[
H=h+z.
\]
An important family of stationary solutions of
\eqref{eq:swe-2d} is the lake-at-rest equilibrium. In a fully wet region, it is characterized by 
\begin{equation}
u=v=0,
\qquad
H=h+z=H_0,
\label{eq:lake-at-rest-wet-2d}
\end{equation}
where $H_0$ is constant free-surface elevation. In the presence of dry regions, the corresponding partially wet lake-at-rest equilibrium is described by 
\begin{equation}
u=v=0,
\qquad
h=\max\{H_0-z,0\},
\qquad
H=\max\{H_0,z\}.
\label{eq:lake-at-rest-2d}
\end{equation}
Thus, regions in which $z<H_0$ are wet, whereas regions satisfying $z\ge H_0$ are dry. 
In the wet regions of such equilibrium, the momentum
flux gradients and the topographic source satisfy
\begin{equation}
\partial_x\left(\frac{1}{2}gh^2\right)
=
-ghz_x,
\qquad
\partial_y\left(\frac{1}{2}gh^2\right)
=
-ghz_y.
\label{eq:hydrostatic-balance}
\end{equation}
This balance is a fundamental property of the shallow water system and plays a central role in the construction of numerical schemes for flows over non-flat bathymetry.  A numerical method is said to be \emph{well balanced} if it preserves a discrete representation of the lake-at-rest equilibrium without generating spurious numerical motion, up to round-off errors. A straightforward and independent discretization of the flux gradients and the topographic source terms generally fails to preserve this balance exactly. Even a small mismatch between these terms may generate nonphysical velocities and free-surface oscillations, particularly when the physical solution represents only a small perturbation of a steady state. The primary objective of the present work is therefore to develop a second-order well-balanced MUSCL-Hancock scheme for the shallow water system and to establish its desirable analytical properties, including well-balancedness, positivity preservation, and formal second-order consistency.

The one-dimensional shallow water equations are recovered from the
two-dimensional system by assuming that all variables are independent
of the $y$-coordinate, with
\[
v=0,
\qquad
z=z(x).
\]
The resulting system is
\begin{equation}
\partial_t
\begin{pmatrix}
h\\
hu
\end{pmatrix}
+
\partial_x
\begin{pmatrix}
hu\\
hu^2+\dfrac{1}{2}gh^2
\end{pmatrix}
=
\begin{pmatrix}
0\\
-ghz_x
\end{pmatrix}.
\label{eq:swe-1d}
\end{equation}
This one-dimensional form will also be used in the numerical experiments presented later.

\section{A MUSCL--Hancock scheme with hydrostatic reconstruction}
\label{sec:mhhr}

We now describe a second-order finite volume method combining
MUSCL reconstruction, a Hancock predictor step, and hydrostatic
reconstruction on a Cartesian mesh. The MUSCL and hydrostatic
reconstructions are performed in each coordinate direction,
while the Hancock predictor and the corrector incorporate
contributions from both directions in a single unsplit update.
The resulting method uses one numerical Riemann solver
evaluation at each cell interface during every time step.
\subsection{Spatial and temporal discretization}

Consider a uniform Cartesian mesh with cells
\[
C_{i,j}
=
[x_{i-1/2},x_{i+1/2}]
\times
[y_{j-1/2},y_{j+1/2}]
\]
of size $\Delta x\times\Delta y$, with cell centers
\[
x_i=\frac{x_{i-1/2}+x_{i+1/2}}{2},
\qquad
y_j=\frac{y_{j-1/2}+y_{j+1/2}}{2},
\]
where \[
x_{i+\half} = (i+\half) \Delta x, \quad y_{j+\half} = (j+\half) \Delta y,
\]
Let
\[
t^n=\sum_{k=0}^{n-1}\Delta t^k
\]
denote the discrete time levels. The numerical solution
$\mathbf{U}_{i,j}^n$ approximates the cell average
\begin{equation}
\mathbf{U}_{i,j}^n
\approx
\frac{1}{\Delta x\Delta y}
\int_{C_{i,j}}\mathbf{U}(x,y,t^n)\,dx\,dy.
\label{eq:cell-average}
\end{equation}
Thus,
\[
\mathbf{U}_{i,j}^n
=
\begin{pmatrix}
h_{i,j}^n\\
(hu)_{i,j}^n\\
(hv)_{i,j}^n
\end{pmatrix},
\]
and the velocity components are recovered as
\begin{equation}
(u_{i,j}^n,v_{i,j}^n)
=
\begin{cases}
\displaystyle
\left(
\frac{(hu)_{i,j}^n}{h_{i,j}^n},
\frac{(hv)_{i,j}^n}{h_{i,j}^n}
\right),
& h_{i,j}^n>0,
\\[2mm]
(0,0),
& h_{i,j}^n=0.
\end{cases}
\label{eq:velocity-recovery-2d}
\end{equation}

Further, the cell-averaged bottom elevation is approximated by
\[
z_{i,j}=z(x_i,y_j),
\]
and the corresponding free-surface elevation is
\[
H_{i,j}^n=h_{i,j}^n+z_{i,j}.
\]
\subsection{MUSCL reconstruction}
\label{subsec:muscl-reconstruction}
Following the basic strategy of MUSCL reconstruction, to achieve second-order spatial accuracy, the cell-averaged solution is replaced locally by a piecewise linear representation. The resulting reconstruction provides the left, right, lower, and upper states required at the cell interfaces. Since the preservation of the lake-at-rest equilibrium depends on an accurate balance between the free surface and the bottom topography, we reconstruct the variables
\[
\mathbf{V}
=
\begin{pmatrix}
H\\
u\\
v
\end{pmatrix}
\]
together with the bottom topography $z,$ independently in each
coordinate direction. To perform the reconstruction, we first define the backward,
centered, and forward differences in the $x$-direction for
a generic scalar grid function $w_{i,j}$ as follows:
\begin{align}
D_{i,j}^{x,-}w
&=\frac{w_{i,j}-w_{i-1,j}}{\Delta x},
\\
D_{i,j}^{x,0}w
&=\frac{w_{i+1,j}-w_{i-1,j}}{2\Delta x},
\\
D_{i,j}^{x,+}w
&=\frac{w_{i+1,j}-w_{i,j}}{\Delta x}.
\label{eq:differences}
\end{align}
The corresponding differences in the $y$-direction
are defined analogously. These differences are combined through a nonlinear slope limiter in order to obtain second-order accuracy in smooth regions while suppressing spurious oscillations near sharp gradients or discontinuities. In each coordinate direction $r\in \{x,y\}$, we use the generalized minmod slope
\begin{equation}
\sigma_{w,i,j}^{r,n}
=
\operatorname{minmod}
\left(
\theta D_{i,j}^{r,-}w^n,\,
D_{i,j}^{r,0}w^n,\,
\theta D_{i,j}^{r,+}w^n
\right),
\qquad
1\leq\theta\leq 2,
\label{eq:generalized-minmod}
\end{equation}
where the minmod function is defined as 
\begin{equation}
\operatorname{minmod}(a_1,\ldots,a_m)
=
\begin{cases}
\displaystyle
\operatorname{sgn}(a_1)\min_{1\leq k\leq m}|a_k|,
&
\operatorname{sgn}(a_1)=\cdots=\operatorname{sgn}(a_m),
\\[2mm]
0,
&
\text{otherwise}.
\end{cases}
\label{eq:minmod}
\end{equation}
Here, the choice $\theta=1$ gives the standard minmod limiter,
whereas $\theta=2$ gives the monotonized-central limiter.

Applying \eqref{eq:generalized-minmod} to
$w\in\{H,u,v,z\}$ gives the corresponding limited slopes
$\sigma_{w,i,j}^{x,n}$ and $\sigma_{w,i,j}^{y,n}$ and values at the cell interfaces are obtained as 
\begin{align}
w_{i,j,L/R}^n
&=w_{i,j}^n\mp\frac{\Delta x}{2}\sigma_{w,i,j}^{x,n},
\\
w_{i,j,D/U}^n
&=w_{i,j}^n\mp\frac{\Delta y}{2}\sigma_{w,i,j}^{y,n}.
\label{eq:reconstruction-2d}
\end{align}
Here $L$, $R$, $D$, and $U$ denote the left, right, lower,
and upper faces, respectively. For notational simplicity, the time superscript is omitted
from the reconstructed bottom quantities.

The evolution of the numerical schemes with the reconstructed values in \eqref{eq:reconstruction-2d}, may produce negative water depth. In order to resolve this we propose a modification of the slopes as

\begin{equation}
d_{i,j}^{x,n}
=
\frac{\Delta x}{2}
\left(\sigma_{H,i,j}^{x,n}-\sigma_{z,i,j}^{x}\right),
\qquad
d_{i,j}^{y,n}
=
\frac{\Delta y}{2}
\left(\sigma_{H,i,j}^{y,n}-\sigma_{z,i,j}^{y}\right)
\label{eq:depth-increments-2d}
\end{equation}and introduce  a correction factor 
\begin{equation}
\kappa_{i,j}^{r,n}
=
\begin{cases}
\displaystyle
\min\left\{1,\frac{h_{i,j}^n}{|d_{i,j}^{r,n}|}\right\},
& d_{i,j}^{r,n}\neq 0,
\\[2mm]
1,
& d_{i,j}^{r,n}=0,
\end{cases}
\qquad r\in\{x,y\}.
\label{eq:depth-limiter}
\end{equation}
Consequently, the reconstructed water depths are  given 
\begin{equation}
\begin{aligned}
h_{i,j,L/R}^n
&=h_{i,j}^n\mp\kappa_{i,j}^{x,n}d_{i,j}^{x,n},
\\
h_{i,j,D/U}^n
&=h_{i,j}^n\mp\kappa_{i,j}^{y,n}d_{i,j}^{y,n}.
\end{aligned}
\label{eq:depth-reconstruction-2d}
\end{equation}
We note that, by construction, all four reconstructed depths are
nonnegative and satisfy
\begin{equation}
\frac{h_{i,j,L}^n+h_{i,j,R}^n}{2}
=
\frac{h_{i,j,D}^n+h_{i,j,U}^n}{2}
=
h_{i,j}^n.
\label{eq:depth-mean-2d}
\end{equation}

When the correction factors are equal to one, this reduces
to the usual reconstruction
$h_{i,j,\alpha}^n=H_{i,j,\alpha}^n-z_{i,j,\alpha}$,
$\alpha\in\{L,R,D,U\}$.
If a correction is active, the corresponding free-surface
values are updated consistently as
$H_{i,j,\alpha}^n=h_{i,j,\alpha}^n+z_{i,j,\alpha}$,
while the reconstructed bed and velocity values remain
unchanged. The resulting  conservative states are
\begin{equation}
\mathbf{U}_{i,j,\alpha}^n
=
\begin{pmatrix}
h_{i,j,\alpha}^n\\
h_{i,j,\alpha}^n u_{i,j,\alpha}^n\\
h_{i,j,\alpha}^n v_{i,j,\alpha}^n
\end{pmatrix},
\qquad
\alpha\in\{L,R,D,U\}.
\label{eq:conservative-reconstruction-2d}
\end{equation}

\medskip
\noindent
\textit{Remark.}
Near wet--dry interfaces, the reconstruction is locally
reduced to first order by setting all limited slopes in
both coordinate directions to zero before extrapolation
whenever
\[
\min\left\{
h_{i,j}^n,h_{i-1,j}^n,h_{i+1,j}^n,
h_{i,j-1}^n,h_{i,j+1}^n
\right\}<\varepsilon_s,
\]
where $\varepsilon_s>0$ is a prescribed shoreline tolerance.
\subsection{Hancock predictor step}

In this step, the reconstructed states are evolved locally from $t^n$ to
$t^{n+1/2}=t^n+\Delta t^n/2$. This Hancock  predictor step  uses a
common increment that incorporates contributions from both
coordinate directions:
\begin{equation}
\begin{aligned}
\delta\mathbf{U}_{i,j}^n
={}&
-\frac{\Delta t^n}{2\Delta x}
\left[
\mathbf{F}(\mathbf{U}_{i,j,R}^n)
-
\mathbf{F}(\mathbf{U}_{i,j,L}^n)
\right]
\\
&-
\frac{\Delta t^n}{2\Delta y}
\left[
\mathbf{G}(\mathbf{U}_{i,j,U}^n)
-
\mathbf{G}(\mathbf{U}_{i,j,D}^n)
\right]
+
\frac{\Delta t^n}{2}\mathbf{s}_{i,j}^n.
\end{aligned}
\label{eq:predictor-increment-2d}
\end{equation}
where the local topographic source is
\begin{equation}
\mathbf{s}_{i,j}^n
=
\begin{pmatrix}
0\\
-gh_{i,j}^n\sigma_{z,i,j}^{x}\\
-gh_{i,j}^n\sigma_{z,i,j}^{y}
\end{pmatrix}.
\label{eq:predictor-source-2d}
\end{equation}
The raw half-time predicted states are then given by
\begin{equation}
\mathbf{U}_{i,j,\alpha}^{0}
=
\mathbf{U}_{i,j,\alpha}^n
+
\delta\mathbf{U}_{i,j}^n,
\qquad
\alpha\in\{L,R,D,U\}.
\label{eq:raw-predictor-2d}
\end{equation}

Although the reconstructed water depths are nonnegative,
the predicted depths need not remain nonnegative.
To ensure positivity, a correction is applied separately
to the two face pairs. Define the mean predicted states
\begin{equation}
\mathbf{P}_{i,j}^{x}
=
\frac{\mathbf{U}_{i,j,L}^{0}
+\mathbf{U}_{i,j,R}^{0}}{2},
\qquad
\mathbf{P}_{i,j}^{y}
=
\frac{\mathbf{U}_{i,j,D}^{0}
+\mathbf{U}_{i,j,U}^{0}}{2}.
\label{eq:predictor-mean-2d}
\end{equation}
Since the predictor increment is common to all four states,
it follows from \eqref{eq:depth-mean-2d} that
\begin{equation}
p_{i,j}
=
(\mathbf{P}_{i,j}^{x})_h
=
(\mathbf{P}_{i,j}^{y})_h
=
h_{i,j}^n+(\delta\mathbf{U}_{i,j}^n)_h,
\label{eq:predicted-mean-depth-2d}
\end{equation}
where $(\cdot)_h$ denotes the water-depth component.
Under the time-step restriction
\eqref{eq:predictor-cfl-2d}, $p_{i,j}>0$ in wet cells
and $p_{i,j}=0$ in dry cells.

Let the minimum predicted depths in the two coordinate
directions be
\[
m_{i,j}^{x}
=
\min\{h_{i,j,L}^{0},h_{i,j,R}^{0}\},
\qquad
m_{i,j}^{y}
=
\min\{h_{i,j,D}^{0},h_{i,j,U}^{0}\}.
\]
For $p_{i,j}>0$, define the correction factors
\begin{equation}
\eta_{i,j}^{r}
=
\begin{cases}
1,
& m_{i,j}^{r}>0,
\\[2mm]
\displaystyle
\frac{p_{i,j}}{2(p_{i,j}-m_{i,j}^{r})},
& m_{i,j}^{r}\leq 0,
\end{cases}
\qquad r\in\{x,y\}.
\label{eq:predictor-limiter}
\end{equation}
The positivity-corrected half-time predicted states are
then given by
\begin{equation}
\widetilde{\mathbf{U}}_{i,j,\alpha}^{\,n+1/2}
=
\mathbf{P}_{i,j}^{r}
+
\eta_{i,j}^{r}
\left(
\mathbf{U}_{i,j,\alpha}^{0}
-
\mathbf{P}_{i,j}^{r}
\right),
\label{eq:corrected-predictor-2d}
\end{equation}
where $r=x$ for $\alpha\in\{L,R\}$ and $r=y$ for
$\alpha\in\{D,U\}$. If $p_{i,j}=0$, all four predicted
states are set to zero.
For $p_{i,j}>0$, this correction preserves the mean
predicted state of each face pair and ensures strictly
positive predicted depths.

For brevity, omitting the cell and face indices and the
half-time superscript, write the corrected predicted state as
$\widetilde{\mathbf{U}}
=(\widetilde h,\widetilde q_x,\widetilde q_y)^T$.
The corresponding velocity components are recovered as
\begin{equation}
(\widetilde u,\widetilde v)
=
\begin{cases}
\displaystyle
\left(
\frac{\widetilde q_x}{\widetilde h},
\frac{\widetilde q_y}{\widetilde h}
\right),
& \widetilde h>0,
\\[2mm]
(0,0),
& \widetilde h=0.
\end{cases}
\label{eq:predicted-velocity}
\end{equation}
\subsection{Hydrostatic reconstruction}
\label{subsec:hydrostatic-reconstruction}

Hydrostatic reconstruction is applied independently at
each cell interface in both coordinate directions.
The common interface bed elevations are
\begin{equation}
z_{i+1/2,j}
=
\max\{z_{i,j,R},z_{i+1,j,L}\},
\qquad
z_{i,j+1/2}
=
\max\{z_{i,j,U},z_{i,j+1,D}\}.
\label{eq:interface-bed-2d}
\end{equation}

At the interface $x_{i+1/2}$, the left and right predicted
states are $\widetilde{\mathbf{U}}_{i,j,R}^{\,n+1/2}$ and
$\widetilde{\mathbf{U}}_{i+1,j,L}^{\,n+1/2}$, respectively.
The hydrostatically reconstructed depths are
\begin{align}
h_{i+1/2,j,L}^*
&=
\max\left\{
0,\,
\widetilde h_{i,j,R}^{\,n+1/2}
+
z_{i,j,R}
-
z_{i+1/2,j}
\right\},
\label{eq:hydro-depth-left}
\\
h_{i+1/2,j,R}^*
&=
\max\left\{
0,\,
\widetilde h_{i+1,j,L}^{\,n+1/2}
+
z_{i+1,j,L}
-
z_{i+1/2,j}
\right\}.
\label{eq:hydro-depth-right}
\end{align}
The corresponding conservative interface states are
obtained using the hydrostatically reconstructed depths
and the associated predicted velocities. Omitting the
interface indices, each reconstructed state takes the form
\begin{equation}
\mathbf{U}^*
=
\begin{pmatrix}
h^*\\
h^*\widetilde u\\
h^*\widetilde v
\end{pmatrix}.
\label{eq:hydro-state-2d}
\end{equation}
The corresponding interface states in the $y$-direction
are obtained analogously using the upper predicted state
of cell $C_{i,j}$ and the lower predicted state of
cell $C_{i,j+1}$.

The corresponding numerical fluxes in the two coordinate
directions are
\begin{align}
\mathbf{F}_{i+1/2,j}^*
&=
\mathcal{F}_x
\left(
\mathbf{U}_{i+1/2,j,L}^*,
\mathbf{U}_{i+1/2,j,R}^*
\right),
\label{eq:numerical-flux-x}
\\
\mathbf{G}_{i,j+1/2}^*
&=
\mathcal{F}_y
\left(
\mathbf{U}_{i,j+1/2,D}^*,
\mathbf{U}_{i,j+1/2,U}^*
\right),
\label{eq:numerical-flux-y}
\end{align}
where $\mathcal{F}_x$ and $\mathcal{F}_y$ are consistent
numerical fluxes for the homogeneous shallow water system
in the $x$- and $y$-directions, respectively.
In this work, we employ the Harten--Lax--van Leer (HLL)
numerical flux \cite{hll1983}. For $r\in\{x,y\}$, let
$\mathbf{F}_x=\mathbf{F}$ and $\mathbf{F}_y=\mathbf{G}$
denote the corresponding physical fluxes. The HLL
numerical flux is given by
\begin{equation}
\mathcal{F}_r(\mathbf{U}_L,\mathbf{U}_R)
=
\begin{cases}
\mathbf{F}_r(\mathbf{U}_L),
& s_L\geq 0,
\\[2mm]
\displaystyle
\frac{
s_R\mathbf{F}_r(\mathbf{U}_L)
-s_L\mathbf{F}_r(\mathbf{U}_R)
+s_Ls_R(\mathbf{U}_R-\mathbf{U}_L)
}{s_R-s_L},
& s_L<0<s_R,
\\[3mm]
\mathbf{F}_r(\mathbf{U}_R),
& s_R\leq 0.
\end{cases}
\label{eq:hll}
\end{equation}
Here $\mathbf{U}_L$ and $\mathbf{U}_R$ denote the states
on the negative and positive sides of the interface,
respectively, and $s_L$ and $s_R$ are estimates of the
corresponding wave speeds, given by
\begin{align}
s_L
&=
\min\left\{
w_L-\sqrt{gh_L},\,
w_R-\sqrt{gh_R}
\right\},
\\
s_R
&=
\max\left\{
w_L+\sqrt{gh_L},\,
w_R+\sqrt{gh_R}
\right\},
\label{eq:hll-wave-speeds}
\end{align}
where $w=u$ for $r=x$ and $w=v$ for $r=y$.
For two dry states, we set
$\mathcal{F}_r(\mathbf{0},\mathbf{0})=\mathbf{0}$.
\subsection{Source corrections and corrector step}

To recover the pressure contribution removed by the hydrostatic
reconstruction, we define the interface source corrections in the
$x$-direction by
\begin{equation}
\begin{aligned}
\mathbf{S}_{i+1/2,j}^{-}
&=
\frac{g}{2}
\left(
0,\,
(h_{i+1/2,j,L}^*)^2
-
(\widetilde h_{i,j,R}^{\,n+1/2})^2,\,
0
\right)^T,
\\[2mm]
\mathbf{S}_{i+1/2,j}^{+}
&=
\frac{g}{2}
\left(
0,\,
(\widetilde h_{i+1,j,L}^{\,n+1/2})^2
-
(h_{i+1/2,j,R}^*)^2,\,
0
\right)^T.
\end{aligned}
\label{eq:interface-source-corrections}
\end{equation}
For cell $C_{i,j}$, the correction entering through its
right interface is $\mathbf{S}_{i+1/2,j}^{-}$, while the
correction entering through its left interface is
$\mathbf{S}_{i-1/2,j}^{+}$.

The contribution associated with the variation of the
bottom within cell $C_{i,j}$ in the $x$-direction is
discretized by
\begin{equation}
\mathbf{S}_{\mathrm{cen},i,j}^{x}
=
\left(
0,\,
g\bar h_{i,j}^{x,n+1/2}
(z_{i,j,L}-z_{i,j,R}),\,
0
\right)^T,
\label{eq:centered-source}
\end{equation}
where
\begin{equation}
\bar h_{i,j}^{x,n+1/2}
=
\frac{1}{2}
\left(
\widetilde h_{i,j,L}^{\,n+1/2}
+
\widetilde h_{i,j,R}^{\,n+1/2}
\right).
\label{eq:predicted-average-depth}
\end{equation}

The corresponding source corrections in the $y$-direction
are defined analogously using the lower and upper face
states. The $x$-direction corrections act only on the
$hu$ component, while the $y$-direction corrections act
only on the $hv$ component.

We denote the resulting source contributions by
\begin{align}
\boldsymbol{\Sigma}_{i,j}^{x}
&=
\mathbf{S}_{i+1/2,j}^{-}
+
\mathbf{S}_{i-1/2,j}^{+}
+
\mathbf{S}_{\mathrm{cen},i,j}^{x},
\\
\boldsymbol{\Sigma}_{i,j}^{y}
&=
\mathbf{S}_{i,j+1/2}^{-}
+
\mathbf{S}_{i,j-1/2}^{+}
+
\mathbf{S}_{\mathrm{cen},i,j}^{y}.
\label{eq:source-contributions-2d}
\end{align}

To ensure nonnegative water depths in the corrector step,
we limit the outgoing numerical fluxes. Define the mass
components of the numerical fluxes by
\begin{equation}
a_{i+1/2,j}
=
(\mathbf{F}_{i+1/2,j}^{*})_h,
\qquad
a_{i,j+1/2}
=
(\mathbf{G}_{i,j+1/2}^{*})_h.
\label{eq:mass-fluxes-2d}
\end{equation}
The total outgoing contribution from cell $C_{i,j}$ is
\begin{align}
D_{i,j}
={}&
\frac{
[a_{i+1/2,j}]_+
+
[-a_{i-1/2,j}]_+
}{\Delta x}
\nonumber\\
&+
\frac{
[a_{i,j+1/2}]_+
+
[-a_{i,j-1/2}]_+
}{\Delta y},
\label{eq:outgoing-flux-2d}
\end{align}
where $[a]_+=\max\{a,0\}$. The corresponding draining
factor is
\begin{equation}
\rho_{i,j}
=
\begin{cases}
\displaystyle
\min\left\{1,\frac{h_{i,j}^n}{\Delta t^n D_{i,j}}\right\},
& D_{i,j}>0,
\\[2mm]
1,
& D_{i,j}=0.
\end{cases}
\label{eq:draining-factor-2d}
\end{equation}

At each interface, the limiting factor is chosen according
to the direction of the mass flux. In the $x$-direction,
\begin{equation}
\vartheta_{i+1/2,j}
=
\begin{cases}
\rho_{i,j}, & a_{i+1/2,j}>0,\\
\rho_{i+1,j}, & a_{i+1/2,j}<0,\\
1, & a_{i+1/2,j}=0.
\end{cases}
\label{eq:interface-limiting-factor}
\end{equation}
The limiting factor $\vartheta_{i,j+1/2}$ in the
$y$-direction is defined analogously using the corresponding
donor cell.

The limited numerical fluxes are then given by
\begin{equation}
\widehat{\mathbf{F}}_{i+1/2,j}
=
\vartheta_{i+1/2,j}\mathbf{F}_{i+1/2,j}^{*},
\qquad
\widehat{\mathbf{G}}_{i,j+1/2}
=
\vartheta_{i,j+1/2}\mathbf{G}_{i,j+1/2}^{*}.
\label{eq:limited-numerical-flux-2d}
\end{equation}
The same limited flux is used in both adjacent cells,
while the topographic source corrections remain unchanged.

The complete unsplit finite volume update is
\begin{equation}
\begin{aligned}
\mathbf{U}_{i,j}^{n+1}
={}&
\mathbf{U}_{i,j}^{n}
-
\frac{\Delta t^n}{\Delta x}
\left(
\widehat{\mathbf{F}}_{i+1/2,j}
-
\widehat{\mathbf{F}}_{i-1/2,j}
\right)
\\
&-
\frac{\Delta t^n}{\Delta y}
\left(
\widehat{\mathbf{G}}_{i,j+1/2}
-
\widehat{\mathbf{G}}_{i,j-1/2}
\right)
\\
&+
\frac{\Delta t^n}{\Delta x}
\boldsymbol{\Sigma}_{i,j}^{x}
+
\frac{\Delta t^n}{\Delta y}
\boldsymbol{\Sigma}_{i,j}^{y}.
\end{aligned}
\label{eq:complete-update-2d}
\end{equation}

After the corrector step, both momentum components are
set to zero whenever $h_{i,j}^{n+1}=0$ to ensure that
the updated states are admissible.
\subsection{Time-step restriction}

The time step is restricted by the CFL condition
\begin{equation}
\Delta t_{\mathrm{CFL}}^n
=
\mathrm{CFL}
\left[
\frac{\displaystyle\max_{i,j}
\left(|u_{i,j}^n|+\sqrt{gh_{i,j}^n}\right)}
{\Delta x}
+
\frac{\displaystyle\max_{i,j}
\left(|v_{i,j}^n|+\sqrt{gh_{i,j}^n}\right)}
{\Delta y}
\right]^{-1},
\label{eq:cfl-2d}
\end{equation}
where the admissible value of $\mathrm{CFL}$ depends on
the numerical flux and the reconstruction.
For a MUSCL--Hancock discretization, a conservative choice
is typically $\mathrm{CFL}\leq 1/2$.

To ensure positivity of the mean predicted depth in wet
cells, we impose the additional restriction
\begin{equation}
\Delta t^n
\left(
\frac{M_{i,j}^{x,n}}{\Delta x}
+
\frac{M_{i,j}^{y,n}}{\Delta y}
\right)
\leq \frac{1}{2},
\qquad \text{for all } i,j,
\label{eq:predictor-cfl-2d}
\end{equation}
where
\begin{equation}
M_{i,j}^{x,n}
=
\max_{\alpha\in\{L,R\}}
|u_{i,j,\alpha}^n|,
\qquad
M_{i,j}^{y,n}
=
\max_{\alpha\in\{D,U\}}
|v_{i,j,\alpha}^n|
\label{eq:reconstructed-velocity-max-2d}
\end{equation}
are the maximum absolute reconstructed normal velocities
in the two coordinate directions.

Defining
\[
M^n
=
\max_{i,j}
\left(
\frac{M_{i,j}^{x,n}}{\Delta x}
+
\frac{M_{i,j}^{y,n}}{\Delta y}
\right),
\]
the time step is chosen as
\begin{equation}
\Delta t^n
=
\min\left\{
\Delta t_{\mathrm{CFL}}^n,\,
\frac{1}{2M^n}
\right\}.
\label{eq:time-step-2d}
\end{equation}
The second restriction is omitted when $M^n=0$.
\section{Theoretical properties of the MH--HR scheme}
\label{sec:theory}

We establish separately the well-balancedness, positivity,
and formal second-order consistency of the MUSCL--Hancock
scheme with hydrostatic reconstruction. The analysis is
carried out in two dimensions and applies equally to the
one-dimensional formulation.

\subsection{Exact preservation of lake-at-rest equilibria}

\begin{theorem}[Well-balancedness]
\label{theorem:wellbalance}
Assume that the free-surface elevation is reconstructed as
\begin{align}
H_{i,j,L/R}^n
&=
H_{i,j}^n\mp\frac{\Delta x}{2}\sigma_{H,i,j}^{x,n},
\\
H_{i,j,D/U}^n
&=
H_{i,j}^n\mp\frac{\Delta y}{2}\sigma_{H,i,j}^{y,n},
\end{align}
with the reconstructed depths obtained through \eqref{eq:depth-reconstruction-2d}.
Suppose, in addition, that the predictor source is discretized as
\begin{equation}
\mathbf{s}_{i,j}^n
=
\begin{pmatrix}
0\\[1mm]
-gh_{i,j}^n
\dfrac{z_{i,j,R}-z_{i,j,L}}{\Delta x}\\[3mm]
-gh_{i,j}^n
\dfrac{z_{i,j,U}-z_{i,j,D}}{\Delta y}
\end{pmatrix},
\label{eq:wb-predictor-source}
\end{equation}
where
\begin{equation}
h_{i,j}^n
=
\frac{h_{i,j,L}^n+h_{i,j,R}^n}{2}
=
\frac{h_{i,j,D}^n+h_{i,j,U}^n}{2}.
\end{equation}
Then the MH--HR scheme preserves exactly every fully wet
lake-at-rest equilibrium
\begin{equation}
u_{i,j}^n=v_{i,j}^n=0,
\qquad
h_{i,j}^n+z_{i,j}=H_0,
\qquad
h_{i,j}^n>0,
\label{eq:discrete-lake-at-rest}
\end{equation}
where $H_0$ is independent of $i$ and $j$, provided that
the ghost-cell values satisfy the same equilibrium.
\end{theorem}

\begin{proof}
Assume that \eqref{eq:discrete-lake-at-rest} holds at time $t^n$.
Since the free-surface elevation and both velocity components
are constant, their limited slopes vanish in both coordinate
directions. Consequently,
\begin{equation}
H_{i,j,\alpha}^n=H_0,
\qquad
u_{i,j,\alpha}^n=v_{i,j,\alpha}^n=0,
\qquad
\alpha\in\{L,R,D,U\}.
\end{equation}

Since $1\leq\theta\leq2$, the slope limiter ensures that
the reconstructed bed elevations lie between the
corresponding neighbouring cell values. At a fully wet
lake-at-rest equilibrium, this implies
\[
H_0-z_{i,j,\alpha}>0,
\qquad \alpha\in\{L,R,D,U\}.
\]
Hence, $\kappa_{i,j}^{x,n}=\kappa_{i,j}^{y,n}=1$, and
\begin{equation}
h_{i,j,\alpha}^n=H_0-z_{i,j,\alpha},
\qquad \alpha\in\{L,R,D,U\}.
\label{eq:wb-reconstructed-depths}
\end{equation}
We first show that the Hancock predictor preserves these
reconstructed states. Since the reconstructed velocities vanish,
\[
\mathbf{F}(\mathbf{U}_{i,j,\alpha}^n)
=
\begin{pmatrix}
0\\[1mm]
\dfrac{g}{2}(h_{i,j,\alpha}^n)^2\\[1mm]
0
\end{pmatrix},
\qquad
\mathbf{G}(\mathbf{U}_{i,j,\alpha}^n)
=
\begin{pmatrix}
0\\[1mm]
0\\[1mm]
\dfrac{g}{2}(h_{i,j,\alpha}^n)^2
\end{pmatrix}.
\]
Therefore, the mass and transverse momentum components of
the directional flux differences vanish.
For the $x$-momentum component, we have
\begin{align}
\frac{g}{2\Delta x}
\left[
(h_{i,j,R}^n)^2-(h_{i,j,L}^n)^2
\right]
&=
\frac{g}{2\Delta x}
(h_{i,j,R}^n-h_{i,j,L}^n)
(h_{i,j,R}^n+h_{i,j,L}^n)
\nonumber\\
&=
-gh_{i,j}^n
\frac{z_{i,j,R}-z_{i,j,L}}{\Delta x},
\label{eq:predictor-exact-balance-x}
\end{align}
where \eqref{eq:wb-reconstructed-depths} and
\eqref{eq:depth-mean-2d} have been used.
Similarly, for the $y$-momentum component,
\begin{equation}
\frac{g}{2\Delta y}
\left[
(h_{i,j,U}^n)^2-(h_{i,j,D}^n)^2
\right]
=
-gh_{i,j}^n
\frac{z_{i,j,U}-z_{i,j,D}}{\Delta y}.
\label{eq:predictor-exact-balance-y}
\end{equation}
Thus,
\begin{equation}
\frac{
\mathbf{F}(\mathbf{U}_{i,j,R}^n)
-
\mathbf{F}(\mathbf{U}_{i,j,L}^n)
}{\Delta x}
+
\frac{
\mathbf{G}(\mathbf{U}_{i,j,U}^n)
-
\mathbf{G}(\mathbf{U}_{i,j,D}^n)
}{\Delta y}
=
\mathbf{s}_{i,j}^n.
\label{eq:predictor-exact-balance}
\end{equation}
The flux differences and source term therefore cancel exactly
in the predictor step, giving
\[
\delta\mathbf{U}_{i,j}^n=\mathbf{0}.
\]
Since the raw predicted depths are positive, the predictor
positivity correction remains inactive, with
$\eta_{i,j}^{x}=\eta_{i,j}^{y}=1$. Hence,
\begin{equation}
\widetilde{\mathbf{U}}_{i,j,\alpha}^{\,n+1/2}
=
\mathbf{U}_{i,j,\alpha}^n,
\qquad
\alpha\in\{L,R,D,U\}.
\label{eq:predictor-preserves-equilibrium}
\end{equation}

At the interfaces in the two coordinate directions, set
\[
z_{i+1/2,j}
=
\max\{z_{i,j,R},z_{i+1,j,L}\},
\qquad
z_{i,j+1/2}
=
\max\{z_{i,j,U},z_{i,j+1,D}\}.
\]
Because the predicted free-surface elevations equal $H_0$,
the hydrostatically reconstructed depths satisfy
\begin{align}
h_{i+1/2,j,L}^*
=
h_{i+1/2,j,R}^*
&=
H_0-z_{i+1/2,j},
\\
h_{i,j+1/2,D}^*
=
h_{i,j+1/2,U}^*
&=
H_0-z_{i,j+1/2}.
\end{align}
Hence,
\begin{align*}
\mathbf{U}_{i+1/2,j,L}^*
=
\mathbf{U}_{i+1/2,j,R}^*
&=
\begin{pmatrix}
H_0-z_{i+1/2,j} & 0 & 0
\end{pmatrix}^{T},
\\
\mathbf{U}_{i,j+1/2,D}^*
=
\mathbf{U}_{i,j+1/2,U}^*
&=
\begin{pmatrix}
H_0-z_{i,j+1/2} & 0 & 0
\end{pmatrix}^{T}.
\end{align*}
By consistency of the numerical fluxes,
\begin{equation}
\mathbf{F}_{i+1/2,j}^*
=
\begin{pmatrix}
0\\[1mm]
\dfrac{g}{2}(H_0-z_{i+1/2,j})^2\\[1mm]
0
\end{pmatrix},
\qquad
\mathbf{G}_{i,j+1/2}^*
=
\begin{pmatrix}
0\\[1mm]
0\\[1mm]
\dfrac{g}{2}(H_0-z_{i,j+1/2})^2
\end{pmatrix}.
\label{eq:equilibrium-interface-flux}
\end{equation}
Since all numerical mass fluxes vanish,
$D_{i,j}=0$ and $\rho_{i,j}=1$. Consequently,
\[
\widehat{\mathbf{F}}_{i+1/2,j}
=
\mathbf{F}_{i+1/2,j}^*,
\qquad
\widehat{\mathbf{G}}_{i,j+1/2}
=
\mathbf{G}_{i,j+1/2}^*.
\]

It remains to verify the corrector step. At equilibrium,
the interface source corrections in the $x$-direction are
\begin{align}
\mathbf{S}_{i+1/2,j}^{-}
&=
\frac{g}{2}
\begin{pmatrix}
0\\
(H_0-z_{i+1/2,j})^2-(H_0-z_{i,j,R})^2\\
0
\end{pmatrix},
\\
\mathbf{S}_{i-1/2,j}^{+}
&=
\frac{g}{2}
\begin{pmatrix}
0\\
(H_0-z_{i,j,L})^2-(H_0-z_{i-1/2,j})^2\\
0
\end{pmatrix}.
\end{align}
Moreover,
\begin{equation}
\mathbf{S}_{\mathrm{cen},i,j}^{x}
=
\begin{pmatrix}
0 & gh_{i,j}^n(z_{i,j,L}-z_{i,j,R}) & 0
\end{pmatrix}^{T}
=
\frac{g}{2}
\begin{pmatrix}
0 & (H_0-z_{i,j,R})^2-(H_0-z_{i,j,L})^2 & 0
\end{pmatrix}^{T},
\end{equation}
where \eqref{eq:wb-reconstructed-depths} and
\eqref{eq:depth-mean-2d} have been used.
Adding these three contributions gives
\begin{align}
\boldsymbol{\Sigma}_{i,j}^{x}
&=
\frac{g}{2}
\begin{pmatrix}
0\\
(H_0-z_{i+1/2,j})^2-(H_0-z_{i-1/2,j})^2\\
0
\end{pmatrix}
\nonumber\\
&=
\mathbf{F}_{i+1/2,j}^{*}
-
\mathbf{F}_{i-1/2,j}^{*},
\label{eq:source-flux-cancellation-x}
\end{align}
where \eqref{eq:equilibrium-interface-flux} has been used.
Analogously, in the $y$-direction,
\begin{align}
\boldsymbol{\Sigma}_{i,j}^{y}
&=
\frac{g}{2}
\begin{pmatrix}
0\\
0\\
(H_0-z_{i,j+1/2})^2-(H_0-z_{i,j-1/2})^2
\end{pmatrix}
\nonumber\\
&=
\mathbf{G}_{i,j+1/2}^{*}
-
\mathbf{G}_{i,j-1/2}^{*}.
\label{eq:source-flux-cancellation-y}
\end{align}
Thus, all flux and source contributions cancel in the
corrector step \eqref{eq:complete-update-2d}, giving
\[
\mathbf{U}_{i,j}^{n+1}=\mathbf{U}_{i,j}^n.
\]
The lake-at-rest equilibrium is therefore preserved exactly.
\end{proof}

\begin{theorem}[Well-balancedness for partially wet equilibria]
\label{theorem:wellbalance-partially-wet}
Under the assumptions of Theorem~\ref{theorem:wellbalance},
with the shoreline treatment described in the reconstruction
step and $\varepsilon_s>0$, the MH--HR scheme preserves exactly
every partially wet lake-at-rest equilibrium
\begin{equation}
u_{i,j}^n=v_{i,j}^n=0,
\qquad
h_{i,j}^n=\max\{H_0-z_{i,j},0\},
\label{eq:discrete-partially-wet-equilibrium}
\end{equation}
where $H_0$ is independent of $i$ and $j$, provided that
the ghost-cell values satisfy the same equilibrium.
\end{theorem}

\begin{proof}
Assume that \eqref{eq:discrete-partially-wet-equilibrium}
holds at time $t^n$.
In a wet cell whose reconstruction stencil satisfies
\[
\min\{
h_{i,j}^n,
h_{i-1,j}^n,
h_{i+1,j}^n,
h_{i,j-1}^n,
h_{i,j+1}^n
\}
\geq\varepsilon_s,
\]
the free-surface elevation is constant throughout the
stencil. Hence, the reconstruction satisfies
\eqref{eq:wb-reconstructed-depths}.

Otherwise, all limited slopes in both coordinate directions
are set to zero, giving
\begin{equation}
h_{i,j,\alpha}^n=h_{i,j}^n,
\qquad
z_{i,j,\alpha}=z_{i,j},
\qquad
u_{i,j,\alpha}^n=v_{i,j,\alpha}^n=0.
\end{equation}
Consequently, in every wet cell,
\[
h_{i,j,\alpha}^n+z_{i,j,\alpha}=H_0,
\qquad
\alpha\in\{L,R,D,U\}.
\]
In a dry cell, $h_{i,j}^n=0$, and all reconstructed
conservative states vanish.

For wet cells, the predictor cancellation follows from
\eqref{eq:predictor-exact-balance-x} and
\eqref{eq:predictor-exact-balance-y}.
For dry cells, both the local flux differences and the
predictor source vanish. Thus,
\[
\delta\mathbf{U}_{i,j}^n=\mathbf{0},
\]
and the predictor preserves the reconstructed states
in both wet and dry cells.

Consider a wet--dry interface in the $x$-direction,
with cell $(i,j)$ wet and cell $(i+1,j)$ dry.
The shoreline treatment gives
\[
z_{i,j,R}=z_{i,j}<H_0,
\qquad
z_{i+1,j,L}=z_{i+1,j}\geq H_0.
\]
Hence,
\[
z_{i+1/2,j}
=
\max\{z_{i,j},z_{i+1,j}\}
=
z_{i+1,j}.
\]
The hydrostatically reconstructed depths therefore satisfy
\begin{align}
h_{i+1/2,j,L}^*
&=
\max\{H_0-z_{i+1,j},0\}
=0,
\\
h_{i+1/2,j,R}^*
&=
\max\{0+z_{i+1,j}-z_{i+1,j},0\}
=0.
\end{align}
The same argument applies when the wet and dry cells are
interchanged. At wet--wet interfaces, the hydrostatic
depths coincide as in Theorem~\ref{theorem:wellbalance},
whereas at dry--dry interfaces both depths vanish.
Consequently, at every $x$-interface,
\begin{equation}
h_{i+1/2,j,L}^*
=
h_{i+1/2,j,R}^*
=
\max\{H_0-z_{i+1/2,j},0\}.
\end{equation}
Analogously, at every $y$-interface,
\begin{equation}
h_{i,j+1/2,D}^*
=
h_{i,j+1/2,U}^*
=
\max\{H_0-z_{i,j+1/2},0\}.
\end{equation}

Denoting the common hydrostatic depths by
$h_{i+1/2,j}^*$ and $h_{i,j+1/2}^*$, consistency of
the numerical fluxes gives
\begin{equation}
\mathbf{F}_{i+1/2,j}^*
=
\begin{pmatrix}
0\\[1mm]
\dfrac{g}{2}(h_{i+1/2,j}^*)^2\\[1mm]
0
\end{pmatrix},
\qquad
\mathbf{G}_{i,j+1/2}^*
=
\begin{pmatrix}
0\\[1mm]
0\\[1mm]
\dfrac{g}{2}(h_{i,j+1/2}^*)^2
\end{pmatrix}.
\end{equation}
Since all numerical mass fluxes vanish, the draining
limiter remains inactive.

In a wet cell, the source corrections satisfy
\begin{align}
\boldsymbol{\Sigma}_{i,j}^{x}
&=
\begin{pmatrix}
0\\[1mm]
\dfrac{g}{2}
\left[
(h_{i+1/2,j}^*)^2
-
(h_{i,j,R}^n)^2
+
(h_{i,j,L}^n)^2
-
(h_{i-1/2,j}^*)^2
+
(h_{i,j,R}^n)^2
-
(h_{i,j,L}^n)^2
\right]\\[1mm]
0
\end{pmatrix}
\nonumber\\
&=
\mathbf{F}_{i+1/2,j}^*
-
\mathbf{F}_{i-1/2,j}^*,
\end{align}
where the centered source correction has been simplified
using $h_{i,j,\alpha}^n+z_{i,j,\alpha}=H_0$.
Analogously,
\[
\boldsymbol{\Sigma}_{i,j}^{y}
=
\mathbf{G}_{i,j+1/2}^*
-
\mathbf{G}_{i,j-1/2}^*.
\]
In a dry cell, all interface fluxes and source corrections
vanish, and the dry-cell closure leaves both momentum
components equal to zero.

Thus, the corrector step gives
\[
\mathbf{U}_{i,j}^{n+1}=\mathbf{U}_{i,j}^n
\]
in both wet and dry cells. The partially wet lake-at-rest
equilibrium is therefore preserved exactly.
\end{proof}

\subsection{Preservation of nonnegative water depths}

\begin{theorem}[Positivity preservation]
\label{theorem:positivity}
Assume that the cell averages, including those in the
ghost cells, satisfy
\[
\mathbf{U}_{i,j}^n\in\mathcal{G},
\]
where $\mathcal{G}$ is the set of admissible states defined
in \eqref{eq:admissible-states-2d}.
Suppose that the numerical fluxes are finite and consistent
on admissible states, and that the time step satisfies
\begin{equation}
\Delta t^n
\left(
\frac{M_{i,j}^{x,n}}{\Delta x}
+
\frac{M_{i,j}^{y,n}}{\Delta y}
\right)
\leq\frac{1}{2},
\label{eq:positivity-cfl}
\end{equation}
where $M_{i,j}^{x,n}$ and $M_{i,j}^{y,n}$ are defined in
\eqref{eq:reconstructed-velocity-max-2d}.
Then the MH--HR update satisfies
\[
h_{i,j}^{n+1}\geq0
\qquad \forall\,i,j.
\]
Furthermore, the depth update is conservative, and the
dry-cell closure ensures that
$\mathbf{U}_{i,j}^{n+1}\in\mathcal{G}$.
\end{theorem}

\begin{proof}
For notational convenience, the time superscript $n$ is
omitted from the reconstructed variables throughout the proof.

We first establish the nonnegativity of the reconstructed
depths. By the definition of the depth positivity correction,
\[
\kappa_{i,j}^{x}|d_{i,j}^{x}|\leq h_{i,j}^n,
\qquad
\kappa_{i,j}^{y}|d_{i,j}^{y}|\leq h_{i,j}^n.
\]
Consequently, \eqref{eq:depth-reconstruction-2d} gives
\begin{equation}
h_{i,j,\alpha}\geq0,
\qquad
\alpha\in\{L,R,D,U\},
\end{equation}
with
\begin{equation}
\frac{h_{i,j,L}+h_{i,j,R}}{2}
=
\frac{h_{i,j,D}+h_{i,j,U}}{2}
=
h_{i,j}^n.
\label{eq:positivity-depth-mean}
\end{equation}
Since the reconstructed momenta are given by
$h_{i,j,\alpha}u_{i,j,\alpha}$ and
$h_{i,j,\alpha}v_{i,j,\alpha}$, they vanish whenever
the corresponding reconstructed depth is zero.

We next show that the corrected Hancock predictor produces
admissible states. Since the predictor source has no mass
component, the common increment in the water depth is
\begin{align}
(\delta\mathbf{U}_{i,j}^n)_h
&=
-\frac{\Delta t^n}{2\Delta x}
\left(
h_{i,j,R}u_{i,j,R}-h_{i,j,L}u_{i,j,L}
\right)
\nonumber\\
&\quad
-\frac{\Delta t^n}{2\Delta y}
\left(
h_{i,j,U}v_{i,j,U}-h_{i,j,D}v_{i,j,D}
\right).
\end{align}
Using \eqref{eq:positivity-depth-mean}, the mean predicted
depth in both coordinate directions satisfies
\begin{align}
p_{i,j}
&=
h_{i,j}^n+(\delta\mathbf{U}_{i,j}^n)_h
\nonumber\\
&\geq
h_{i,j}^n
-\frac{\Delta t^n}{2\Delta x}
(h_{i,j,L}+h_{i,j,R})M_{i,j}^{x,n}
\nonumber\\
&\quad
-\frac{\Delta t^n}{2\Delta y}
(h_{i,j,D}+h_{i,j,U})M_{i,j}^{y,n}
\nonumber\\
&=
h_{i,j}^n
\left[
1-\Delta t^n
\left(
\frac{M_{i,j}^{x,n}}{\Delta x}
+
\frac{M_{i,j}^{y,n}}{\Delta y}
\right)
\right]
\nonumber\\
&\geq
\frac{h_{i,j}^n}{2},
\label{eq:positive-predictor-mean}
\end{align}
where the last inequality follows from
\eqref{eq:positivity-cfl}.
Thus, $p_{i,j}>0$ in every wet cell.

If $h_{i,j}^n=0$, nonnegativity and
\eqref{eq:positivity-depth-mean} imply
\[
h_{i,j,L}=h_{i,j,R}=h_{i,j,D}=h_{i,j,U}=0.
\]
Hence, all reconstructed conservative states vanish.
The physical fluxes and the predictor source also vanish,
so that
\[
\mathbf{U}_{i,j,\alpha}^{0}=\mathbf{0},
\qquad
\alpha\in\{L,R,D,U\}.
\]
The prescribed dry-cell predictor is therefore consistent.

For $p_{i,j}>0$, consider the pair of predicted states
in either coordinate direction, denoted by $r\in\{x,y\}$.
If $m_{i,j}^{r}>0$, the raw predicted depths are already
positive and $\eta_{i,j}^{r}=1$.
Otherwise, by the definition of the predictor positivity
correction,
\begin{equation}
\eta_{i,j}^{r}
=
\frac{p_{i,j}}{2(p_{i,j}-m_{i,j}^{r})}.
\end{equation}
It follows from \eqref{eq:corrected-predictor-2d} that
the minimum corrected depth in the corresponding pair is
\begin{align}
p_{i,j}
+\eta_{i,j}^{r}(m_{i,j}^{r}-p_{i,j})
&=
p_{i,j}
-\frac{p_{i,j}}{2}
\nonumber\\
&=
\frac{p_{i,j}}{2}>0.
\end{align}
Moreover, the correction preserves the mean of each pair,
since
\begin{align}
\frac{
\widetilde{\mathbf{U}}_{i,j,L}^{\,n+1/2}
+
\widetilde{\mathbf{U}}_{i,j,R}^{\,n+1/2}
}{2}
&=\mathbf{P}_{i,j}^{x},
\\
\frac{
\widetilde{\mathbf{U}}_{i,j,D}^{\,n+1/2}
+
\widetilde{\mathbf{U}}_{i,j,U}^{\,n+1/2}
}{2}
&=\mathbf{P}_{i,j}^{y}.
\end{align}
Consequently,
\begin{equation}
\widetilde h_{i,j,\alpha}^{\,n+1/2}\geq0,
\qquad
\alpha\in\{L,R,D,U\},
\label{eq:positive-predicted-depths}
\end{equation}
and all corrected predicted states are admissible.

At the interface $x_{i+1/2}$, hydrostatic reconstruction
gives
\begin{align}
h_{i+1/2,j,L}^{*}
&=
\max\left\{
0,\,
\widetilde h_{i,j,R}^{\,n+1/2}
+z_{i,j,R}-z_{i+1/2,j}
\right\},
\\
h_{i+1/2,j,R}^{*}
&=
\max\left\{
0,\,
\widetilde h_{i+1,j,L}^{\,n+1/2}
+z_{i+1,j,L}-z_{i+1/2,j}
\right\}.
\end{align}
Since
\[
z_{i+1/2,j}
=
\max\{z_{i,j,R},z_{i+1,j,L}\},
\]
we obtain
\begin{equation}
0\leq h_{i+1/2,j,L}^{*}
\leq\widetilde h_{i,j,R}^{\,n+1/2},
\qquad
0\leq h_{i+1/2,j,R}^{*}
\leq\widetilde h_{i+1,j,L}^{\,n+1/2}.
\end{equation}
Analogously, in the $y$-direction,
\begin{equation}
0\leq h_{i,j+1/2,D}^{*}
\leq\widetilde h_{i,j,U}^{\,n+1/2},
\qquad
0\leq h_{i,j+1/2,U}^{*}
\leq\widetilde h_{i,j+1,D}^{\,n+1/2}.
\end{equation}
The hydrostatically reconstructed momenta vanish whenever
the corresponding depth is zero. Thus, all interface states
are admissible and the numerical fluxes are finite.

It remains to establish positivity of the corrector step.
Since the interface and centered source corrections have
zero mass components, the depth update in
\eqref{eq:complete-update-2d} reduces to
\begin{align}
h_{i,j}^{n+1}
&=
h_{i,j}^n
-\frac{\Delta t^n}{\Delta x}
\left(
\vartheta_{i+1/2,j}a_{i+1/2,j}
-
\vartheta_{i-1/2,j}a_{i-1/2,j}
\right)
\nonumber\\
&\quad
-\frac{\Delta t^n}{\Delta y}
\left(
\vartheta_{i,j+1/2}a_{i,j+1/2}
-
\vartheta_{i,j-1/2}a_{i,j-1/2}
\right).
\label{eq:positive-depth-update}
\end{align}
By the definition of the donor-cell limiting factor,
every outgoing mass flux from cell $(i,j)$ is multiplied
by $\rho_{i,j}$, whereas all incoming mass fluxes give
nonnegative contributions to the updated depth.
Consequently,
\begin{align}
h_{i,j}^{n+1}
&\geq
h_{i,j}^n
-\Delta t^n\rho_{i,j}
\left(
\frac{
[a_{i+1/2,j}]_+
+
[-a_{i-1/2,j}]_+
}{\Delta x}
\right.
\nonumber\\
&\hspace{35mm}
\left.
+
\frac{
[a_{i,j+1/2}]_+
+
[-a_{i,j-1/2}]_+
}{\Delta y}
\right)
\nonumber\\
&=
h_{i,j}^n-\Delta t^n\rho_{i,j}D_{i,j}
\nonumber\\
&\geq0,
\label{eq:corrector-positivity}
\end{align}
where the last inequality follows directly from the
definition of $\rho_{i,j}$ in
\eqref{eq:draining-factor-2d}.

The same corrected numerical flux is used with opposite
signs in the two cells sharing an interface. Hence, summing
\eqref{eq:positive-depth-update} over all computational cells
causes the interior flux contributions to cancel, leaving
only the boundary mass fluxes. This establishes conservation
of water mass.

Finally, the dry-cell closure imposes
\[
(hu)_{i,j}^{n+1}=(hv)_{i,j}^{n+1}=0
\qquad\text{whenever}\qquad h_{i,j}^{n+1}=0.
\]
Since this correction does not alter the water depth,
positivity and mass conservation are retained.
Consequently,
\[
\mathbf{U}_{i,j}^{n+1}\in\mathcal{G},
\]
and the argument applies inductively at every time step.
\end{proof}

\subsection{Formal second-order consistency}

Let $\overline{\mathbf{U}}_{i,j}^n$ denote the exact cell
average of the solution at time $t^n$. The local truncation
error associated with \eqref{eq:complete-update-2d} is
defined by
\begin{align}
\mathbf{T}_{i,j}^n
&=
\frac{
\overline{\mathbf{U}}_{i,j}^{n+1}
-
\overline{\mathbf{U}}_{i,j}^{n}
}{\Delta t^n}
\nonumber\\
&\quad+
\frac{
\widehat{\mathbf{F}}_{i+1/2,j}
-
\widehat{\mathbf{F}}_{i-1/2,j}
}{\Delta x}
+
\frac{
\widehat{\mathbf{G}}_{i,j+1/2}
-
\widehat{\mathbf{G}}_{i,j-1/2}
}{\Delta y}
\nonumber\\
&\quad-
\frac{\boldsymbol{\Sigma}_{i,j}^{x}}{\Delta x}
-
\frac{\boldsymbol{\Sigma}_{i,j}^{y}}{\Delta y},
\label{eq:truncation-error}
\end{align}
where the numerical fluxes and source corrections are
evaluated using the exact cell averages at time $t^n$.

\begin{theorem}[Formal second-order consistency]
\label{theorem:second-order}
Let $(h,u,v)$ be a sufficiently smooth solution of the
shallow water equations over a smooth bottom topography,
with
\[
h(x,y,t)\geq h_{\min}>\varepsilon_s>0.
\]
Let $\Delta=\max\{\Delta x,\Delta y\}$, and assume that:

\begin{enumerate}
    \item the limiter selects the centered slopes for
    $H$, $u$, $v$ and $z$ in both coordinate directions
    throughout the reconstruction stencil;

    \item the numerical fluxes are consistent and locally
    Lipschitz continuous on the set of states under
    consideration, and the interface flux approximation
    errors vary smoothly between neighbouring faces,
    with their differences being $\mathcal{O}(\Delta^3)$;

    \item the mesh is refined with a bounded aspect ratio,
    and the time step satisfies
    $\Delta t^n=\mathcal{O}(\Delta)$ together with
    \eqref{eq:predictor-cfl-2d}.
\end{enumerate}

Then, on sufficiently fine meshes, the positivity
corrections are inactive and the local truncation error
of the MH--HR scheme satisfies
\[
\mathbf{T}_{i,j}^n
=
\mathcal{O}
\left(
\Delta x^2+\Delta y^2+(\Delta t^n)^2
\right).
\]
Consequently, the scheme is formally second-order
consistent in space and time under the stated assumptions.
\end{theorem}

\begin{proof}
Since the solution and bottom topography are smooth,
\[
d_{i,j}^{x,n}=\mathcal{O}(\Delta x),
\qquad
d_{i,j}^{y,n}=\mathcal{O}(\Delta y).
\]
As $h_{i,j}^n\geq h_{\min}>0$, for sufficiently fine
meshes,
\[
|d_{i,j}^{x,n}|,\;|d_{i,j}^{y,n}|<h_{i,j}^n,
\]
and hence
\[
\kappa_{i,j}^{x,n}=\kappa_{i,j}^{y,n}=1.
\]
The shoreline slope suppression is also inactive since
$h_{\min}>\varepsilon_s$.

The reconstructed depths satisfy
\[
h_{i,j,\alpha}^n
=
h_{i,j}^n+\mathcal{O}(\Delta),
\qquad \alpha\in\{L,R,D,U\}.
\]
Since $\delta\mathbf{U}_{i,j}^n=\mathcal{O}(\Delta t^n)$,
the raw predicted depths satisfy
\[
h_{i,j,\alpha}^{0}
=
h_{i,j}^n+\mathcal{O}(\Delta+\Delta t^n)>0
\]
for sufficiently small $\Delta$. Consequently,
\[
\eta_{i,j}^{x}=\eta_{i,j}^{y}=1.
\]

By consistency and local Lipschitz continuity of the
numerical fluxes,
\begin{align}
a_{i\pm1/2,j}
&=h_{i,j}^n u_{i,j}^n+\mathcal{O}(\Delta),\\
a_{i,j\pm1/2}
&=h_{i,j}^n v_{i,j}^n+\mathcal{O}(\Delta).
\end{align}
Using \eqref{eq:outgoing-flux-2d} and the identity
$[a]_++[-a]_+=|a|$, we obtain
\begin{align}
\Delta t^n D_{i,j}
&=
h_{i,j}^n\Delta t^n
\left(
\frac{|u_{i,j}^n|}{\Delta x}
+
\frac{|v_{i,j}^n|}{\Delta y}
\right)
+\mathcal{O}(\Delta)
\nonumber\\
&\leq
h_{i,j}^n\Delta t^n
\left(
\frac{M_{i,j}^{x,n}}{\Delta x}
+
\frac{M_{i,j}^{y,n}}{\Delta y}
\right)
+\mathcal{O}(\Delta)
\nonumber\\
&\leq
\frac{h_{i,j}^n}{2}+\mathcal{O}(\Delta)
<h_{i,j}^n,
\end{align}
where the first inequality follows from the symmetric
velocity reconstruction and the second inequality
follows from \eqref{eq:predictor-cfl-2d}. The final
strict inequality holds for sufficiently small
$\Delta$. Thus, $\rho_{i,j}=1$ and all positivity
corrections are inactive throughout the smooth region.

For a smooth solution, the exact cell averages and
the corresponding cell-center values differ by
$\mathcal{O}(\Delta^2)$. Since the water depth is
bounded away from zero, the recovered primitive
variables also approximate their cell-center values
to second order. With centered slopes, Taylor
expansion therefore gives
\begin{align}
\mathbf{V}_{i,j,L/R}^n
&=
\mathbf{V}(x_{i\mp1/2},y_j,t^n)
+\mathcal{O}(\Delta^2),\\
\mathbf{V}_{i,j,D/U}^n
&=
\mathbf{V}(x_i,y_{j\mp1/2},t^n)
+\mathcal{O}(\Delta^2),
\end{align}
where $\mathbf{V}=(H,u,v)^T$.

The unsplit Hancock predictor approximates the Taylor
expansion over one half time step. The time derivative
is replaced, using the governing equations, by the
flux derivatives and the source term evaluated through
the reconstructed states. These approximations differ
from the corresponding values at the faces by
$\mathcal{O}(\Delta)$. Since
$\Delta t^n=\mathcal{O}(\Delta)$, the resulting
predictor states satisfy
\begin{align}
\widetilde{\mathbf{U}}_{i,j,L/R}^{\,n+1/2}
&=
\mathbf{U}(x_{i\mp1/2},y_j,t^{n+1/2})
+\mathcal{O}(\Delta^2+(\Delta t^n)^2),\\
\widetilde{\mathbf{U}}_{i,j,D/U}^{\,n+1/2}
&=
\mathbf{U}(x_i,y_{j\mp1/2},t^{n+1/2})
+\mathcal{O}(\Delta^2+(\Delta t^n)^2).
\end{align}

We next examine the accuracy of the reconstructed
bottom topography. Since the limiter selects the
centered slope in the $x$-direction, we have
\[
\frac{z_{i,j,R}-z_{i,j,L}}{\Delta x}
=
\frac{z_{i+1,j}-z_{i-1,j}}{2\Delta x}
=
z_x(x_i,y_j)+\mathcal{O}(\Delta x^2).
\]
Moreover, the difference between the one-sided
reconstructed bottom values at an interface is
\begin{align}
z_{i+1,j,L}-z_{i,j,R}
&=
z_{i+1,j}-z_{i,j}
\nonumber\\
&\quad-
\frac{1}{4}
\left(
z_{i+2,j}-z_{i,j}
+z_{i+1,j}-z_{i-1,j}
\right).
\end{align}
Expanding the bottom values about $(x_i,y_j)$ gives
\[
z_{i+1,j,L}-z_{i,j,R}
=
-\frac{\Delta x^3}{4}z_{xxx}(x_i,y_j)
+\mathcal{O}(\Delta x^4).
\]
Analogously, in the $y$-direction,
\begin{align}
\frac{z_{i,j,U}-z_{i,j,D}}{\Delta y}
&=
z_y(x_i,y_j)+\mathcal{O}(\Delta y^2),\\
z_{i,j+1,D}-z_{i,j,U}
&=
-\frac{\Delta y^3}{4}z_{yyy}(x_i,y_j)
+\mathcal{O}(\Delta y^4).
\end{align}

Consequently, the one-sided reconstructed bed values
at each interface differ by $\mathcal{O}(\Delta x^3)$
and $\mathcal{O}(\Delta y^3)$ in the respective
coordinate directions. The interface bottom values
therefore satisfy
\begin{align}
z_{i+1/2,j}
&=z(x_{i+1/2},y_j)+\mathcal{O}(\Delta x^2),\\
z_{i,j+1/2}
&=z(x_i,y_{j+1/2})+\mathcal{O}(\Delta y^2).
\end{align}
The modifications introduced by taking the maximum
of the reconstructed bed values are of third order
in the corresponding direction. Since $h\geq h_{\min}>0$,
the positive-part operator is inactive for sufficiently
fine meshes. Hence, hydrostatic reconstruction preserves
the second-order interface accuracy.

Consistency and local Lipschitz continuity of the
numerical fluxes yield
\begin{align}
\mathbf{F}_{i+1/2,j}^{*}
&=
\mathbf{F}\bigl(
\mathbf{U}(x_{i+1/2},y_j,t^{n+1/2})
\bigr)
+\mathcal{O}(\Delta^2+(\Delta t^n)^2),\\
\mathbf{G}_{i,j+1/2}^{*}
&=
\mathbf{G}\bigl(
\mathbf{U}(x_i,y_{j+1/2},t^{n+1/2})
\bigr)
+\mathcal{O}(\Delta^2+(\Delta t^n)^2).
\end{align}
By the assumed smooth variation of the interface
approximation errors, their differences between
neighbouring faces are $\mathcal{O}(\Delta^3)$.
Since the mesh aspect ratio is bounded, the
corresponding flux differences divided by the mesh
spacing approximate the flux derivatives to second
order.

The centered topographic source terms are also
second-order accurate. Indeed, the averages of the
opposite predicted depths approximate the water depth
at the cell center at time $t^{n+1/2}$ to second
order, while the reconstructed bed differences
divided by the corresponding mesh spacing approximate
$z_x$ and $z_y$ to second order, as established above.
Their products therefore approximate the corresponding
topographic source terms with an error of
$\mathcal{O}(\Delta^2+(\Delta t^n)^2)$.

Moreover, the hydrostatic interface source corrections
are of order $\mathcal{O}(\Delta x^3)$ and
$\mathcal{O}(\Delta y^3)$ in the respective directions,
since the modifications of the predicted depths
introduced by hydrostatic reconstruction are of
third order. After division by the corresponding
mesh spacing, these interface corrections contribute
second-order terms.

Combining the flux and source approximations with the
midpoint approximation in time and the second-order
spatial averaging error, the truncation error defined
in \eqref{eq:truncation-error} satisfies
\[
\mathbf{T}_{i,j}^n
=
\mathcal{O}
\left(
\Delta x^2+\Delta y^2+(\Delta t^n)^2
\right).
\]
This proves the stated formal second-order consistency.
\end{proof}

\section{Numerical results}
\label{sec:results}

In this section, we evaluate the proposed MH--HR scheme
through standard one- and two-dimensional benchmark problems,
examining its well-balanced property, positivity preservation,
wetting--drying treatment, accuracy, and computational efficiency.
Unless otherwise stated, all computations are performed on
uniform Cartesian meshes with $g=1$ in one dimension and
$g=9.81$ in two dimensions. We use $\mathrm{CFL}=0.4$,
$\theta=2$ (corresponding to the monotonized central (MC)
limiter), a shoreline tolerance of $\varepsilon_s=10^{-5}$,
and the HLL numerical flux throughout.
For comparison, we employ a second-order MUSCL scheme with
the two-stage SSP-RK2 time discretization, given by
\begin{align*}
\mathbf{U}^{(1)}
&=\mathbf{U}^{n}
+\Delta t\,\mathcal{L}_{\Delta t}(\mathbf{U}^{n}),\\
\mathbf{U}^{n+1}
&=\frac{1}{2}\mathbf{U}^{n}
+\frac{1}{2}\left(
\mathbf{U}^{(1)}
+\Delta t\,\mathcal{L}_{\Delta t}(\mathbf{U}^{(1)})
\right),
\end{align*}
where $\mathcal{L}_{\Delta t}$ denotes the finite volume
operator incorporating MUSCL reconstruction, hydrostatic
reconstruction, and the corresponding interface and centered
source corrections. The positivity-preserving depth
reconstruction, draining limiter, and dry-cell momentum
closure are applied at each Euler stage, with the draining
factors recomputed from the corresponding stage solution
and time step. Admissibility of the final update follows
from the convex combination of admissible states.

Both schemes employ the same spatial meshes, slope limiter,
numerical flux, wet--dry treatment, and CFL number.
The SSP-RK2 scheme uses the standard CFL condition, while
the MH--HR scheme uses \eqref{eq:time-step-2d},
incorporating the additional restriction required for
Hancock predictor positivity. For one-dimensional problems,
only the $x$-direction contributions are retained in the
time-step restrictions.
We first present the one-dimensional benchmark problems
and compare the accuracy and computational efficiency of
the two schemes, followed by an analogous study in two
dimensions.

\subsection{One-dimensional numerical experiments}

We first consider a series of one-dimensional benchmark
problems to assess the well-balanced property, accuracy,
and the ability of the proposed MH--HR scheme to capture
rarefaction waves and wet--dry fronts.

\begin{example}{Lake at rest}
\label{ex:lake_rest}
We first assess the ability of the proposed scheme to
preserve the lake-at-rest equilibrium over variable
bottom topography.

We consider the computational domain $x\in[0,10]$
discretized with $N=400$ uniform cells, giving
$\Delta x=0.025$. The bottom topography is given by
\cite{ern2008wellbalanced}
\[
\begin{aligned}
z(x)=\frac{1}{20}\Big[
10e^{-x^2}
+15e^{-(x-2.5)^2}
+10e^{-0.5(x-5)^2} 
\quad
+6e^{-2(x-7.5)^2}
+16e^{-(x-10)^2}
\Big].
\end{aligned}
\]

The initial condition corresponds to a lake at rest
with constant free-surface elevation $H_0=1$, namely,
\[
h(x,0)=H_0-z(x), \qquad u(x,0)=0.
\]
Reflective wall boundary conditions consistent with
the lake-at-rest equilibrium are imposed at both ends
of the computational domain. The solution is evolved
until $t=1$.

Figure~\ref{fig:lake_rest_surface} shows the free surface,
bottom topography, and discharge obtained with the MH
and RK2 schemes, while Figure~\ref{fig:lake_rest_error}
shows the corresponding free-surface error.
The error norms at $t=1$ are reported in
Table~\ref{tab:lake_rest_errors}. Both schemes maintain
the constant free-surface elevation and zero discharge
with errors of the order of $10^{-16}$, confirming
preservation of the lake-at-rest equilibrium to
machine precision.

\begin{figure}[htb]
\centering

\begin{subfigure}[t]{0.47\textwidth}
    \centering
    \includegraphics[width=\textwidth]{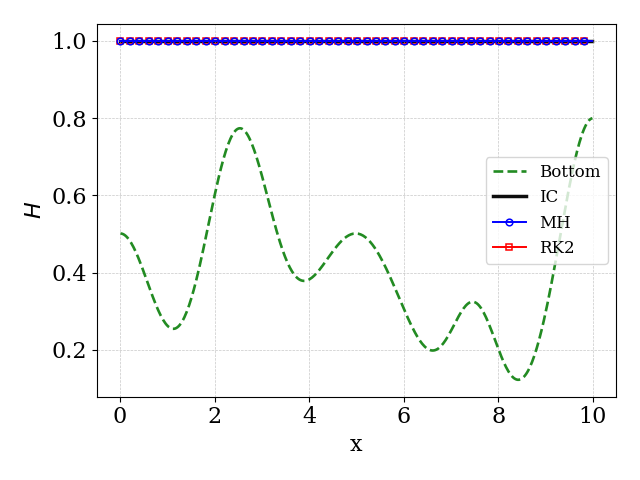}
    \caption{}
\end{subfigure}
\hfill
\begin{subfigure}[t]{0.495\textwidth}
    \centering
    \includegraphics[width=\textwidth]{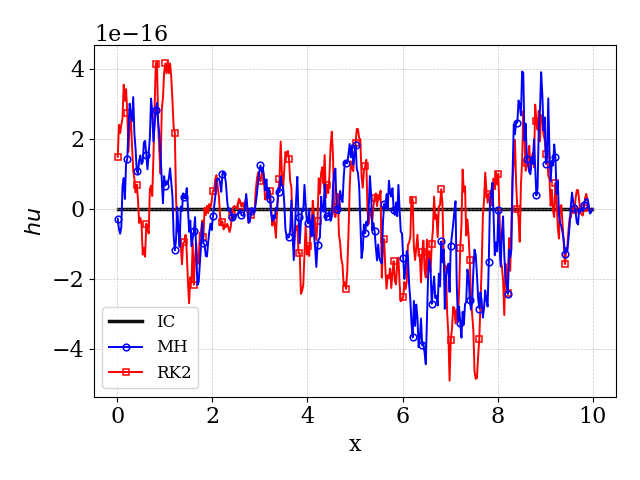}
    \caption{}
\end{subfigure}

\caption{Example~\ref{ex:lake_rest}. Lake-at-rest test
with $\Delta x=0.025$ at $t=1$.
(a) Bottom topography and free surface.
(b) Discharge.}
\label{fig:lake_rest_surface}
\end{figure}

\begin{figure}[htb]
\centering
\includegraphics[width=0.55\textwidth]{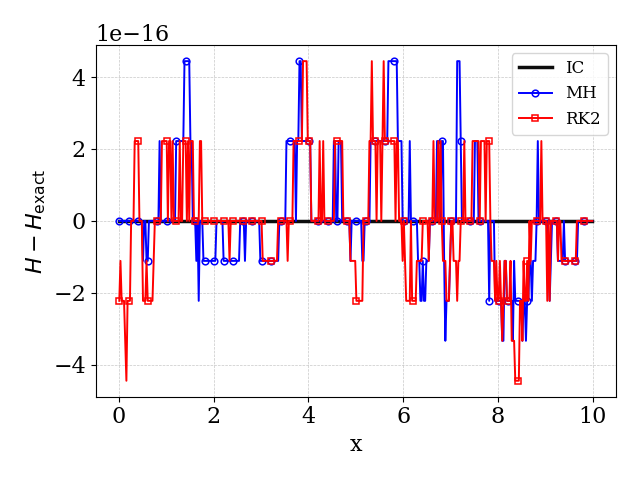}

\caption{Example~\ref{ex:lake_rest}. Free-surface error,
$H-H_0$, at $t=1$.}
\label{fig:lake_rest_error}
\end{figure}

\begin{table}[htb]
\centering
\caption{Example~\ref{ex:lake_rest}. Error norms for
the lake-at-rest problem at $t=1$.}
\label{tab:lake_rest_errors}
\begin{tabular}{lcccccc}
\toprule
Scheme &
$L^1$ error of $h$ &
$L^2$ error of $h$ &
$L^\infty$ error of $h$ &
$L^1$ error of $hu$ &
$L^2$ error of $hu$ &
$L^\infty$ error of $hu$ \\
\midrule

MH &
$1.223\times10^{-16}$ &
$1.591\times10^{-16}$ &
$4.441\times10^{-16}$ &
$1.173\times10^{-16}$ &
$1.542\times10^{-16}$ &
$4.449\times10^{-16}$ \\

RK2 &
$1.134\times10^{-16}$ &
$1.552\times10^{-16}$ &
$4.441\times10^{-16}$ &
$1.218\times10^{-16}$ &
$1.608\times10^{-16}$ &
$4.921\times10^{-16}$ \\

\bottomrule
\end{tabular}
\end{table}

\end{example}

\begin{example}{LeVeque perturbation test}
\label{ex:leveque}

We consider the quasi-stationary problem originally
proposed by LeVeque \cite{leveque1998} and subsequently
studied by Audusse et al.~\cite{audusse2004}, involving
a small perturbation of a lake-at-rest equilibrium
over variable bottom topography. This test assesses
the ability of the proposed scheme to resolve small
physical perturbations without generating spurious
numerical waves.

The computational domain is $x\in[1,2.5]$, and the
bottom profile is given by
\[
z(x)=
\begin{cases}
0.25\left(\cos\!\left(10\pi(x-1.5)\right)+1\right),
& 1.4<x<1.6,\\
0, & \text{otherwise}.
\end{cases}
\]
The initial free-surface elevation is prescribed as
\[
H(x,0)=
\begin{cases}
1+\alpha, & 1.1<x<1.2,\\
1, & \text{otherwise},
\end{cases}
\qquad \alpha=0.0011.
\]
The initial water depth and velocity are given by
\[
h(x,0)=H(x,0)-z(x), \qquad u(x,0)=0.
\]
Transmissive boundary conditions are imposed at both
ends of the computational domain, and the solution
is evolved until $t=0.7$.
For comparison, we consider a standard non-well-balanced
(NWB) formulation in which the conservative variables
are reconstructed directly, without hydrostatic
reconstruction or the associated interface source
corrections.
Figure~\ref{fig:leveque_nwb} compares the NWB and
well-balanced solutions obtained with $N=200$
($\Delta x=0.0075$). The NWB formulation generates
spurious oscillations in the vicinity of the bump,
whereas the well-balanced MH and RK2 schemes resolve
the physical perturbation without introducing such
oscillations. These results illustrate the importance
of the well-balanced property not only in preserving
steady states but also in accurately resolving flows
close to equilibrium.
Figure~\ref{fig:leveque_refine} presents the well-balanced
solutions obtained with $N=100$ ($\Delta x=0.015$)
and $N=200$ ($\Delta x=0.0075$). Both schemes capture
the propagating perturbation, with improved resolution
on the finer mesh. Upon mesh refinement, the MH and
RK2 solutions become nearly indistinguishable,
demonstrating the comparable performance of the two
schemes for this near-equilibrium flow.

\begin{figure}[htbp]
\centering

\begin{subfigure}[t]{0.48\textwidth}
    \centering
    \includegraphics[width=\textwidth]{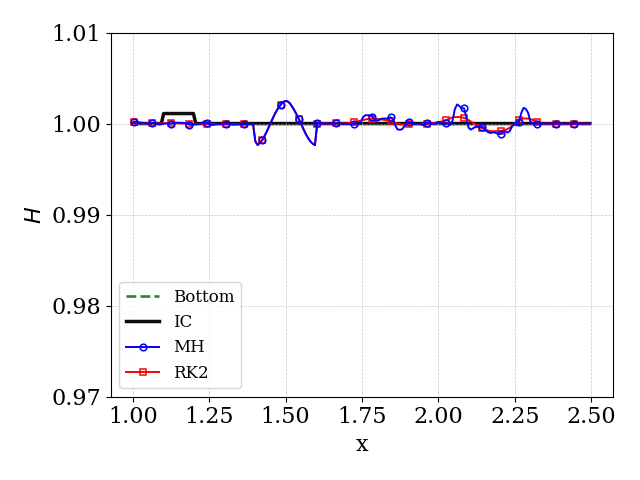}
    \caption{}
\end{subfigure}
\hfill
\begin{subfigure}[t]{0.48\textwidth}
    \centering
    \includegraphics[width=\textwidth]{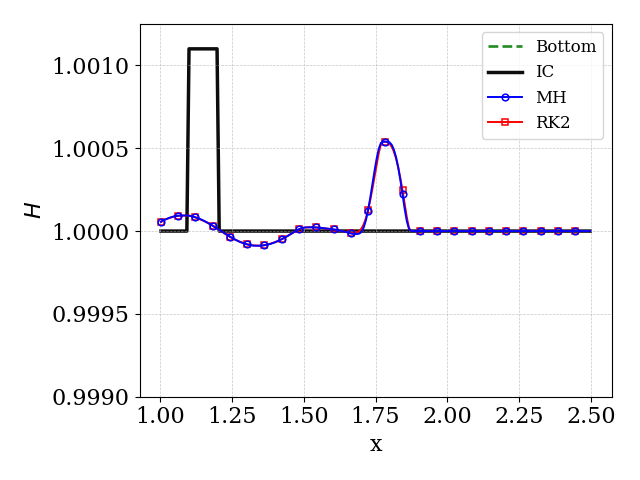}
    \caption{}
\end{subfigure}

\caption{Example~\ref{ex:leveque}. LeVeque perturbation
test with $\Delta x=0.0075$ at $t=0.7$.
(a) Non-well-balanced solutions.
(b) Well-balanced MH and RK2 solutions.}
\label{fig:leveque_nwb}
\end{figure}

\begin{figure}[htbp]
\centering

\begin{subfigure}[t]{0.48\textwidth}
    \centering
    \includegraphics[width=\textwidth]{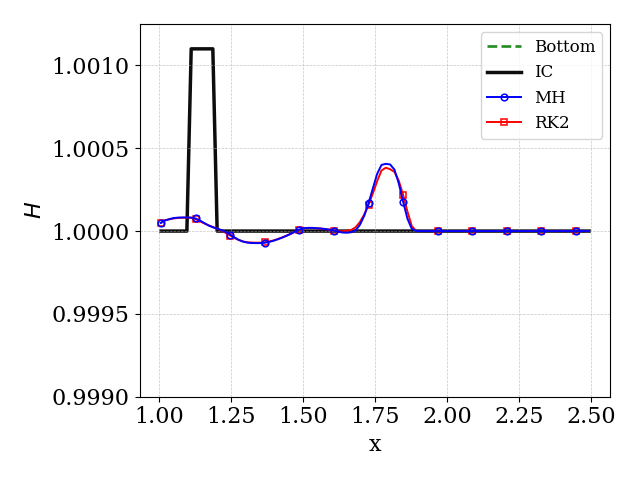}
    \caption{}
\end{subfigure}
\hfill
\begin{subfigure}[t]{0.48\textwidth}
    \centering
    \includegraphics[width=\textwidth]{Leveque1DWB200_.png}
    \caption{}
\end{subfigure}

\caption{Example~\ref{ex:leveque}. Well-balanced MH
and RK2 solutions at $t=0.7$.
(a) $\Delta x=0.015$ ($N=100$).
(b) $\Delta x=0.0075$ ($N=200$).}
\label{fig:leveque_refine}
\end{figure}

\end{example}
\begin{example}{Oscillating lake over a non-flat bottom}
\label{ex:oscillating}

Following Audusse et al.~\cite{audusse2004}, we consider
an oscillating lake over non-flat topography to assess
the robustness of the proposed scheme in the presence
of moving wet--dry interfaces.
The computational domain is $x\in[0,1]$, and the bottom
profile is given by
\[
z(x)=\frac{1}{2}\left(1-\frac{1}{2}
\left(\cos\!\left(2\pi(x-0.5)\right)+1\right)\right),
\]
forming a smooth basin centered at $x=0.5$.
A small sinusoidal perturbation is introduced into a
lake with equilibrium water level $H_0=0.4$. The initial
water depth and velocity are given by
\[
h(x,0)=
\max\!\left(
0,\;
H_0-z(x)
+0.04\sin\!\left(\frac{x-0.5}{0.25}\right)
-\max(0,z(x)-H_0)
\right),
\qquad u(x,0)=0.
\]
The resulting oscillatory motion leads to repeated
wetting and drying along both shores of the lake.

Reflective boundary conditions are imposed at both ends
of the computational domain. The solution is
evolved until $t=19.87$.

Figure~\ref{fig:mh_oscillating} compares the MH and RK2
solutions obtained with $N=100$, $200$, and $400$
against a reference solution computed using the
proposed MH--HR scheme on a fine mesh with $N=1600$. Both schemes produce nearly identical
free-surface profiles at all three mesh resolutions,
with improved agreement with the reference solution
upon mesh refinement, particularly near the shorelines.
The results demonstrate the ability of the proposed
scheme to handle moving wet--dry interfaces while
maintaining accuracy comparable to that of the RK2
formulation.

\begin{figure}[htbp]
\centering

\begin{subfigure}[t]{0.32\textwidth}
    \centering
    \includegraphics[width=\textwidth]{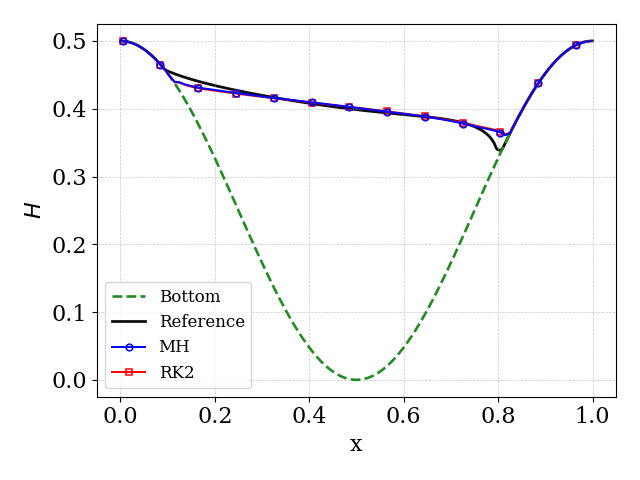}
    \caption{}
\end{subfigure}
\hfill
\begin{subfigure}[t]{0.32\textwidth}
    \centering
    \includegraphics[width=\textwidth]{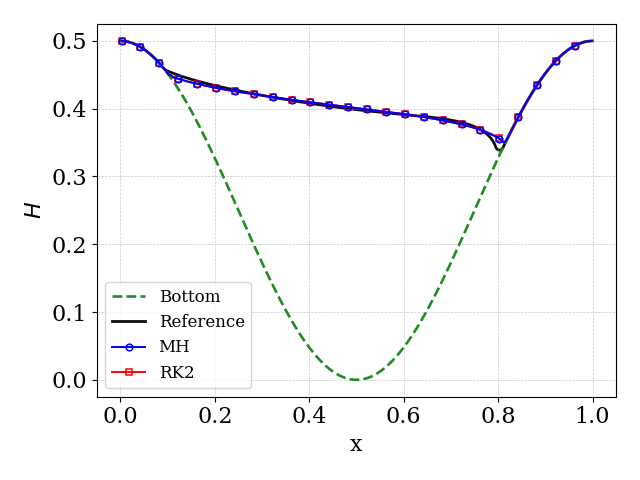}
    \caption{}
\end{subfigure}
\hfill
\begin{subfigure}[t]{0.32\textwidth}
    \centering
    \includegraphics[width=\textwidth]{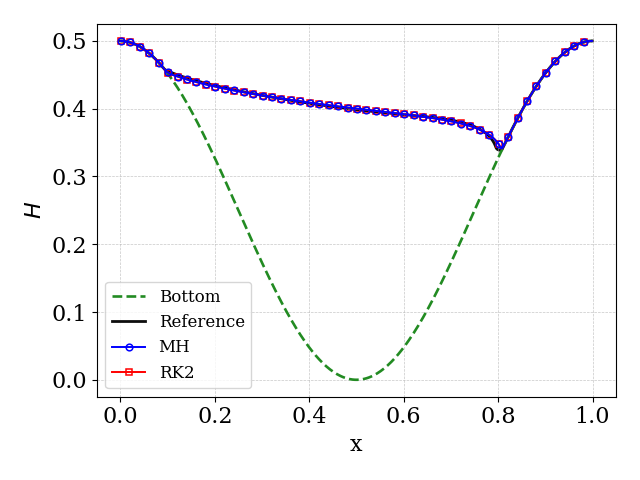}
    \caption{}
\end{subfigure}

\caption{Example~\ref{ex:oscillating}. Oscillating lake
at $t=19.87$. Comparison of the MH and RK2 solutions
with the fine-mesh reference solution (solid black line).
(a) $\Delta x=0.01$.
(b) $\Delta x=0.005$.
(c) $\Delta x=0.0025$.}
\label{fig:mh_oscillating}
\end{figure}

\end{example}

\begin{example}{Dam break on a dry bed}
\label{ex:dam}

We consider the classical dam-break problem on a dry
bed \cite{Delestre2013SWASHES} to assess the positivity
preservation and wetting--drying capabilities of the
proposed scheme in the presence of an advancing
wet--dry interface.
The computational domain is $x\in[0,10]$, with a flat
bottom $z(x)=0$ and the dam initially located at $x=5$.
The initial water depth and velocity are given by
\[
h(x,0)=
\begin{cases}
0.005, & x\leq 5,\\
0, & x>5,
\end{cases}
\qquad u(x,0)=0.
\]
The instantaneous removal of the dam generates a
rarefaction wave propagating into the upstream region
and an advancing wetting front over the initially
dry bed. This configuration provides a challenging
test for the numerical treatment of vanishing water
depths and moving wet--dry interfaces.
The computational domain is discretized with $N=400$
uniform cells, giving $\Delta x=0.025$. Transmissive
boundary conditions are imposed at both ends of the
domain, and the solution is evolved until $t=20$.
Figure~\ref{fig:mh_dam} presents the initial water
depth profile and compares the MH and RK2 solutions
with Ritter's analytical solution \cite{ritter1892}
at the final time. Both schemes accurately resolve
the rarefaction wave and the advancing wetting front,
showing good agreement with the analytical solution.
No visible spurious oscillations occur near the
wet--dry interface, and the water depth remains
nonnegative throughout the computation. These results
demonstrate the robustness of the proposed scheme
in handling moving wet--dry interfaces.

\begin{figure}[htbp]
\centering

\begin{subfigure}[t]{0.48\textwidth}
    \centering
    \includegraphics[width=\textwidth]{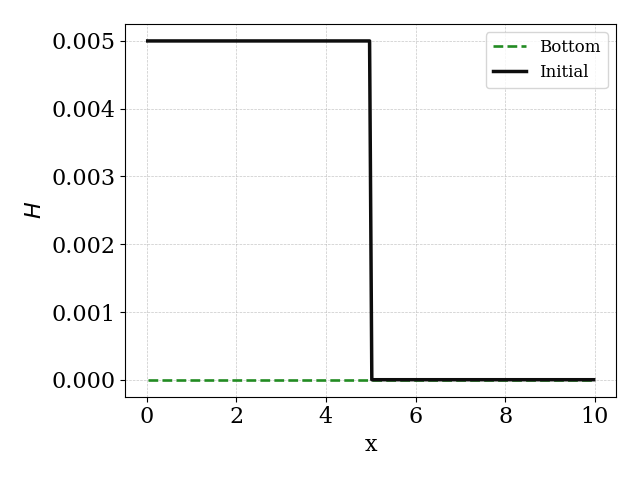}
    \caption{}
\end{subfigure}
\hfill
\begin{subfigure}[t]{0.48\textwidth}
    \centering
    \includegraphics[width=\textwidth]{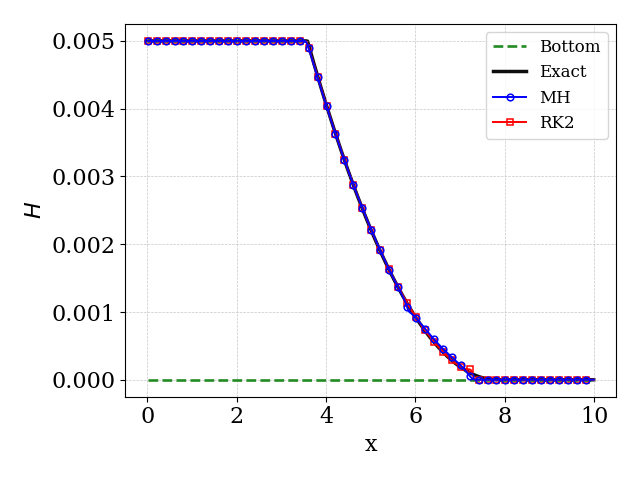}
    \caption{}
\end{subfigure}

\caption{Example~\ref{ex:dam}. Dam-break problem on a
dry bed with $\Delta x=0.025$.
(a) Initial water depth profile.
(b) Comparison of the MH and RK2 solutions with
Ritter's analytical solution at $t=20$.}
\label{fig:mh_dam}
\end{figure}

\end{example}
\subsection{Order of accuracy and computational efficiency}

The preceding examples demonstrate the robustness of the
proposed MH--HR scheme for a range of flow configurations.
In this subsection, we assess its numerical accuracy
and computational efficiency in comparison with the
second-order MUSCL--SSP-RK2 formulation using a smooth
Gaussian pulse benchmark.

\begin{example}{Gaussian pulse}
\label{ex:gaussian}

We consider the propagation of a Gaussian pulse over a
flat bottom, following the benchmark configuration
in~\cite{lundgrenMattsson,bielke2025}.
The computational domain is $x\in[0,1]$, with
$z(x)=0$, and the initial water depth and velocity
are given by
\[
h(x,0)=1+0.1\exp\!\left(-100(x-0.5)^2\right),
\qquad
u(x,0)=0.
\]
Reflective boundary conditions are imposed at both ends
of the computational domain, and the solution is evolved
until $t=0.22$.
The initial Gaussian perturbation generates two waves
propagating in opposite directions, and the solution
remains smooth over the considered time interval.
Figure~\ref{fig:gauss_profile} compares the numerical
solutions obtained using the MH and RK2 schemes with
$N=200$ uniform cells. Both schemes produce nearly
indistinguishable water-surface profiles.

\begin{figure}[htbp]
\centering
\includegraphics[width=0.55\textwidth]
{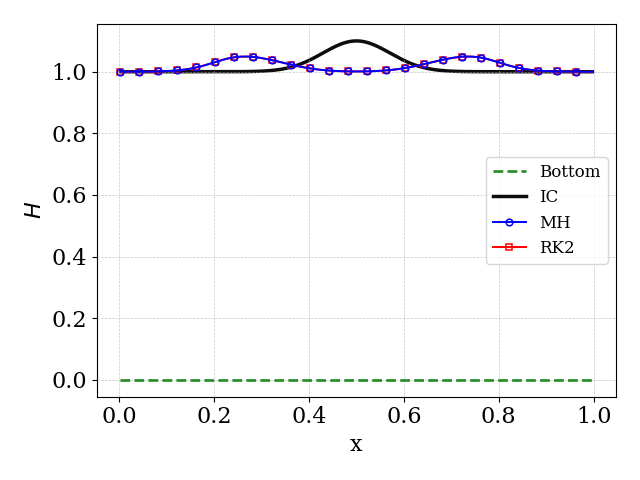}
\caption{Example~\ref{ex:gaussian}. Gaussian pulse
at $t=0.22$ with $\Delta x=0.005$.
Comparison of the MH and RK2 solutions.}
\label{fig:gauss_profile}
\end{figure}

To examine the numerical order of accuracy, a grid
refinement study is performed on uniform meshes with
$N=50,100,200,400,$ and $800$ cells.
A reference solution is computed using a fifth-order
WENO scheme with third-order SSP-RK time integration
on a fine mesh with $N=3200$ cells, using the same
initial and boundary conditions.
The reference solution is interpolated onto each
computational grid using cubic spline interpolation.
Table~\ref{tab:orders_summary} reports the observed
convergence orders of the MH and RK2 schemes for the
water depth and discharge in the $L^1$, $L^2$, and
$L^\infty$ norms.
Both schemes exhibit approximately second-order
convergence in the $L^1$ and $L^2$ norms for both
conserved variables, while lower convergence orders
are observed in the $L^\infty$ norm.
These results are consistent with the formal
second-order accuracy of both schemes.

\end{example}

\begin{table}[!htbp]
\centering
\caption{Example~\ref{ex:gaussian}.
Observed convergence orders of the MH and RK2 schemes
for the Gaussian pulse benchmark at $t=0.22$.}
\label{tab:orders_summary}

\setlength{\tabcolsep}{4pt}
\renewcommand{\arraystretch}{1.2}

\begin{tabular}{c ccc ccc ccc ccc}
\toprule

\multirow{3}{*}{Mesh}
& \multicolumn{6}{c}{MH}
& \multicolumn{6}{c}{RK2}
\\

\cmidrule(lr){2-7}
\cmidrule(lr){8-13}

& \multicolumn{3}{c}{$h$}
& \multicolumn{3}{c}{$hu$}
& \multicolumn{3}{c}{$h$}
& \multicolumn{3}{c}{$hu$}
\\

\cmidrule(lr){2-4}
\cmidrule(lr){5-7}
\cmidrule(lr){8-10}
\cmidrule(lr){11-13}

& $L^1$ & $L^2$ & $L^\infty$
& $L^1$ & $L^2$ & $L^\infty$
& $L^1$ & $L^2$ & $L^\infty$
& $L^1$ & $L^2$ & $L^\infty$
\\

\midrule

$50$
& -- & -- & --
& -- & -- & --
& -- & -- & --
& -- & -- & --
\\

$100$
& 2.23 & 2.12 & 1.55
& 2.22 & 2.11 & 1.54
& 1.97 & 2.01 & 1.83
& 1.98 & 2.00 & 1.65
\\

$200$
& 2.16 & 1.96 & 1.74
& 2.19 & 1.96 & 1.74
& 1.93 & 1.92 & 1.56
& 1.98 & 1.97 & 1.73
\\

$400$
& 2.07 & 1.94 & 1.56
& 2.09 & 1.95 & 1.55
& 1.98 & 1.90 & 1.52
& 1.97 & 1.89 & 1.59
\\

$800$
& 2.11 & 2.05 & 1.64
& 2.11 & 2.04 & 1.69
& 1.98 & 1.88 & 1.25
& 1.98 & 1.87 & 1.26
\\

\bottomrule
\end{tabular}
\end{table}
\begin{example}{Computational efficiency}
\label{ex:efficiency}

To assess the computational efficiency of the proposed
scheme, we compare the numerical errors and CPU times
of the MH and RK2 schemes for the mesh resolutions
considered in Example~\ref{ex:gaussian}, using the same
reference solution.
Both schemes are implemented in Python using NumPy,
and the computations are performed on a computer
equipped with a 12th-generation Intel Core i3-1215U
processor and 8 GB of RAM. The reported CPU times
correspond to individual simulation runs.
Figure~\ref{fig:cpu_error} presents log--log plots
of the $L^1$ errors in the water depth and discharge
versus CPU time.
The MH scheme produces smaller errors in both
conserved variables at all tested resolutions,
while requiring less CPU time for $N\geq100$.
This indicates a more favourable accuracy--cost
trade-off for the proposed scheme.
Computational savings are also observed in the preceding
benchmarks, with the largest reduction in CPU time
obtained for the oscillating-lake problem.

\begin{figure}[htbp]
\centering

\begin{subfigure}{0.48\textwidth}
    \centering
    \includegraphics[width=\textwidth]
    {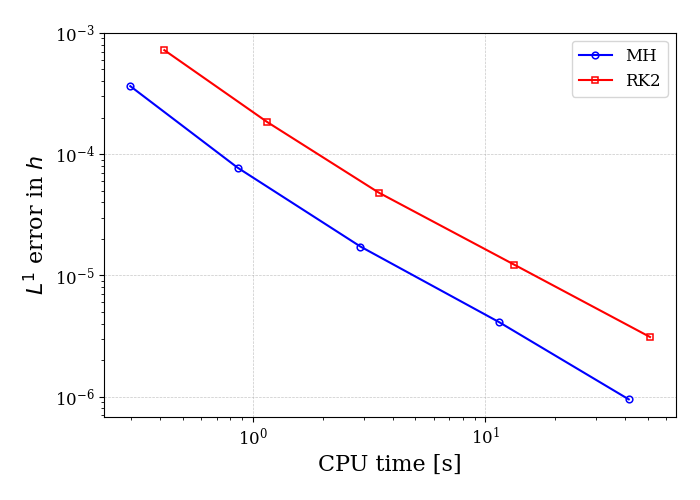}
    \caption{Water depth $h$.}
    \label{fig:cpu_error_h}
\end{subfigure}
\hfill
\begin{subfigure}{0.48\textwidth}
    \centering
    \includegraphics[width=\textwidth]
    {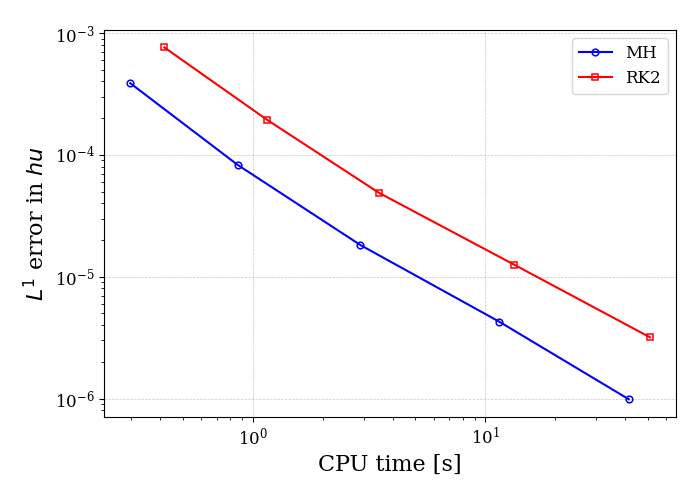}
    \caption{Discharge $hu$.}
    \label{fig:cpu_error_hu}
\end{subfigure}

\caption{Example~\ref{ex:efficiency}.
Log--log plots of the $L^1$ errors in the water depth
and discharge versus CPU time for the MH and RK2
schemes for the Gaussian pulse benchmark.}
\label{fig:cpu_error}
\end{figure}

\end{example}

\subsection{Two-dimensional numerical experiments}

In this subsection, we assess the performance of the
proposed MH--HR scheme through a series of
standard two-dimensional benchmark problems.
The examples examine the preservation of lake-at-rest
equilibria, the treatment of wetting--drying processes,
wave propagation, and flow over complex bathymetry.

\begin{example}{Stationary solution over continuous and discontinuous bottoms}
\label{ex:stationary2d}

This test assesses the well-balanced property of the
proposed scheme for fully wet lake-at-rest equilibria
over continuous and discontinuous bottom topographies,
following the benchmark considered
in~\cite{Li2017,YanTongChen2019_centralSWE}.

The computational domain is
\[
\Omega=[-1,1]\times[-1,1],
\]
discretized into a uniform $50\times50$ Cartesian grid,
with $\Delta x=\Delta y=0.04$.
Transmissive boundary conditions are imposed on all
four boundaries by constant extrapolation of the
conservative variables and bottom elevation into the
ghost cells. The solution is evolved until $t=1$.
The initial conditions are
\[
H(x,y,0)=h(x,y,0)+z(x,y)=1,
\qquad
hu(x,y,0)=hv(x,y,0)=0.
\]
Hence, the exact stationary solution is
\[
H(x,y,t)=1,
\qquad
hu(x,y,t)=hv(x,y,t)=0.
\]
First, a continuous bottom topography is considered,
\[
z(x,y)=
\begin{cases}
0.2, & r\leq0.3,\\
0.5-r, & 0.3<r\leq0.5,\\
0, & \text{otherwise},
\end{cases}
\qquad
r=\sqrt{x^2+y^2}.
\]

\begin{figure}[htbp]
\centering

\begin{subfigure}[t]{0.31\textwidth}
    \centering
    \includegraphics[width=\textwidth]
    {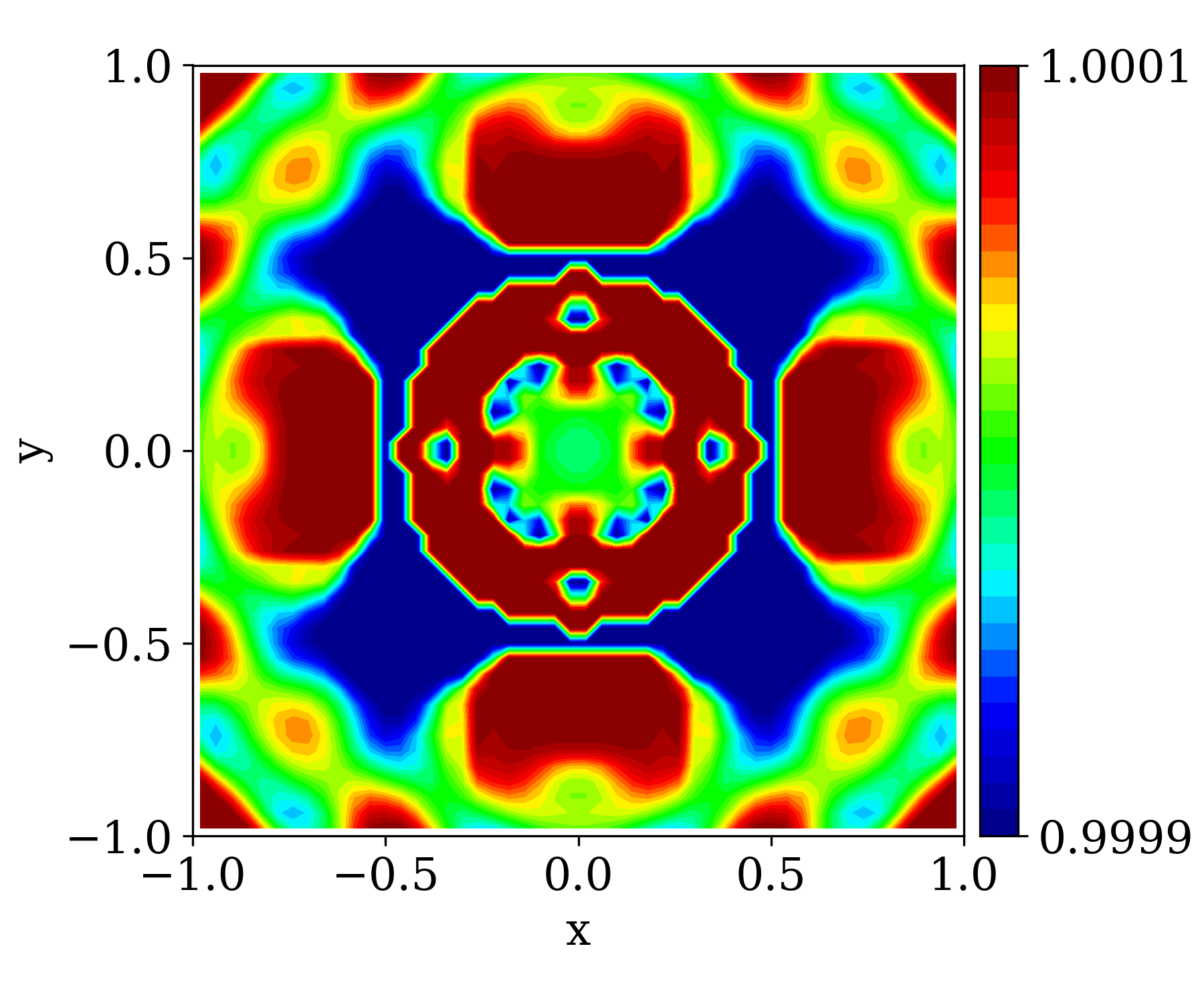}
\end{subfigure}
\hfill
\begin{subfigure}[t]{0.31\textwidth}
    \centering
    \includegraphics[width=\textwidth]
    {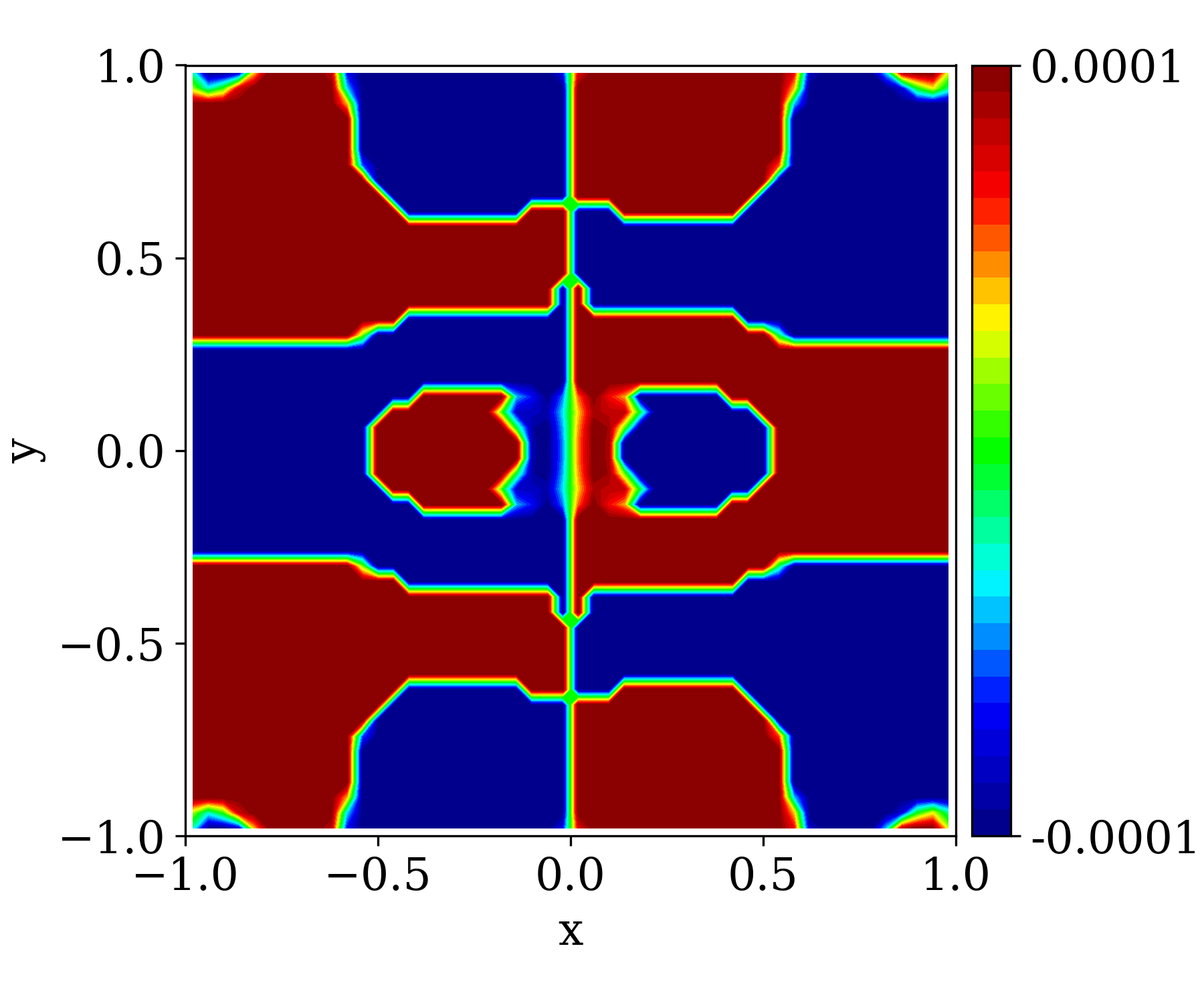}
\end{subfigure}
\hfill
\begin{subfigure}[t]{0.31\textwidth}
    \centering
    \includegraphics[width=\textwidth]
    {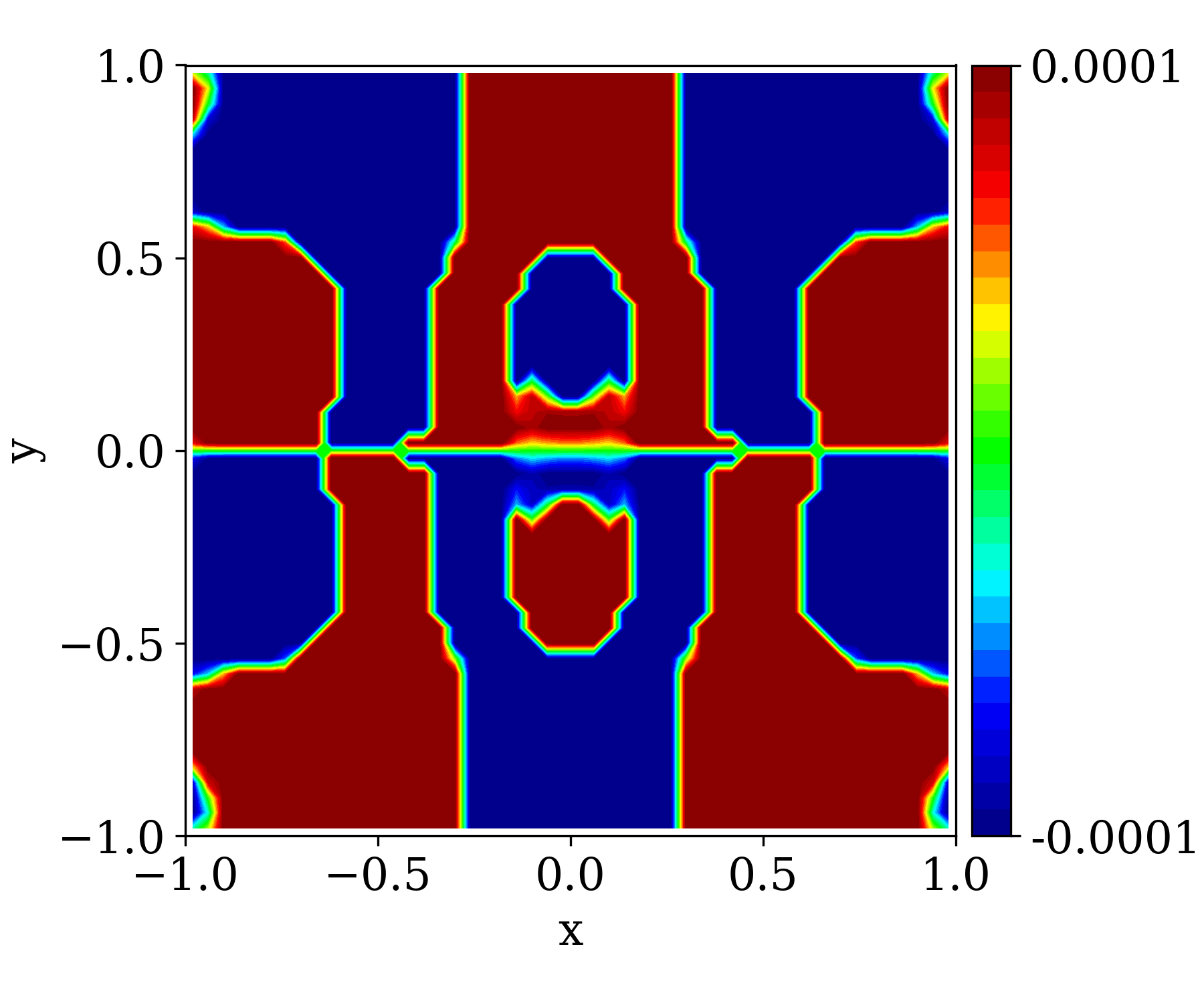}
\end{subfigure}

\vspace{0.25cm}

\begin{subfigure}[t]{0.31\textwidth}
    \centering
    \includegraphics[width=\textwidth]
    {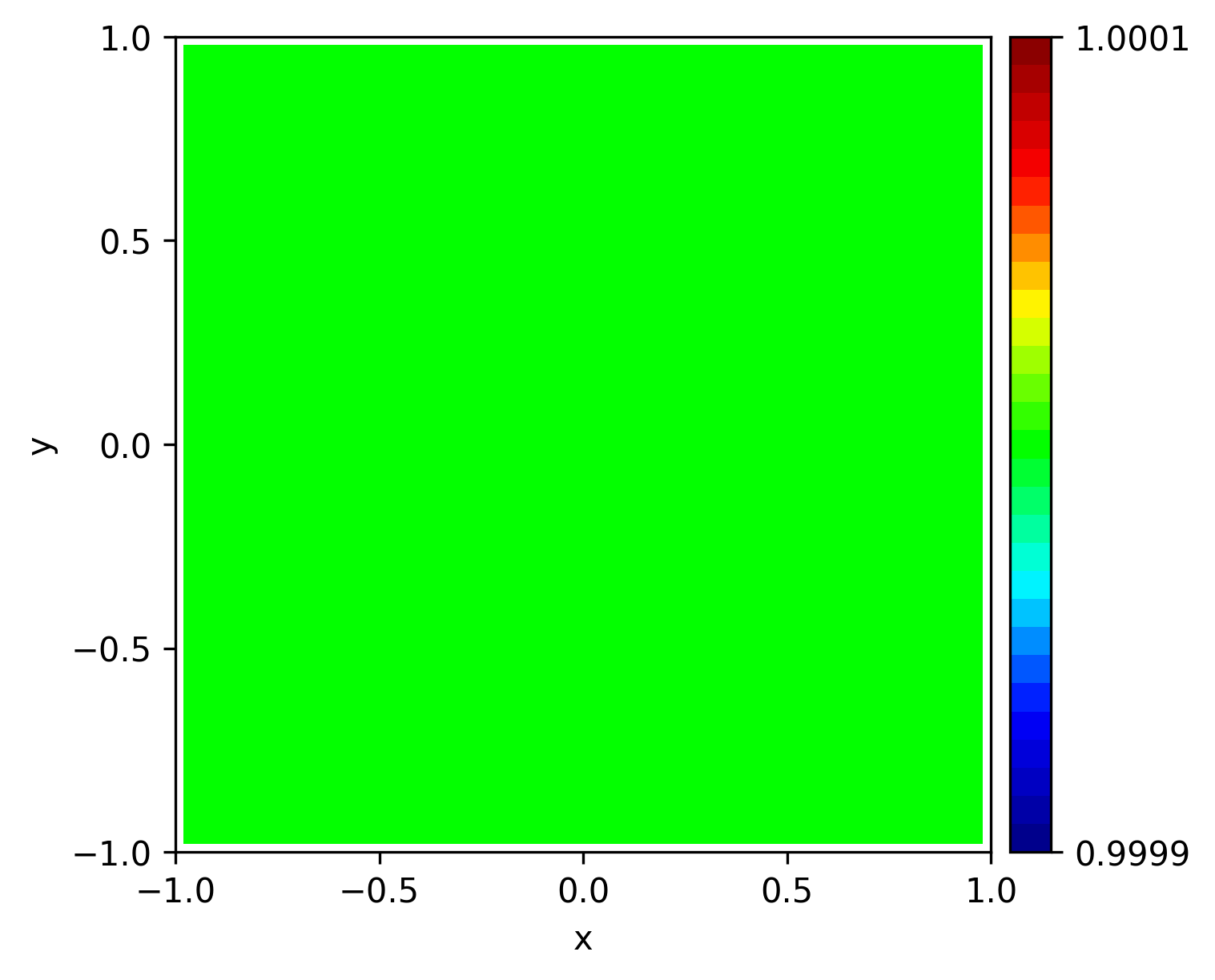}
\end{subfigure}
\hfill
\begin{subfigure}[t]{0.31\textwidth}
    \centering
    \includegraphics[width=\textwidth]
    {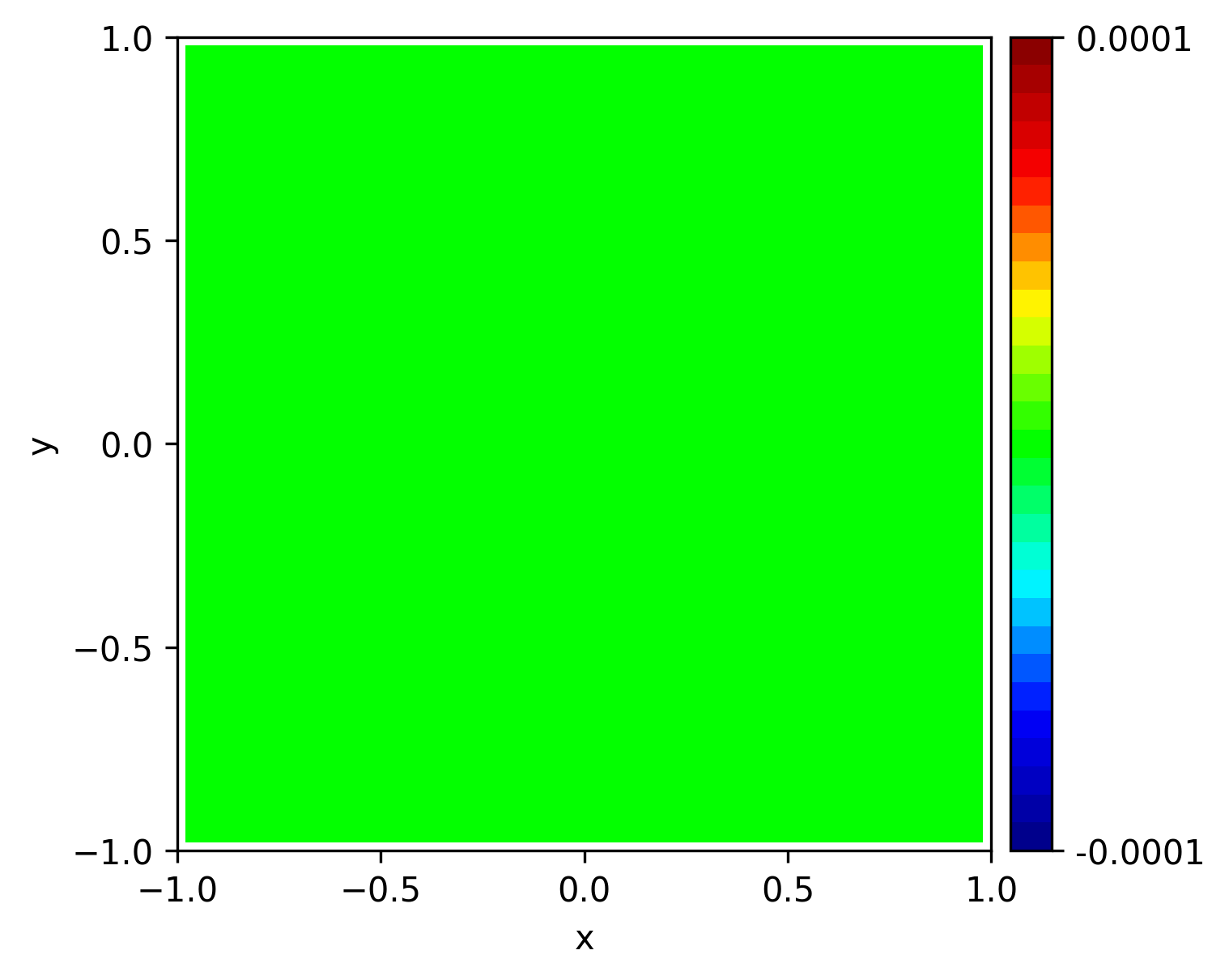}
\end{subfigure}
\hfill
\begin{subfigure}[t]{0.31\textwidth}
    \centering
    \includegraphics[width=\textwidth]
    {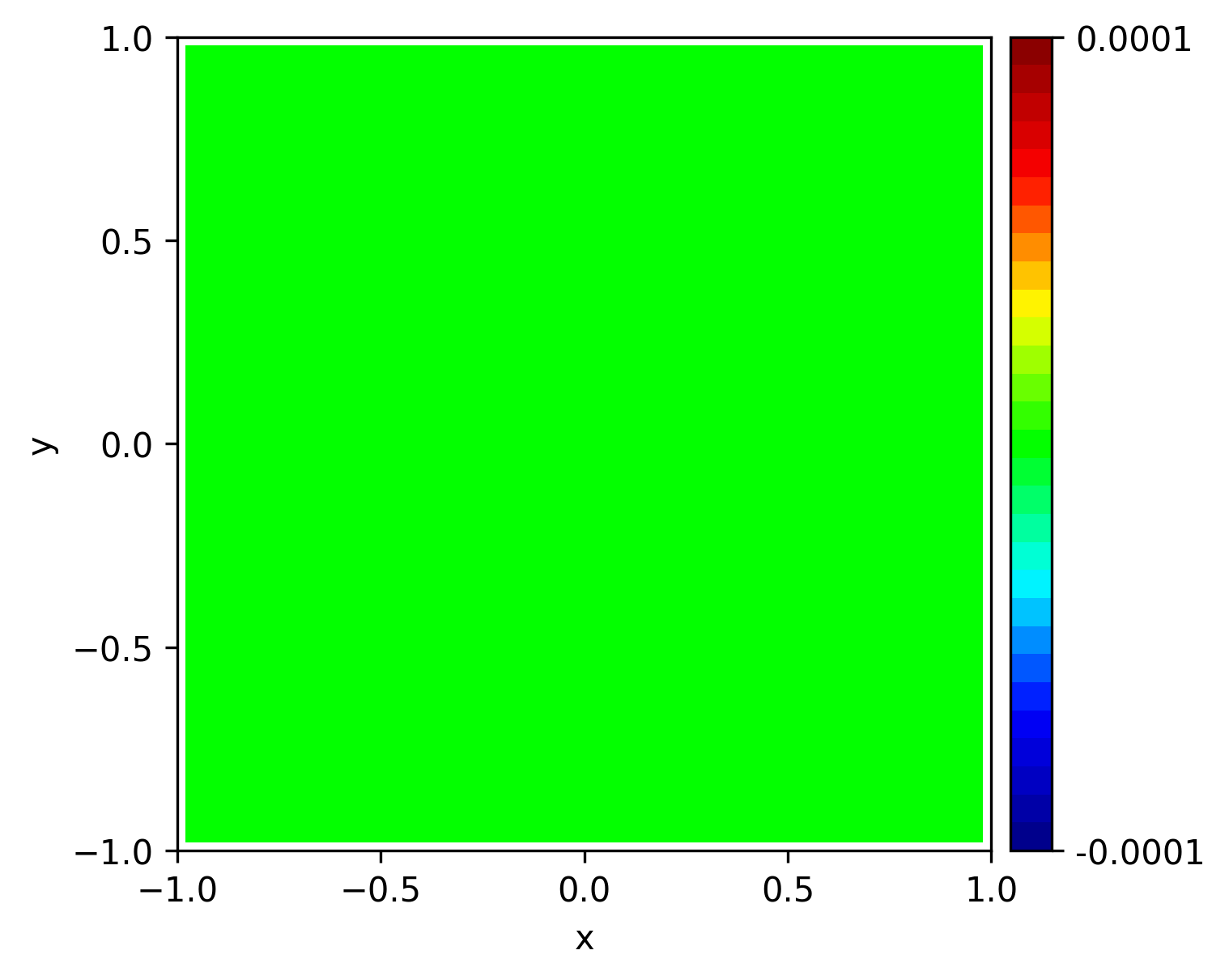}
\end{subfigure}

\caption{Example~\ref{ex:stationary2d}.
Stationary lake-at-rest solution over the continuous
bottom at $t=1$ with $\Delta x=\Delta y=0.04$.
The top row shows the non-well-balanced MH results
and the bottom row the corresponding well-balanced
results. From left to right: $H$, $hu$, and $hv$.}
\label{fig:stationary_continuous}
\end{figure}

Figure~\ref{fig:stationary_continuous} compares the
solutions obtained using the WB and NWB formulations.
The WB scheme preserves the constant free-surface
elevation and zero discharges, whereas the NWB scheme
generates spurious perturbations due to the imbalance
between the numerical fluxes and the discretized
bed-slope source term.

The second configuration uses a discontinuous bottom,
\[
z(x,y)=
\begin{cases}
0.5, & |x|\leq0.5,\ |y|\leq0.5,\\
0, & \text{otherwise}.
\end{cases}
\]

\begin{figure}[htbp]
\centering

\begin{subfigure}[t]{0.31\textwidth}
    \centering
    \includegraphics[width=\textwidth]
    {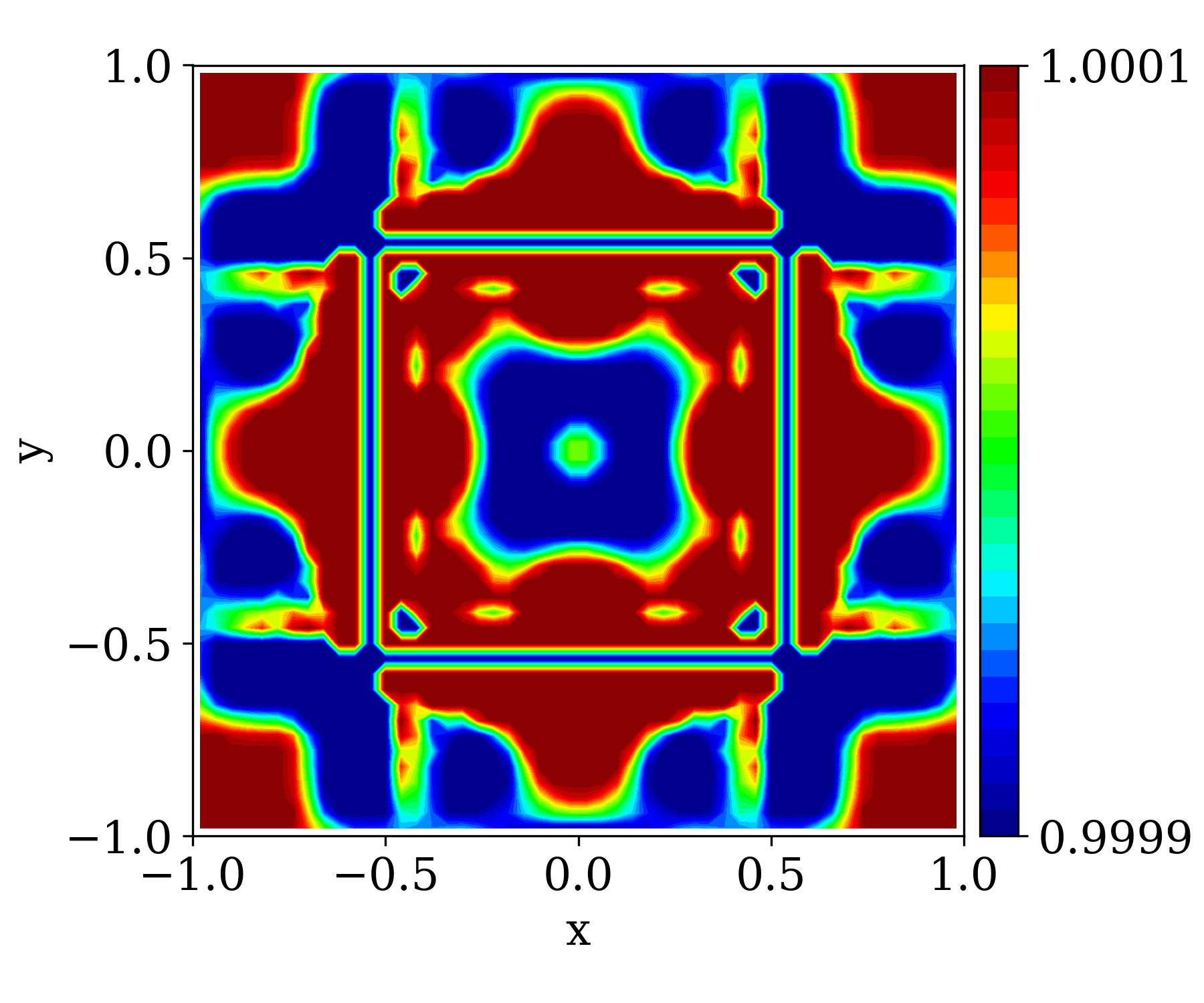}
\end{subfigure}
\hfill
\begin{subfigure}[t]{0.31\textwidth}
    \centering
    \includegraphics[width=\textwidth]
    {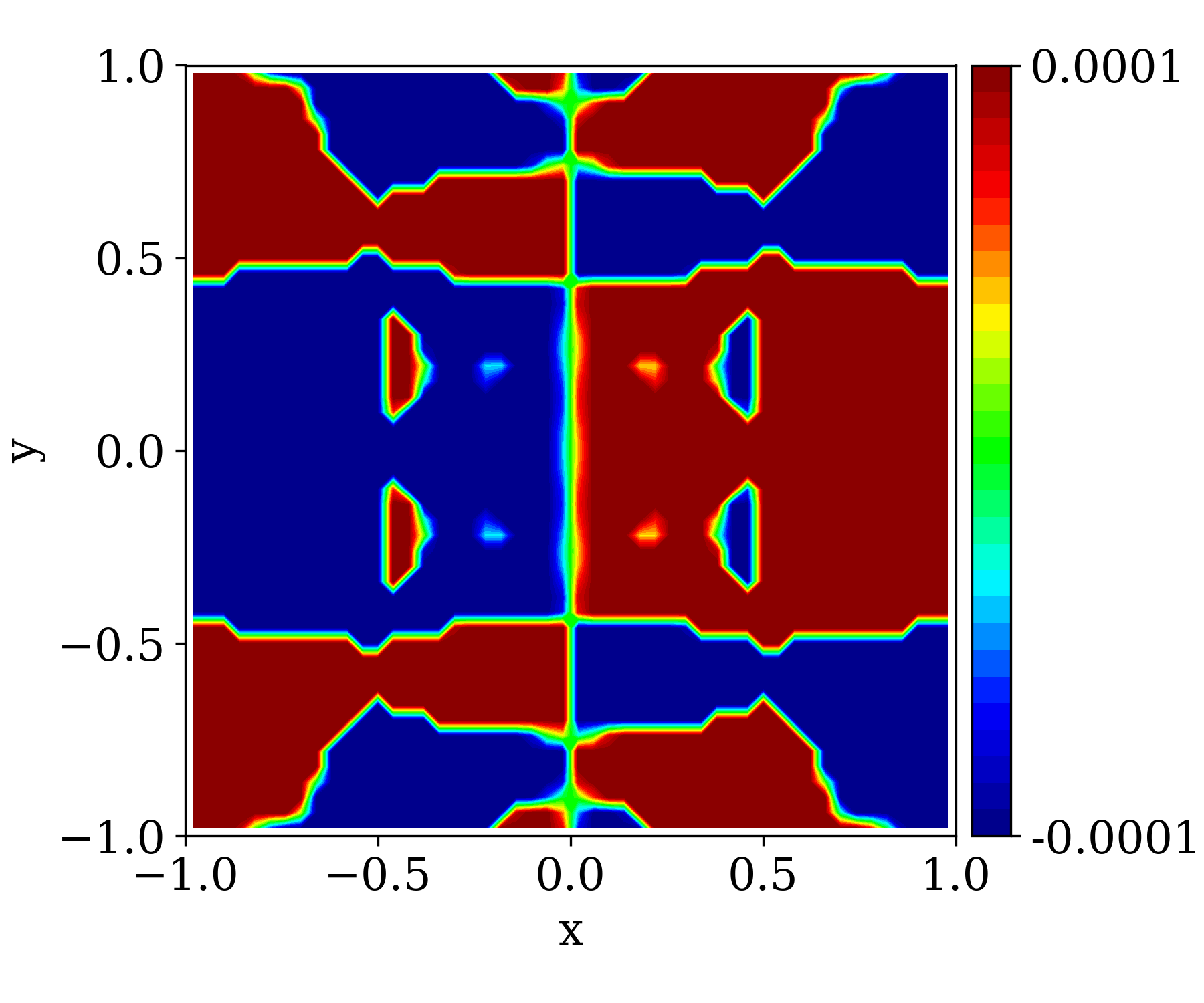}
\end{subfigure}
\hfill
\begin{subfigure}[t]{0.31\textwidth}
    \centering
    \includegraphics[width=\textwidth]
    {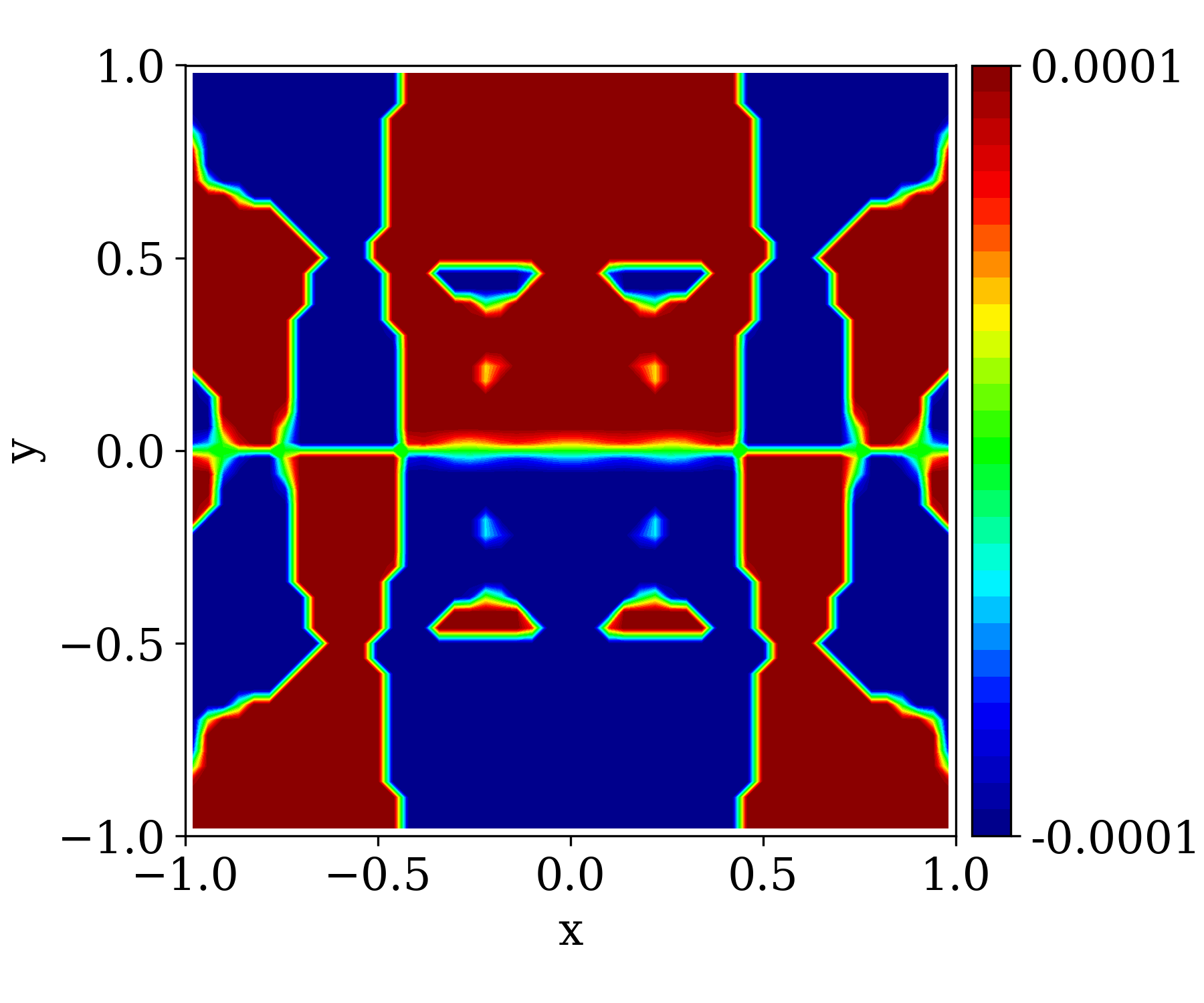}
\end{subfigure}

\vspace{0.25cm}

\begin{subfigure}[t]{0.31\textwidth}
    \centering
    \includegraphics[width=\textwidth]
    {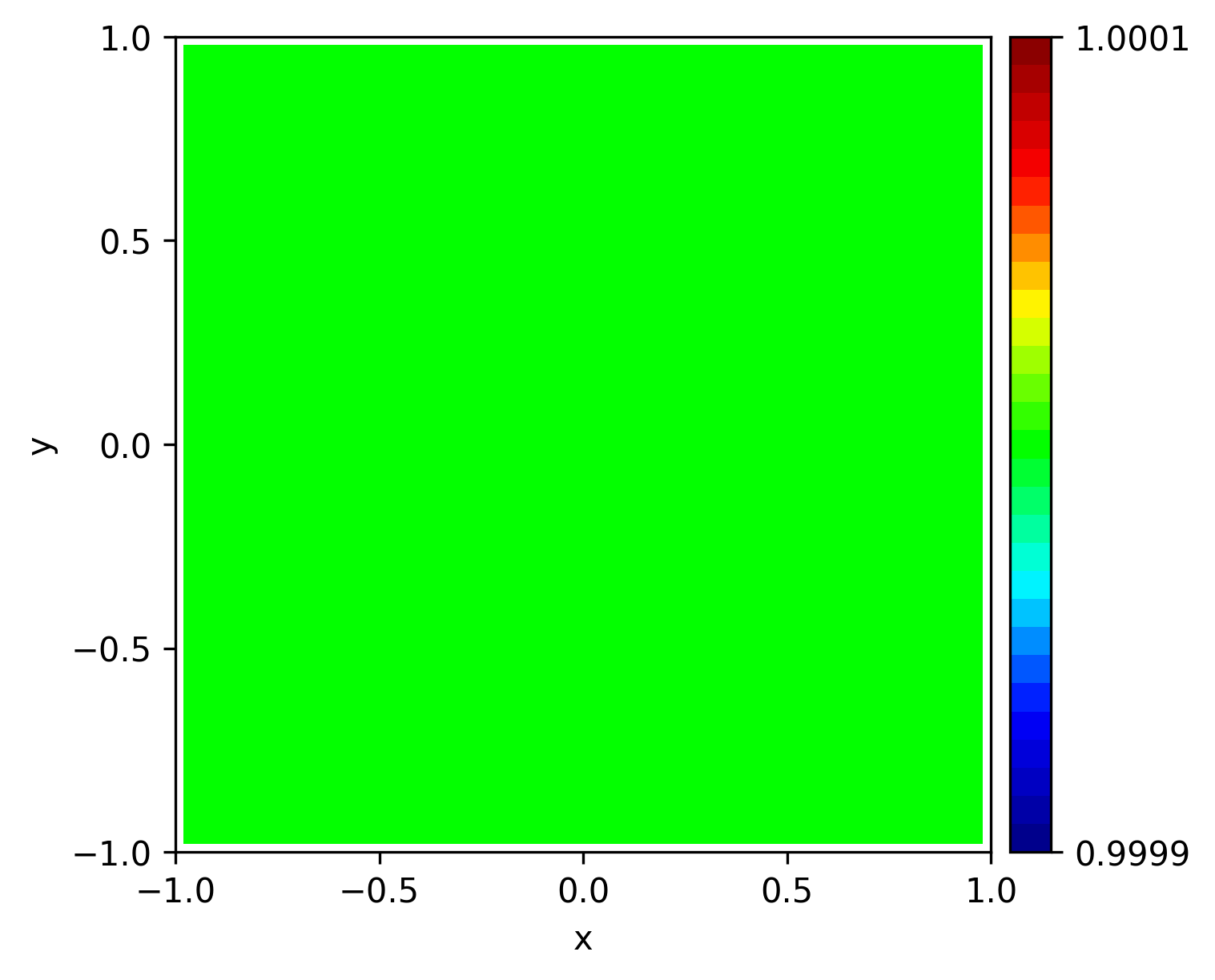}
\end{subfigure}
\hfill
\begin{subfigure}[t]{0.31\textwidth}
    \centering
    \includegraphics[width=\textwidth]
    {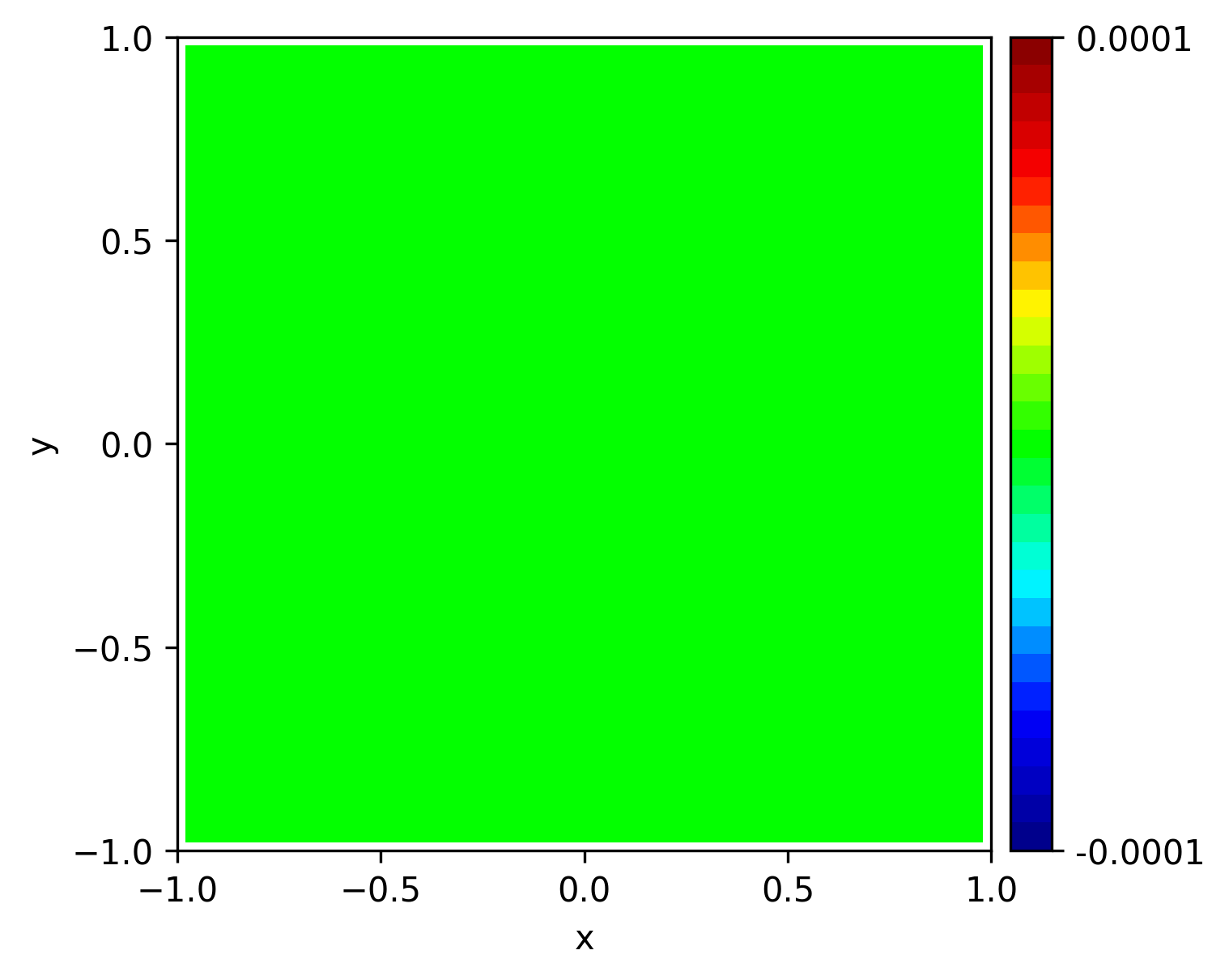}
\end{subfigure}
\hfill
\begin{subfigure}[t]{0.31\textwidth}
    \centering
    \includegraphics[width=\textwidth]
    {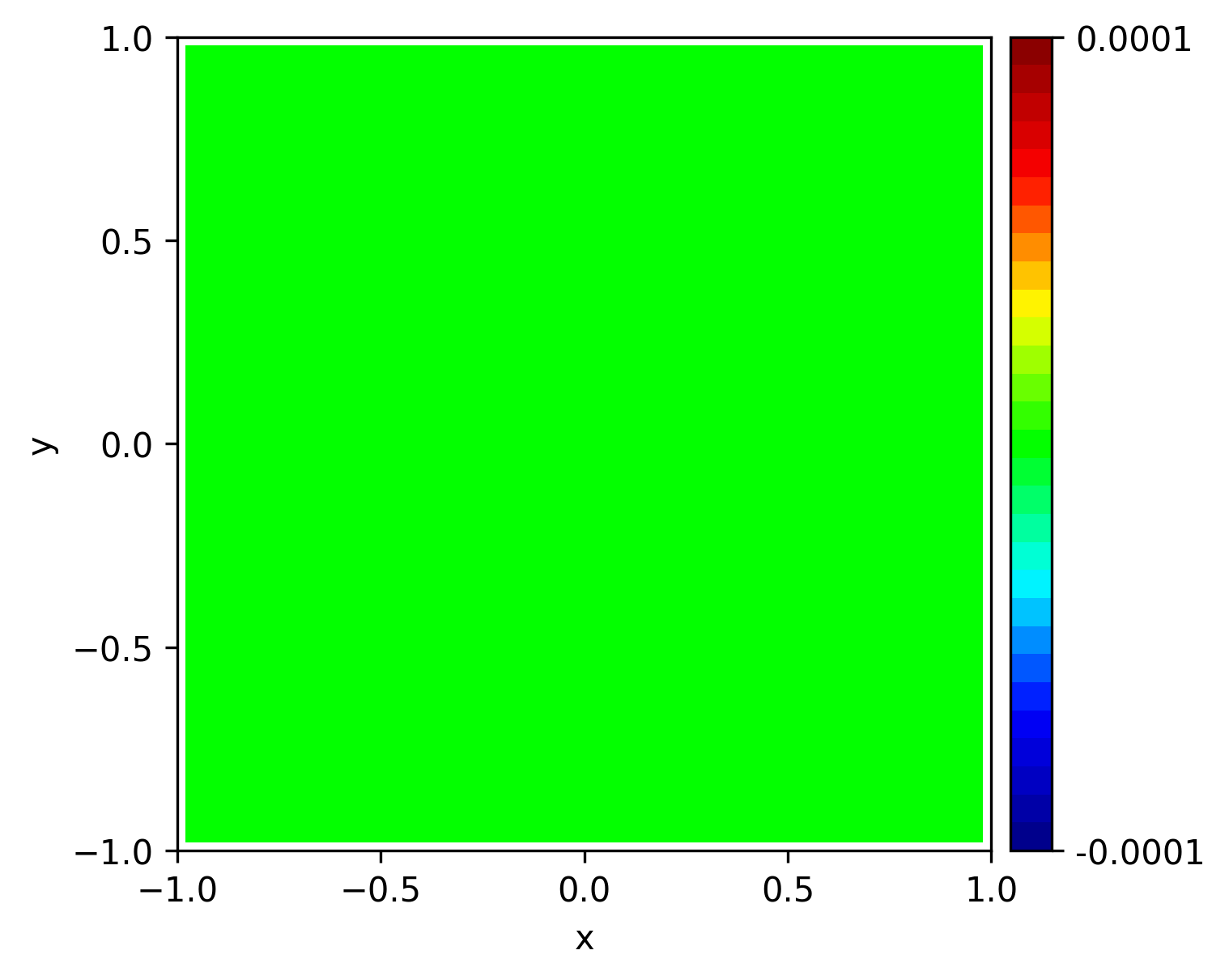}
\end{subfigure}

\caption{Example~\ref{ex:stationary2d}.
Stationary lake-at-rest solution over the discontinuous
bottom at $t=1$ with $\Delta x=\Delta y=0.04$.
The top row shows the non-well-balanced MH results
and the bottom row the corresponding well-balanced
results. From left to right: $H$, $hu$, and $hv$.}
\label{fig:stationary_discontinuous}
\end{figure}

As shown in Figure~\ref{fig:stationary_discontinuous},
the WB formulation also preserves the stationary
equilibrium across the bottom discontinuities,
whereas the NWB scheme generates spurious perturbations
near the bottom jumps.
To quantify the preservation of the lake-at-rest
equilibrium, the $L^1$ and $L^\infty$ errors in
$H$, $hu$, and $hv$ obtained using the WB scheme
at $t=1$ are reported in
Table~\ref{tab:stationary_errors}.
\begin{table}[!htbp]
\centering
\footnotesize
\caption{Example~\ref{ex:stationary2d}.
Numerical errors in the $L^1$ and $L^\infty$ norms
for the stationary lake-at-rest solution at $t=1$.}
\label{tab:stationary_errors}

\begin{tabular}{lcccccc}
\toprule
&
\multicolumn{2}{c}{$H=h+z$} &
\multicolumn{2}{c}{$hu$} &
\multicolumn{2}{c}{$hv$} \\

\cmidrule(lr){2-3}
\cmidrule(lr){4-5}
\cmidrule(lr){6-7}

&
$L^1$ &
$L^\infty$ &
$L^1$ &
$L^\infty$ &
$L^1$ &
$L^\infty$ \\

\midrule

Continuous bottom
& $2.069\mathrm{E}{-17}$ & $4.441\mathrm{E}{-16}$
& $5.909\mathrm{E}{-16}$ & $7.298\mathrm{E}{-15}$
& $5.909\mathrm{E}{-16}$ & $7.298\mathrm{E}{-15}$ \\

Discontinuous bottom
& $0$ & $0$
& $0$ & $0$
& $0$ & $0$ \\

\bottomrule
\end{tabular}
\end{table}

For the continuous bottom, the errors remain at the
level of floating-point roundoff, while for the
discontinuous bottom the computed errors are identically
zero. These results confirm that the proposed MH--HR
scheme preserves fully wet lake-at-rest equilibria
over both continuous and discontinuous bottom topographies.

\end{example}

\begin{example}{Lake at rest with wet--dry fronts}
\label{ex:stationary_wetdry}

This test assesses the well-balanced property of the
proposed scheme for a partially wet lake-at-rest
equilibrium, following the benchmark considered
in~\cite{hwang2026}.

The computational domain is
\[
\Omega=[0,40]\times[0,20]~\mathrm{m},
\]
discretized into a uniform $100\times50$ Cartesian grid,
with $\Delta x=\Delta y=0.4~\mathrm{m}$.
Reflective solid-wall boundary conditions are imposed
on all four boundaries, and the solution is evolved
until $t=50~\mathrm{s}$.
The bottom topography is defined by
\[
z(x,y)=\max\{z_1(x,y),z_2(x,y),z_3(x,y),0\},
\]
where the conical island is given by
\[
z_1(x,y)=
\begin{cases}
0.625, & r\leq1.1,\\
0.25(3.6-r), & 1.1<r\leq3.6,\\
0, & \text{otherwise},
\end{cases}
\qquad
r=\sqrt{(x-30)^2+(y-10)^2}.
\]

Two mild Gaussian humps are defined by
\[
z_2(x,y)
=
0.2\exp\!\left[
-0.25(x-20)^2-0.25(y-6)^2
\right],
\]
and
\[
z_3(x,y)
=
0.2\exp\!\left[
-0.25(x-20)^2-0.25(y-14)^2
\right].
\]

The initial conditions correspond to a lake at rest
with equilibrium water level $H_0=0.3~\mathrm{m}$,
\[
H(x,y,0)=\max\{H_0,z(x,y)\},
\]
\[
h(x,y,0)=\max\{H_0-z(x,y),0\},
\qquad
u(x,y,0)=v(x,y,0)=0.
\]

The two Gaussian humps remain submerged, while the
conical island emerges above the equilibrium water
level, giving rise to a stationary wet--dry interface
along $z(x,y)=H_0$.
The exact stationary solution is therefore
\[
H(x,y,t)=\max\{H_0,z(x,y)\},
\qquad
hu(x,y,t)=hv(x,y,t)=0.
\]

The stationary solution is computed using both the
WB and NWB formulations.

\begin{figure}[htbp]
\centering

\begin{subfigure}[t]{0.33\textwidth}
    \centering
    \includegraphics[width=\textwidth]
    {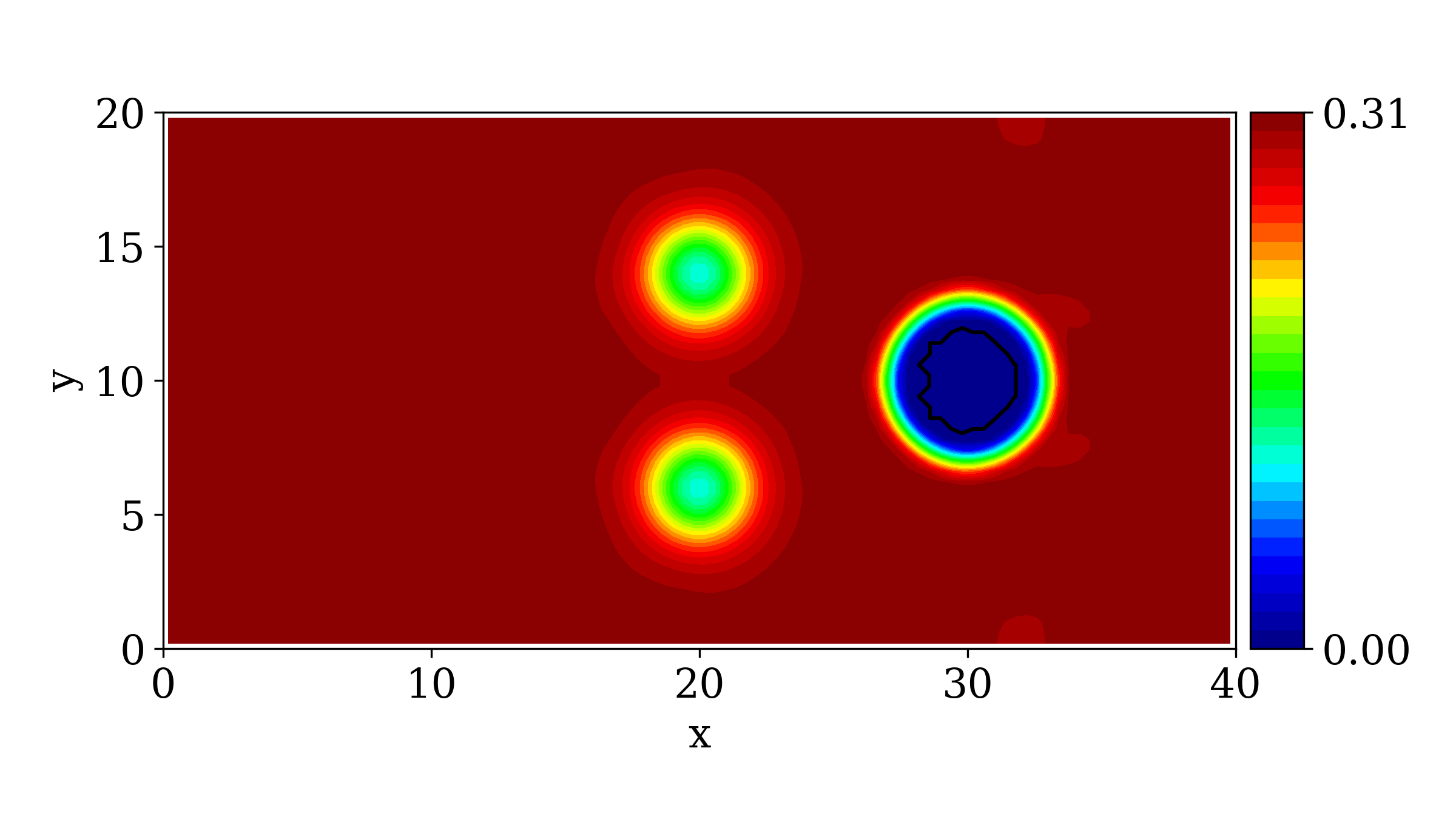}
\end{subfigure}
\hfill
\begin{subfigure}[t]{0.33\textwidth}
    \centering
    \includegraphics[width=\textwidth]
    {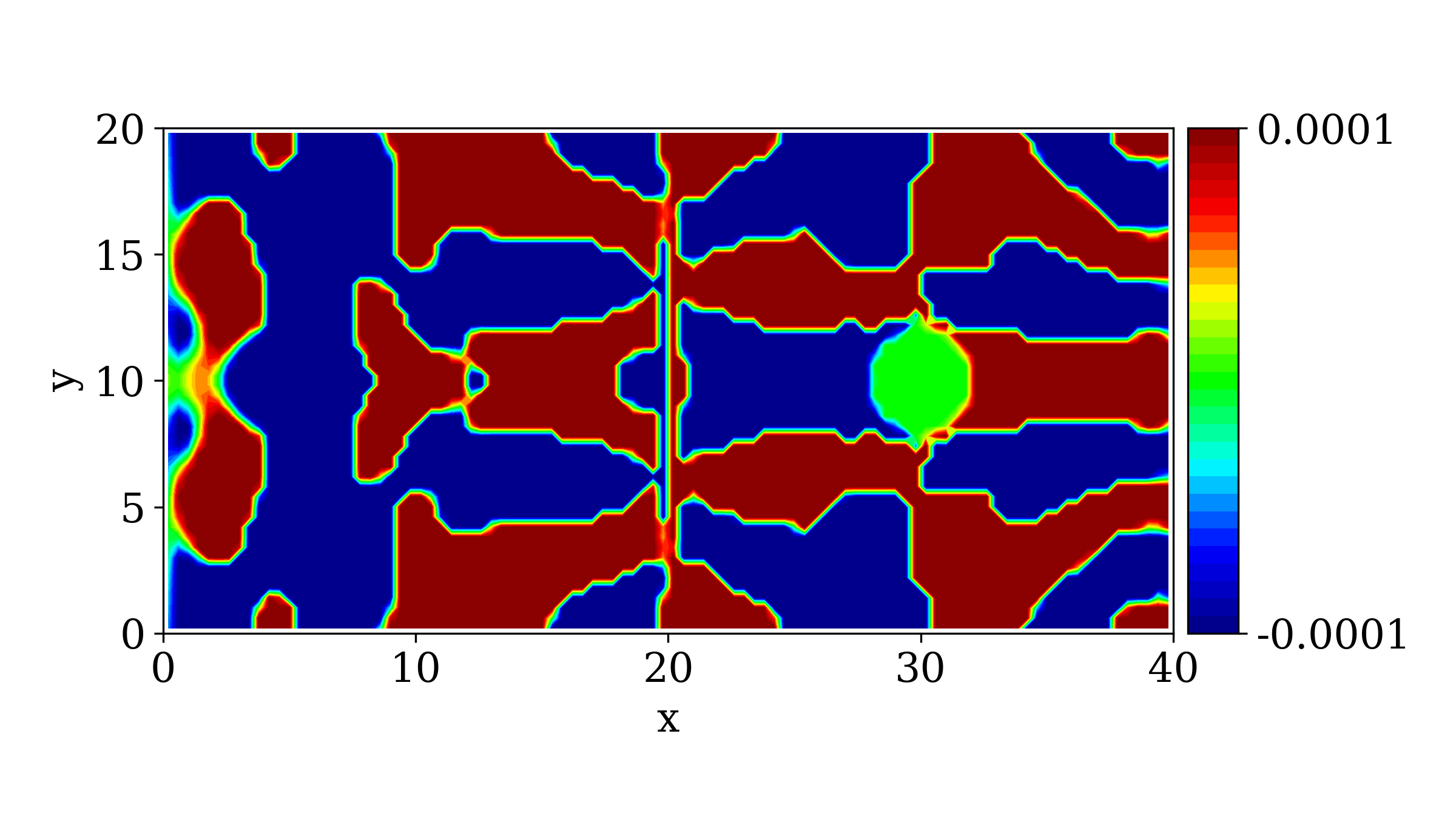}
\end{subfigure}
\hfill
\begin{subfigure}[t]{0.33\textwidth}
    \centering
    \includegraphics[width=\textwidth]
    {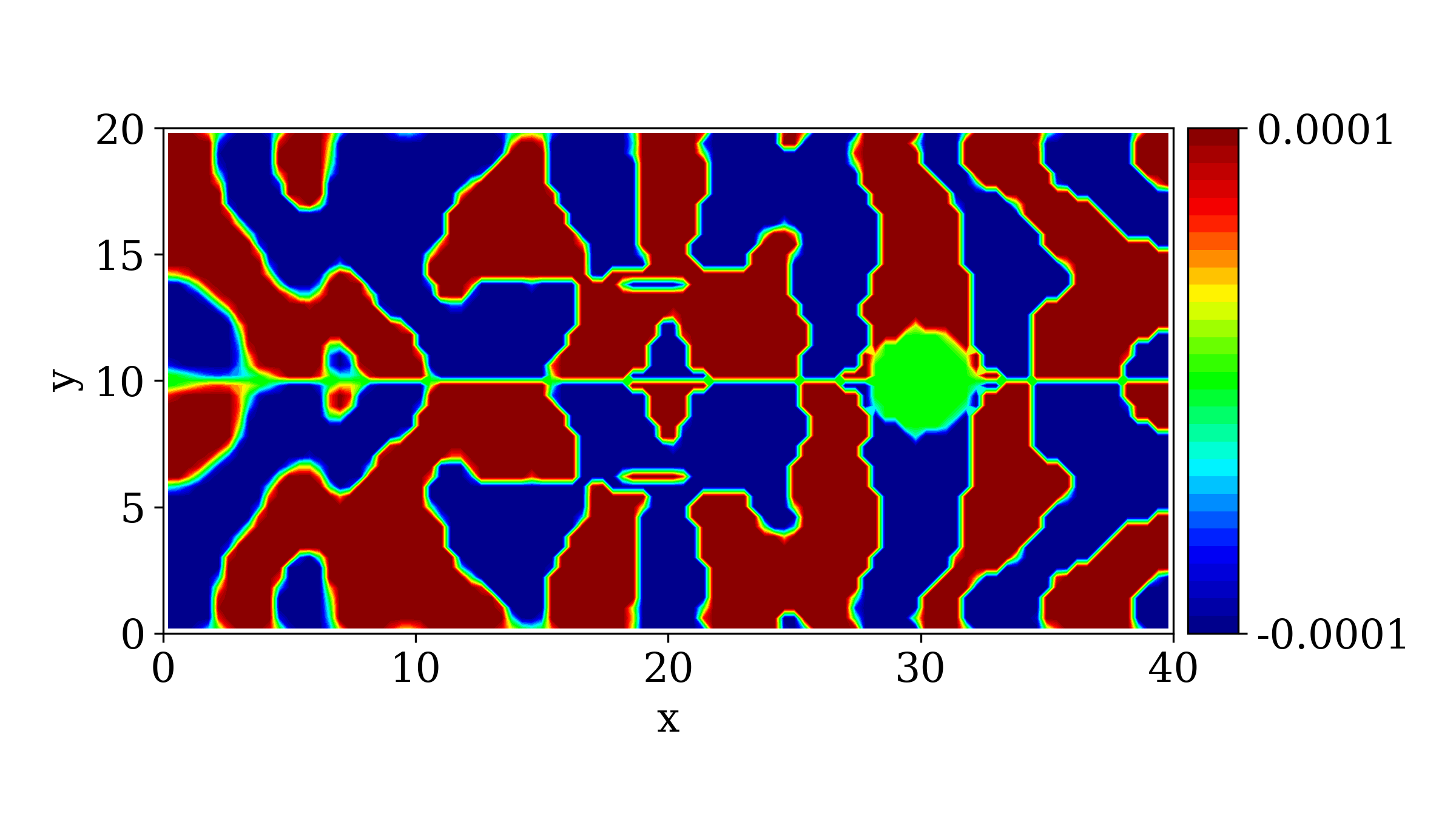}
\end{subfigure}

\vspace{0.25cm}

\begin{subfigure}[t]{0.33\textwidth}
    \centering
    \includegraphics[width=\textwidth]
    {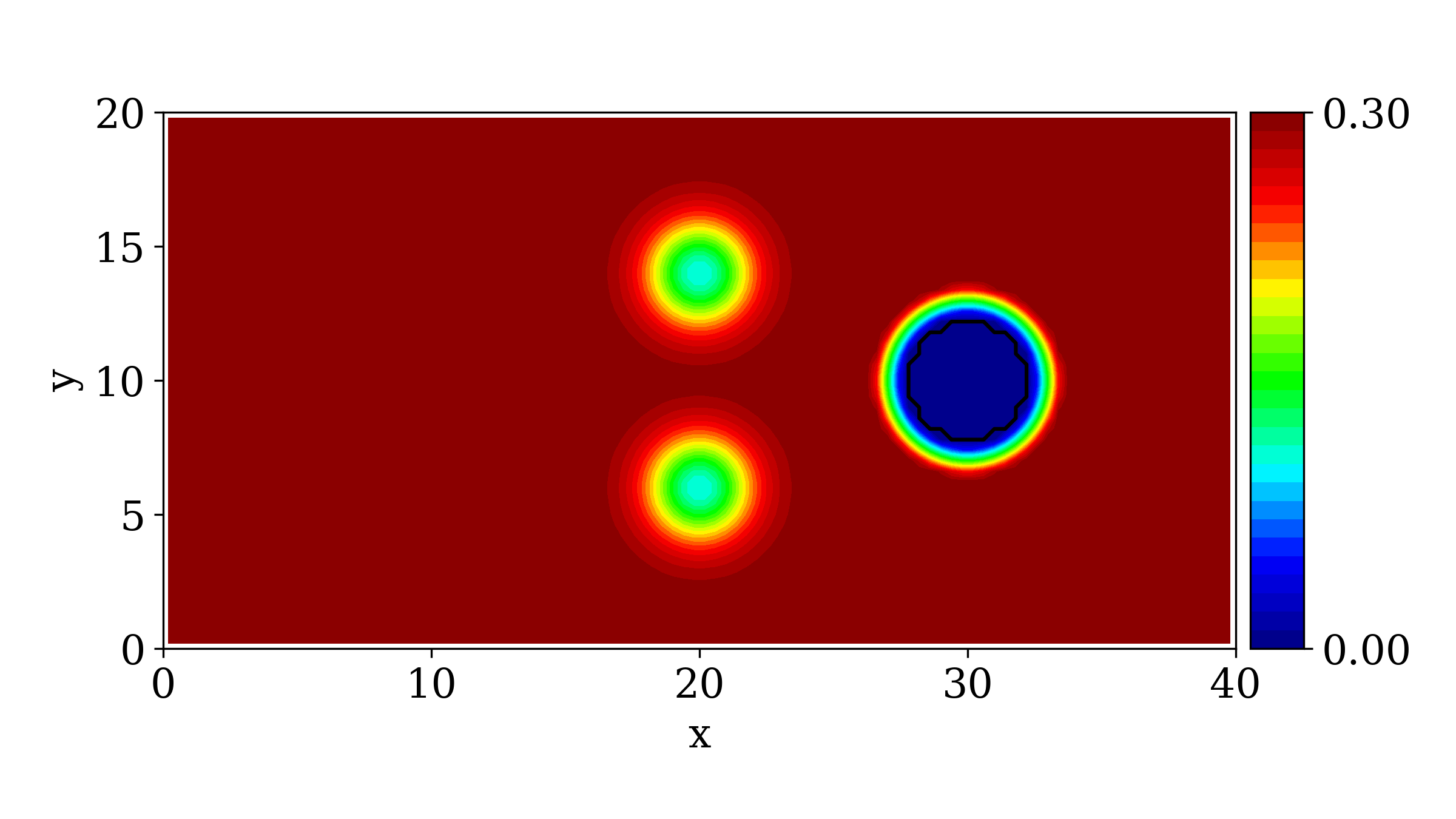}
\end{subfigure}
\hfill
\begin{subfigure}[t]{0.33\textwidth}
    \centering
    \includegraphics[width=\textwidth]
    {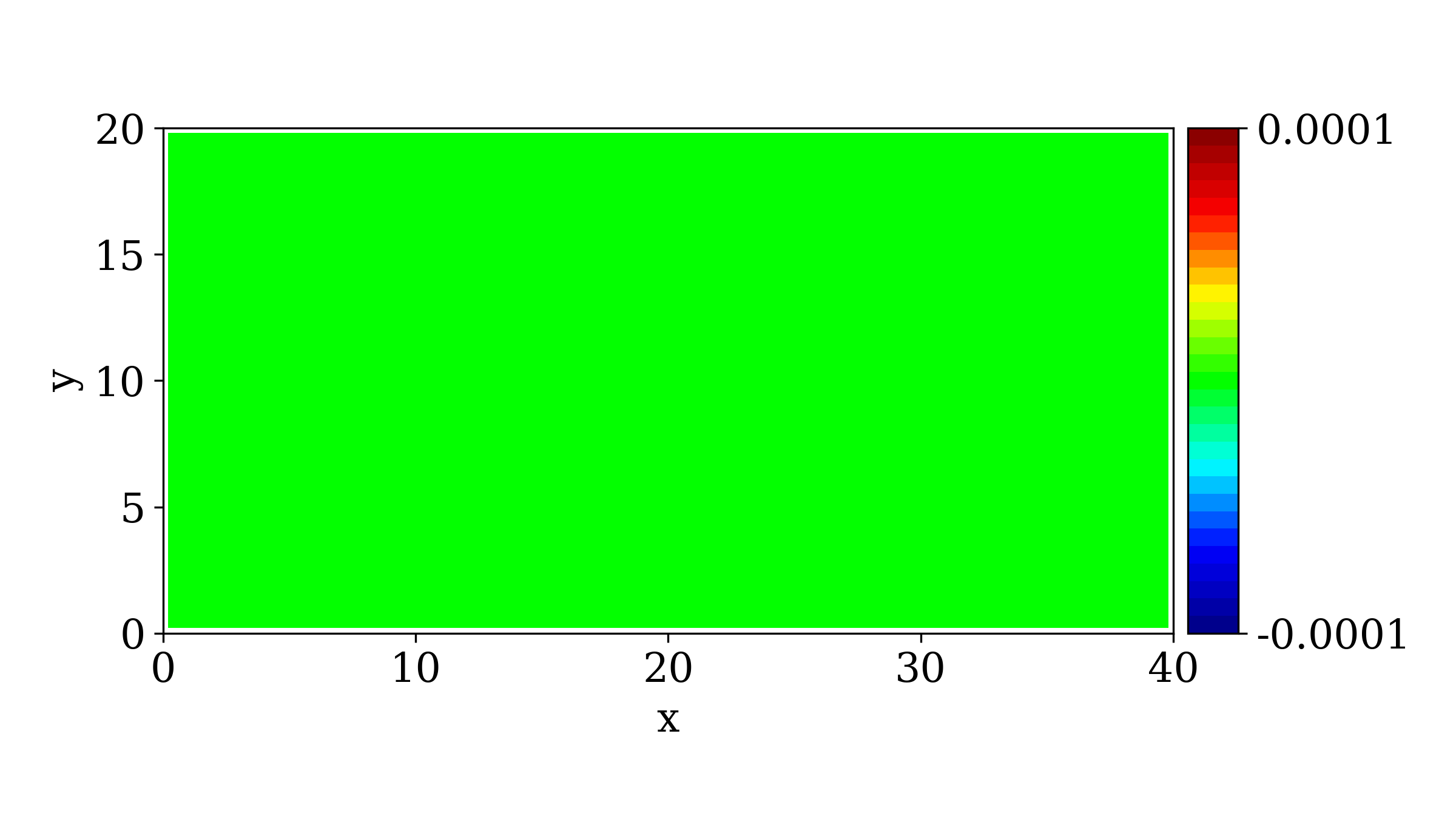}
\end{subfigure}
\hfill
\begin{subfigure}[t]{0.33\textwidth}
    \centering
    \includegraphics[width=\textwidth]
    {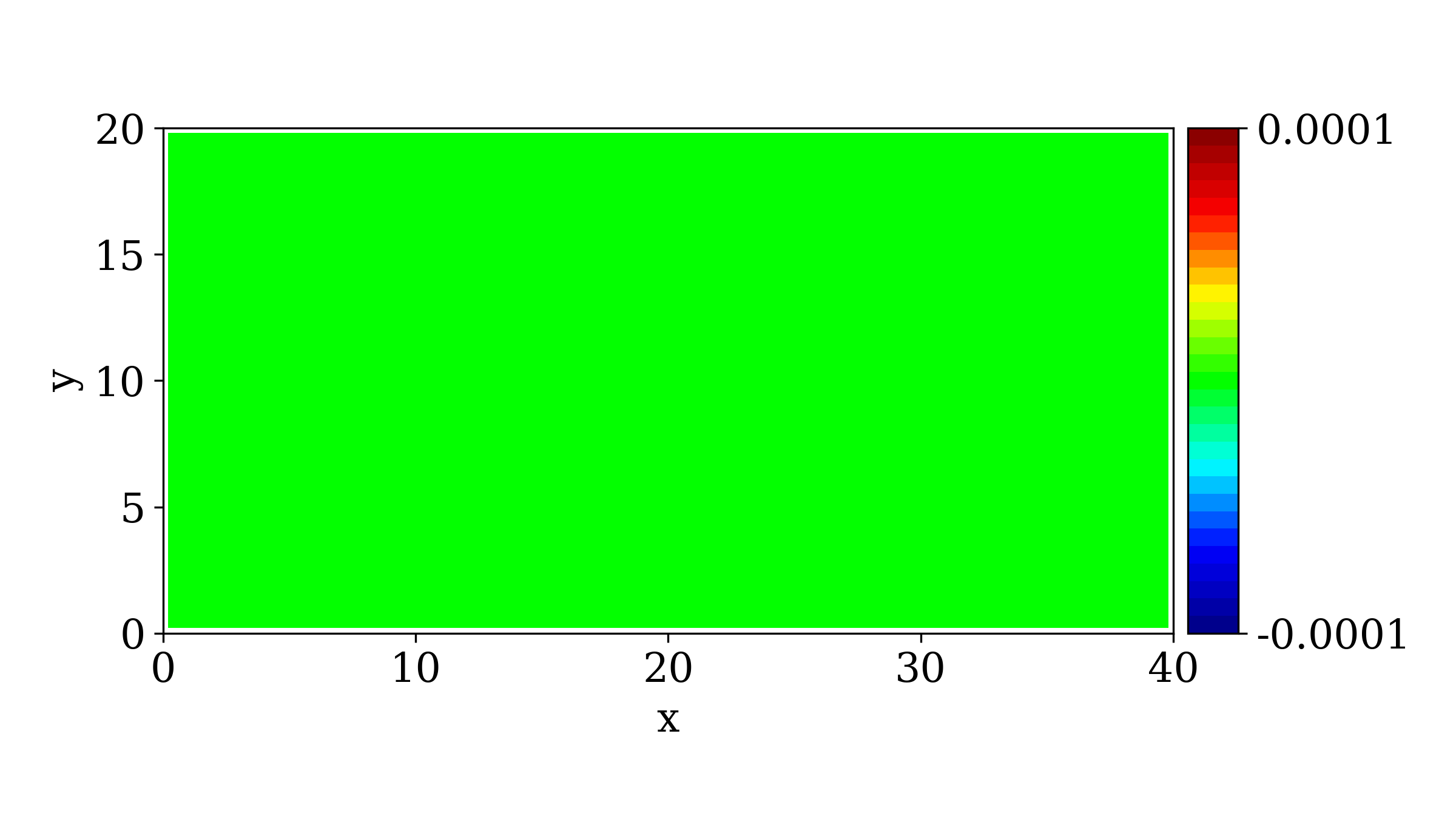}
\end{subfigure}

\caption{Example~\ref{ex:stationary_wetdry}.
Stationary lake-at-rest solution with wet--dry fronts
at $t=50~\mathrm{s}$ with
$\Delta x=\Delta y=0.4~\mathrm{m}$.
The top row shows the non-well-balanced MH results
and the bottom row the corresponding well-balanced
results. From left to right: water depth $h$ and
discharges $hu$ and $hv$.}
\label{fig:stationary_wetdry}
\end{figure}
Figure~\ref{fig:stationary_wetdry} compares the numerical
results obtained using the two formulations.
The NWB scheme generates spurious perturbations in
the water depth and discharges, particularly in the
vicinity of the wet--dry interface.
In contrast, the WB scheme preserves the stationary
water depth and zero discharges to within
floating-point roundoff.
To quantify the preservation of the stationary
equilibrium, the $L^1$ and $L^\infty$ errors in
$H$, $hu$, and $hv$ at $t=50~\mathrm{s}$ are reported
in Table~\ref{tab:stationary_wetdry_errors}.
\begin{table}[!htbp]
\centering
\footnotesize
\caption{Example~\ref{ex:stationary_wetdry}.
Numerical errors in the $L^1$ and $L^\infty$ norms
for the stationary lake-at-rest solution with
wet--dry fronts at $t=50~\mathrm{s}$.}
\label{tab:stationary_wetdry_errors}

\begin{tabular}{lcccccc}
\toprule
&
\multicolumn{2}{c}{$H=h+z$} &
\multicolumn{2}{c}{$hu$} &
\multicolumn{2}{c}{$hv$} \\

\cmidrule(lr){2-3}
\cmidrule(lr){4-5}
\cmidrule(lr){6-7}

&
$L^1$ &
$L^\infty$ &
$L^1$ &
$L^\infty$ &
$L^1$ &
$L^\infty$ \\

\midrule

NWB
& $1.267\times10^{-3}$ & $1.824\times10^{-2}$
& $4.361\times10^{-3}$ & $4.015\times10^{-2}$
& $3.714\times10^{-3}$ & $4.203\times10^{-2}$ \\

WB
& $8.462\times10^{-17}$ & $1.249\times10^{-14}$
& $7.334\times10^{-16}$ & $4.383\times10^{-15}$
& $3.935\times10^{-16}$ & $4.288\times10^{-15}$ \\

\bottomrule
\end{tabular}
\end{table}
The errors obtained using the WB scheme remain at
the level of floating-point roundoff, demonstrating
its ability to preserve the stationary equilibrium
even in the presence of dry regions.
Together with Example~\ref{ex:stationary2d},
these results confirm the well-balanced property of
the proposed MH--HR scheme for both fully wet and
partially wet lake-at-rest equilibria.
\end{example}

\begin{example}{Perturbation of a stationary solution}
\label{ex:perturbation2d}

We next examine the ability of the proposed scheme to
resolve small perturbations of a lake-at-rest equilibrium
over variable bottom topography, following the benchmark
considered in~\cite{YanTongChen2019_centralSWE}.
Such problems are particularly challenging for numerical
schemes that do not accurately balance the flux gradients
and bed-slope source terms, since spurious numerical
perturbations may obscure the physical disturbance
\cite{leveque1998,xingshu2006}.

The computational domain is
\[
\Omega=[0,2]\times[0,1],
\]
and the bottom topography consists of an isolated
elliptical hump defined by
\[
z(x,y)=0.8\exp\!\left(
-5(x-0.9)^2-50(y-0.5)^2
\right).
\]

The initial conditions are given by
\[
h(x,y,0)=
\begin{cases}
H_0-z(x,y)+\varepsilon,
& 0.05\leq x\leq0.15,\\
H_0-z(x,y),
& \text{otherwise},
\end{cases}
\]
where
\[
H_0=1,\qquad \varepsilon=0.01,
\qquad u(x,y,0)=v(x,y,0)=0.
\]

Thus, the initial free-surface elevation
$H(x,y,0)=h(x,y,0)+z(x,y)$ is constant except for
a small perturbation in the region
$0.05\leq x\leq0.15$.

The computations are performed on uniform Cartesian
grids of $100\times50$ and $200\times100$ cells,
corresponding to $\Delta x=\Delta y=0.02$ and
$0.01$, respectively. Transmissive boundary conditions
are imposed in the $x$-direction and periodic boundary
conditions in the $y$-direction. The solution is evolved
until $t=0.48$.
Figure~\ref{fig:perturbation2d} presents contour plots
of the free-surface elevation $H=h+z$ obtained using
the proposed MH--HR scheme on both grids at
$t=0.12$, $0.24$, $0.36$, and $0.48$.
\begin{figure}[htbp]
\centering

\begin{subfigure}[t]{0.49\textwidth}
    \centering
    \includegraphics[width=\textwidth]
    {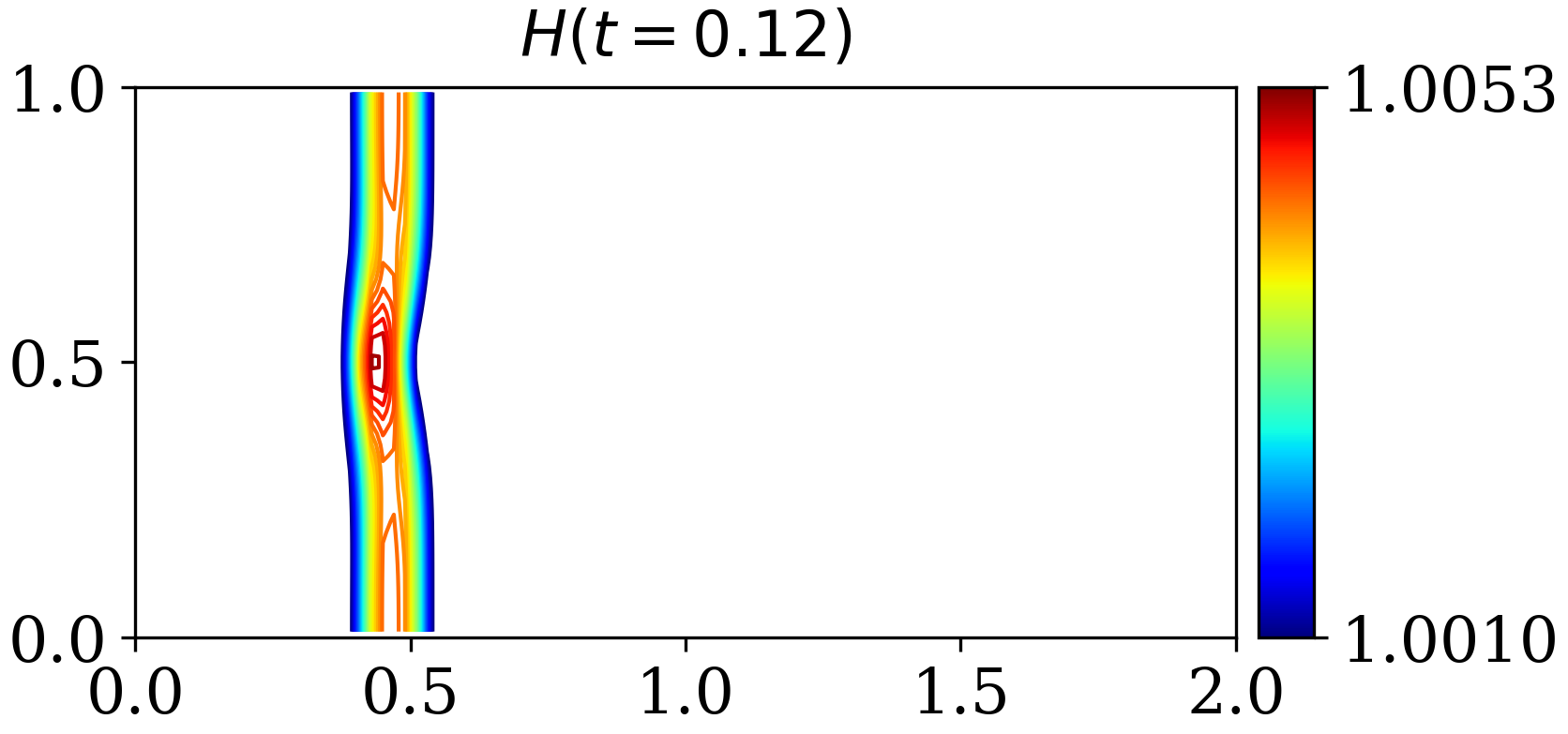}
\end{subfigure}
\hfill
\begin{subfigure}[t]{0.49\textwidth}
    \centering
    \includegraphics[width=\textwidth]
    {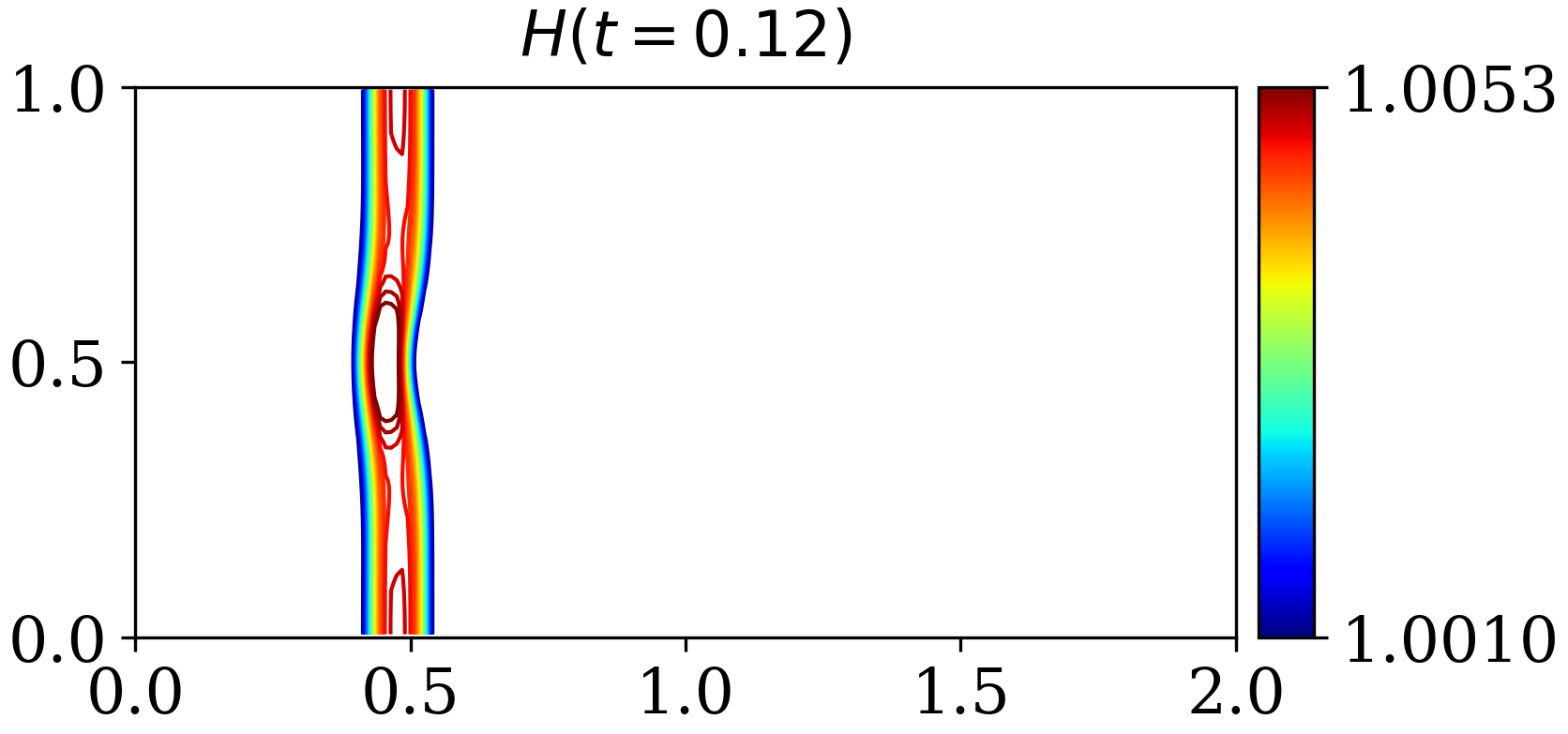}
\end{subfigure}

\vspace{0.15cm}

\begin{subfigure}[t]{0.49\textwidth}
    \centering
    \includegraphics[width=\textwidth]
    {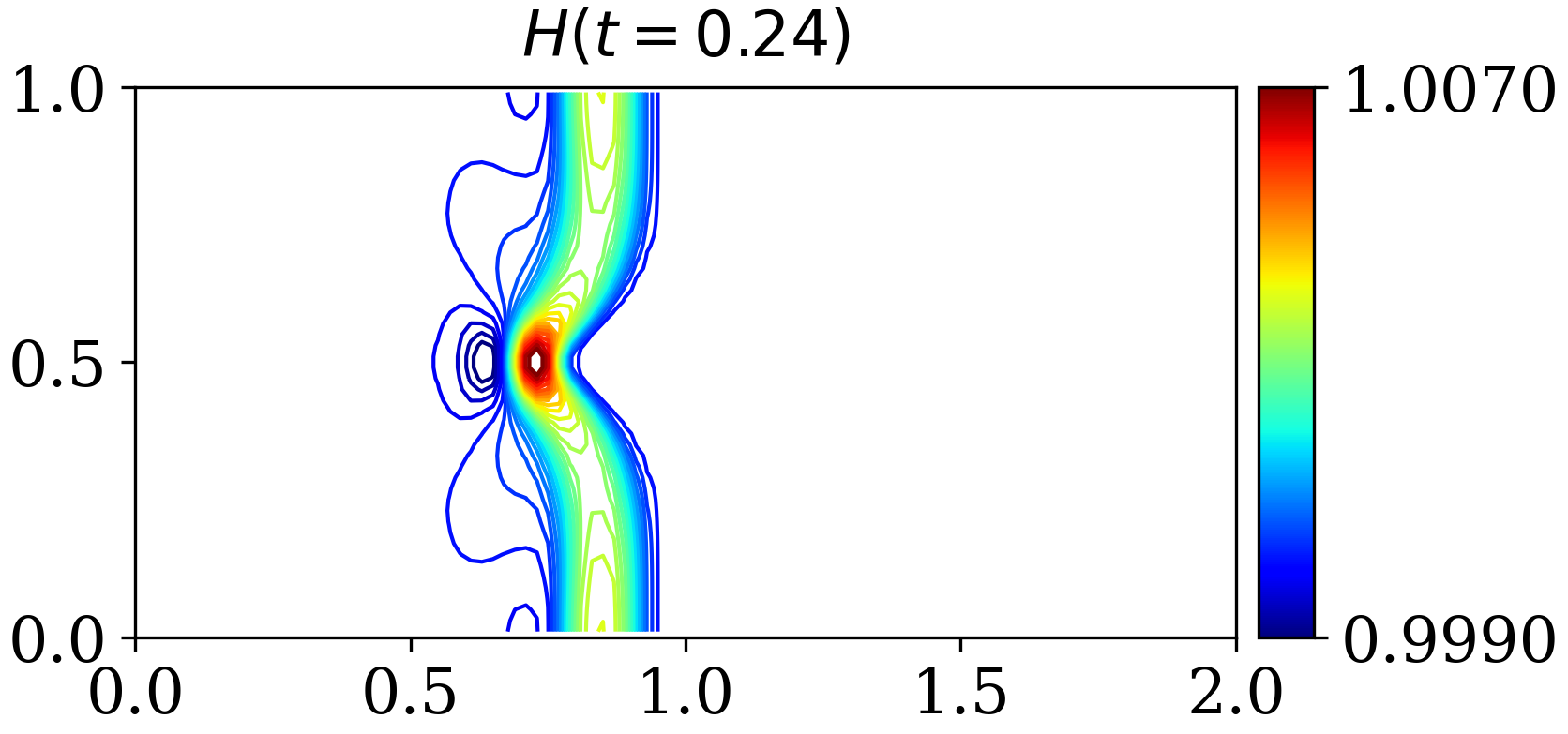}
\end{subfigure}
\hfill
\begin{subfigure}[t]{0.49\textwidth}
    \centering
    \includegraphics[width=\textwidth]
    {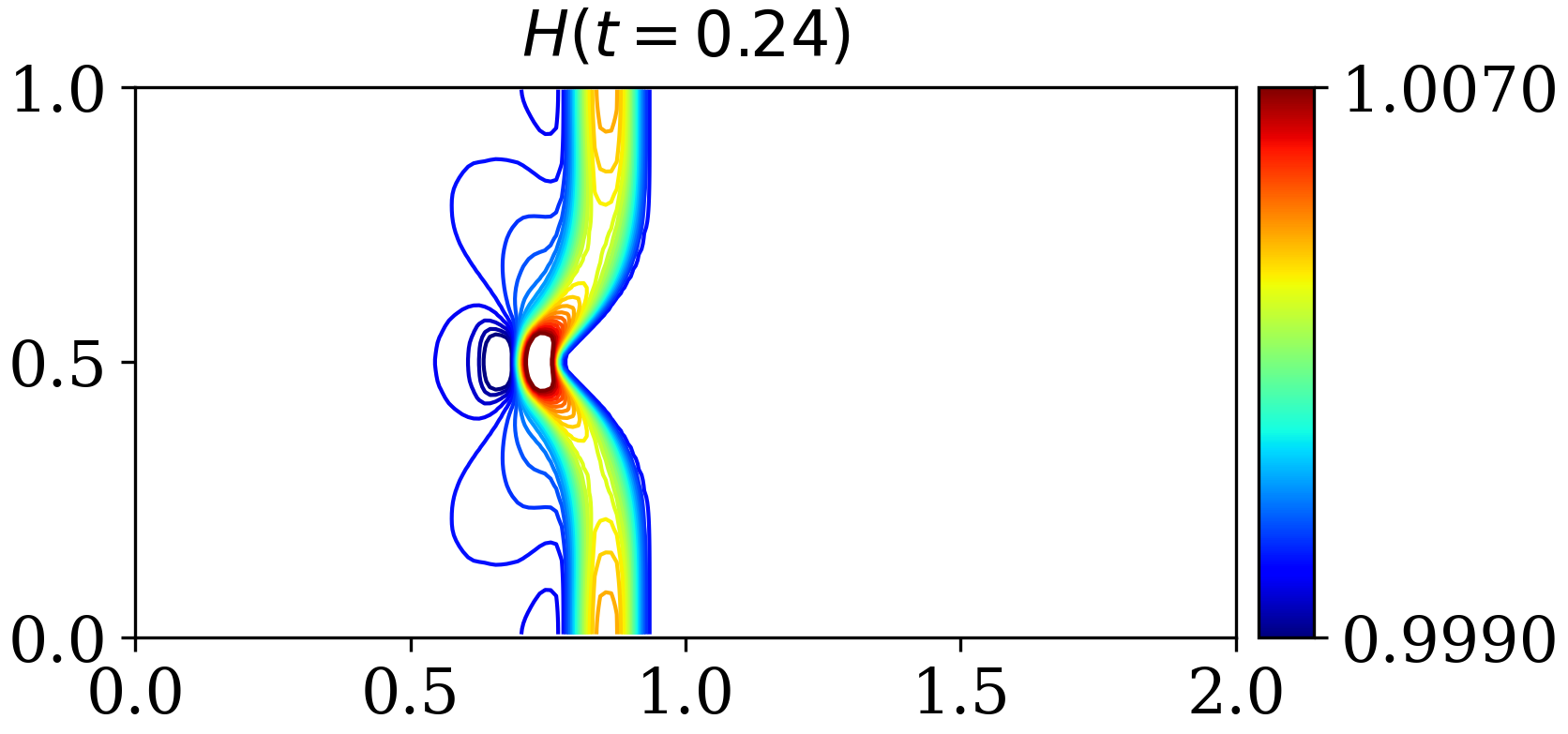}
\end{subfigure}

\vspace{0.15cm}

\begin{subfigure}[t]{0.49\textwidth}
    \centering
    \includegraphics[width=\textwidth]
    {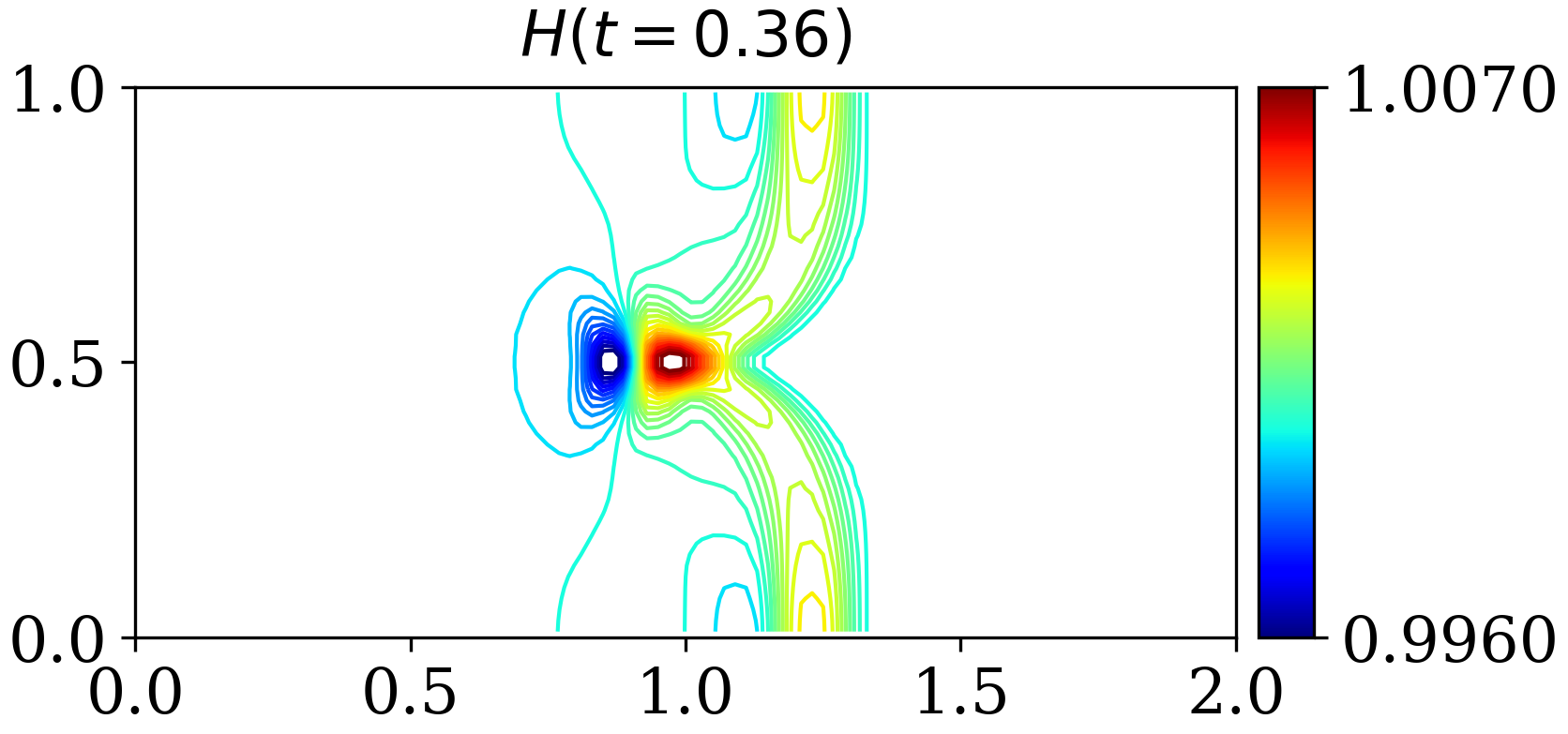}
\end{subfigure}
\hfill
\begin{subfigure}[t]{0.49\textwidth}
    \centering
    \includegraphics[width=\textwidth]
    {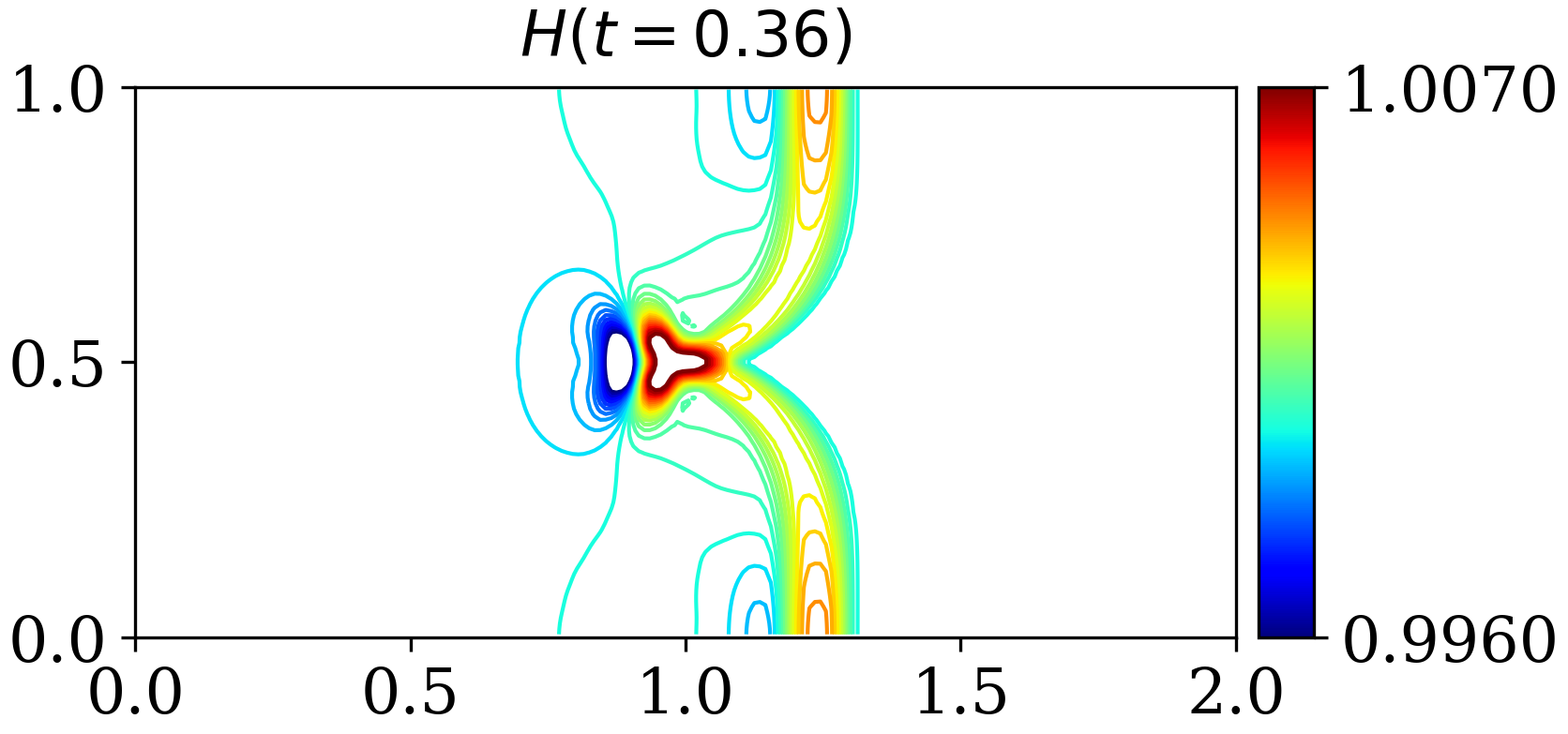}
\end{subfigure}

\vspace{0.15cm}

\begin{subfigure}[t]{0.49\textwidth}
    \centering
    \includegraphics[width=\textwidth]
    {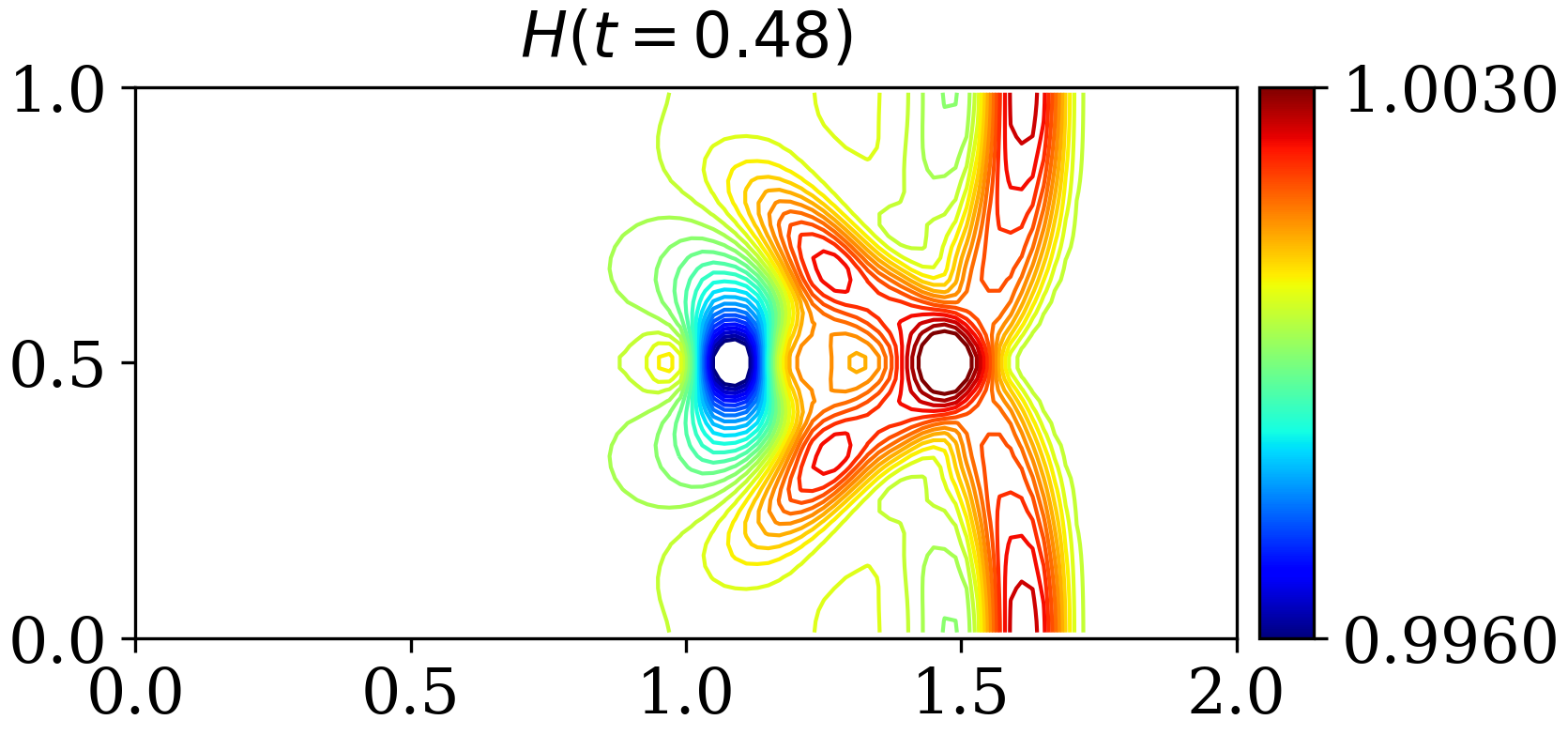}
\end{subfigure}
\hfill
\begin{subfigure}[t]{0.49\textwidth}
    \centering
    \includegraphics[width=\textwidth]
    {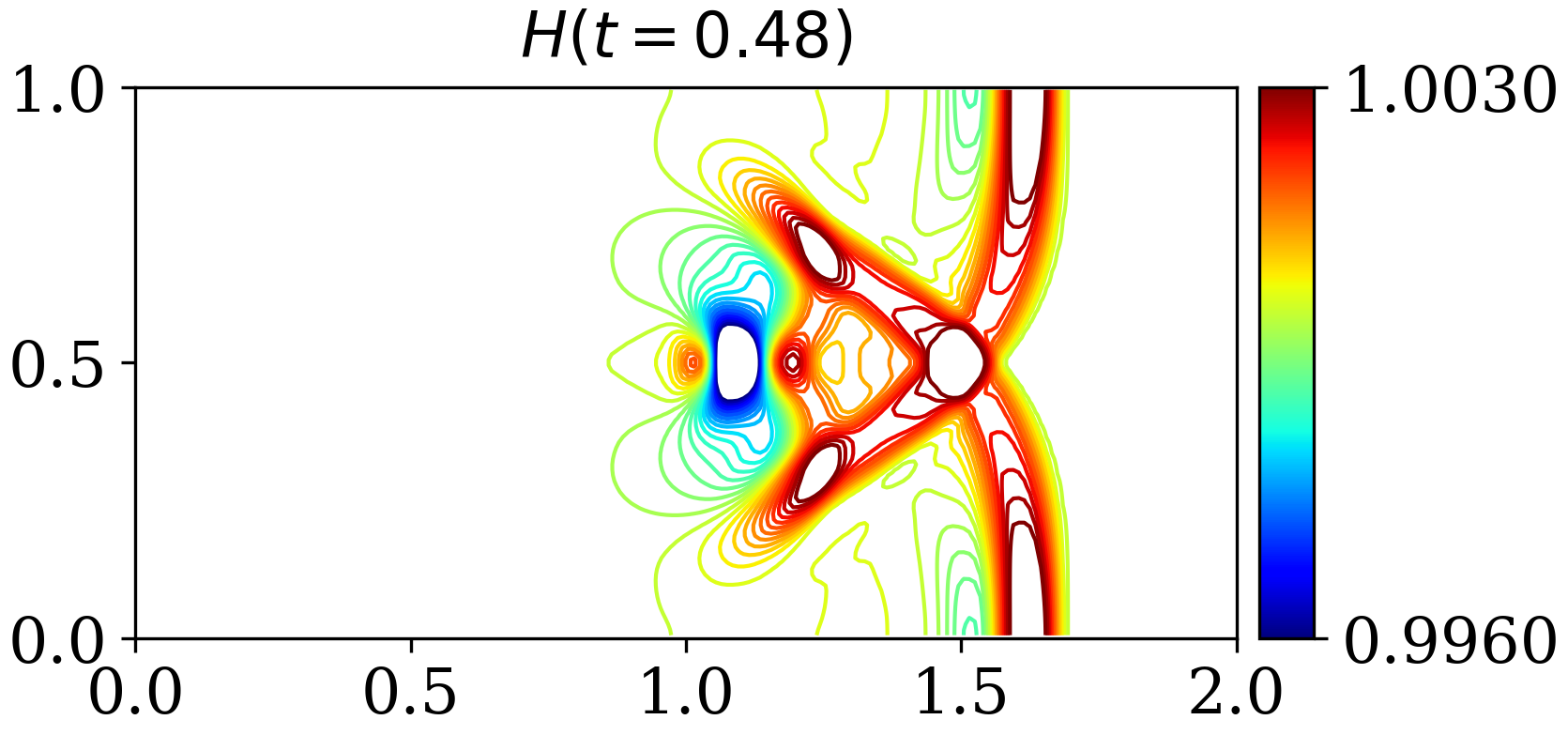}
\end{subfigure}

\caption{Example~\ref{ex:perturbation2d}.
Perturbation of a stationary solution: contours of the
free-surface elevation $H=h+z$ at different times.
Left column: $100\times50$ uniform grid;
right column: $200\times100$ uniform grid.
The rows correspond to $t=0.12$, $0.24$, $0.36$,
and $0.48$, respectively.}
\label{fig:perturbation2d}
\end{figure}
The numerical results show the propagation of the
right-going disturbance and its interaction with the
elliptical bottom hump. As the disturbance travels
over the hump, variations in the local water depth
lead to deformation of the wavefront and the development
of increasingly complex flow structures. These features
are more clearly resolved on the finer grid, while
the overall wave propagation pattern is captured on
both grids. The results demonstrate the ability of
the proposed MH--HR scheme to resolve small-amplitude
disturbances over variable bottom topography.
\end{example}
\begin{example}{Oscillating lake in a parabolic basin}
\label{ex:parabolic_lake}
As a benchmark involving moving shorelines, we consider
the oscillating lake in a parabolic basin, which admits
an analytical solution and is widely used to assess
the accuracy of numerical schemes in handling
wetting--drying processes
\cite{thacker1981,hwang2026}.

The bottom topography is prescribed by
\[
z(x,y)=h_0\frac{x^2+y^2}{a^2},
\]
where $h_0=10~\mathrm{m}$ and $a=8025.5~\mathrm{m}$.
The analytical free-surface elevation is given by
\[
H(x,y,t)
=
\max\left\{
z(x,y),
h_0\left[
1+\frac{\psi}{a^2}
\left(
2x\cos(\omega t)
-2y\sin(\omega t)
-\psi
\right)
\right]
\right\},
\]
with velocity components
\[
u(x,y,t)
=
-\psi\omega\sin(\omega t),
\qquad
v(x,y,t)
=
-\psi\omega\cos(\omega t),
\]
where
\[
\psi=\frac{a}{10},
\qquad
\omega=\frac{2\pi}{T},
\qquad
T=3600~\mathrm{s}.
\]

The water depth and free-surface elevation are given by
\[
h(x,y,t)
=
\max\!\left(H(x,y,t)-z(x,y),0\right),
\qquad
H(x,y,t)=h(x,y,t)+z(x,y).
\]
The velocities are set to zero in the dry regions.

The computational domain is
\[
\Omega=[-10^4,10^4]\times[-10^4,10^4],
\]
and is discretized using a uniform $200\times200$
Cartesian grid with
$\Delta x=\Delta y=100~\mathrm{m}$.
Reflective boundary conditions are imposed on all
four boundaries, and the solution is evolved until
$t=1800~\mathrm{s}=0.5T$.

\begin{figure}[!htbp]
\centering
\includegraphics[width=0.5\textwidth]
{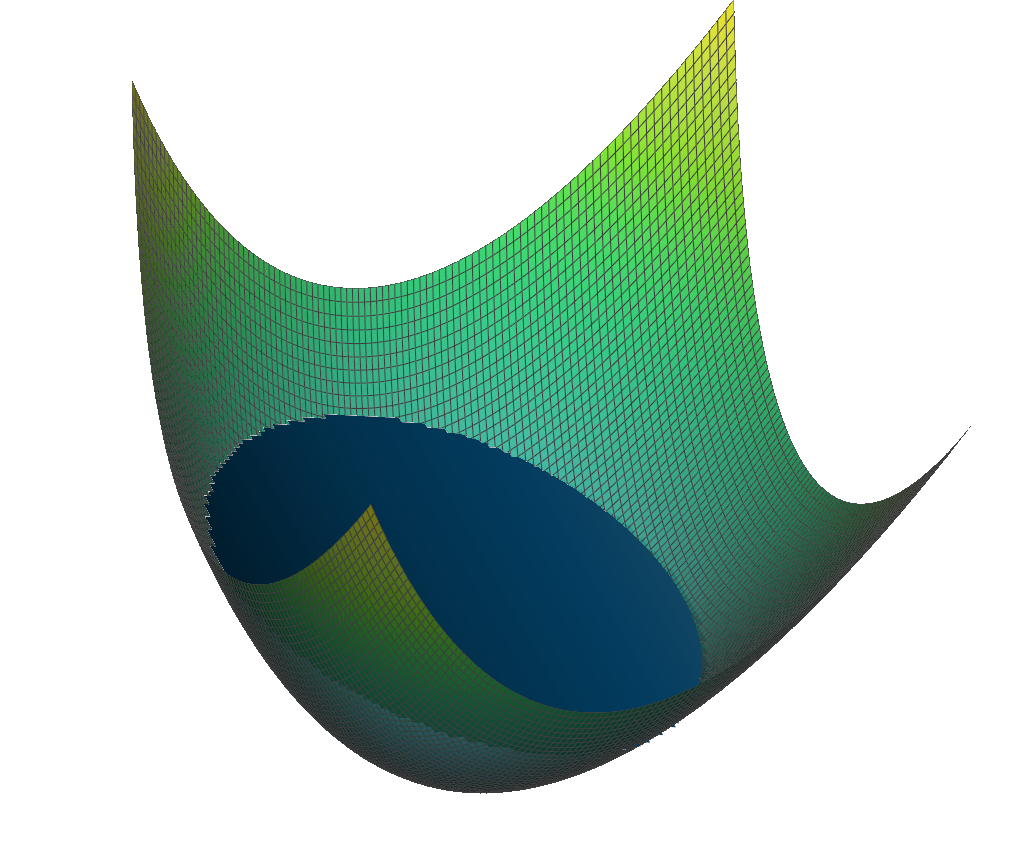}
\caption{Example~\ref{ex:parabolic_lake}.
Three-dimensional visualization of the initial
free-surface elevation and bottom topography for
the oscillating lake in a parabolic basin.}
\label{fig:olake_ic}
\end{figure}

\begin{figure}[!htbp]
\centering

\includegraphics[width=0.48\textwidth]
{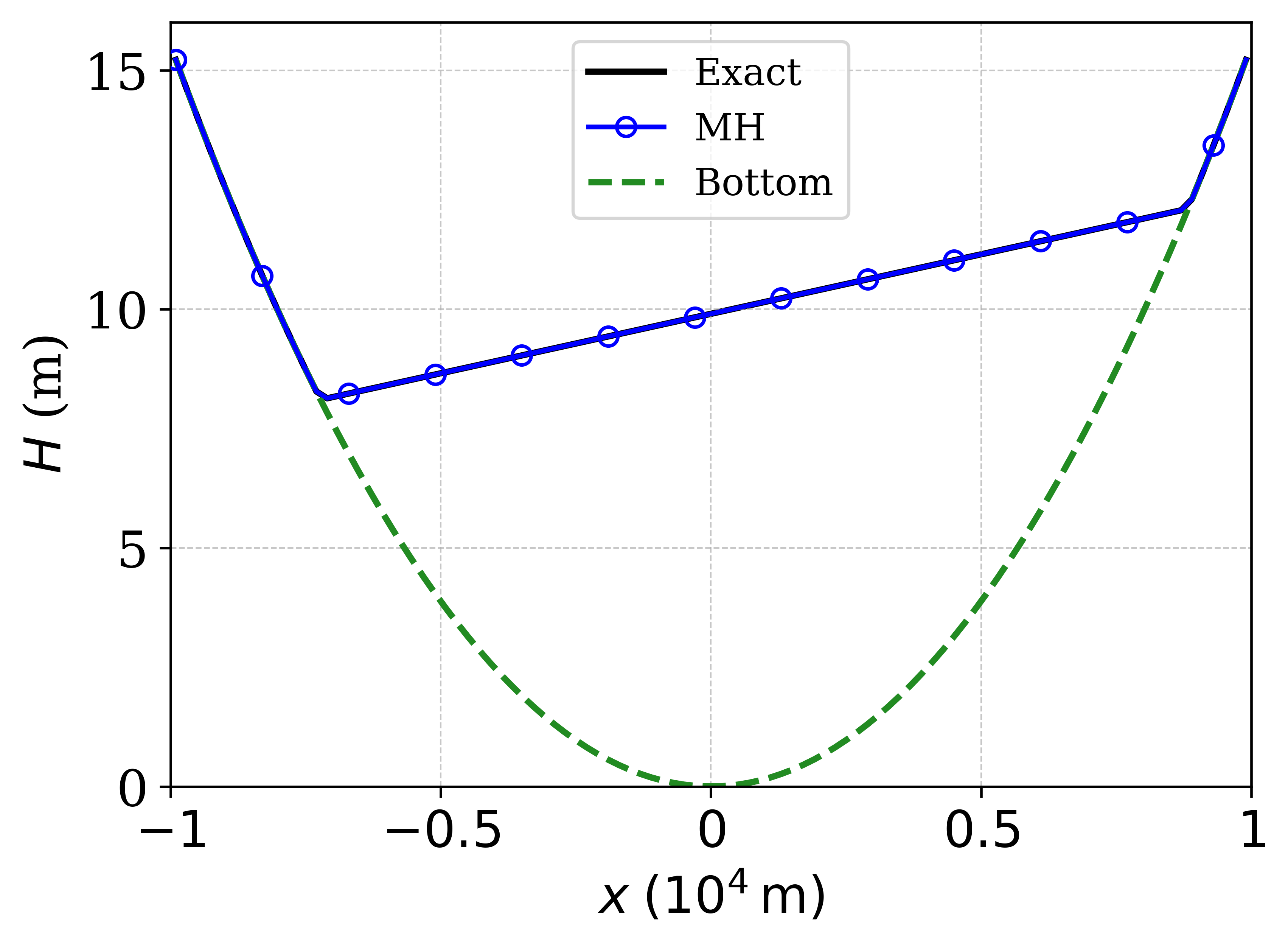}
\hfill
\includegraphics[width=0.48\textwidth]
{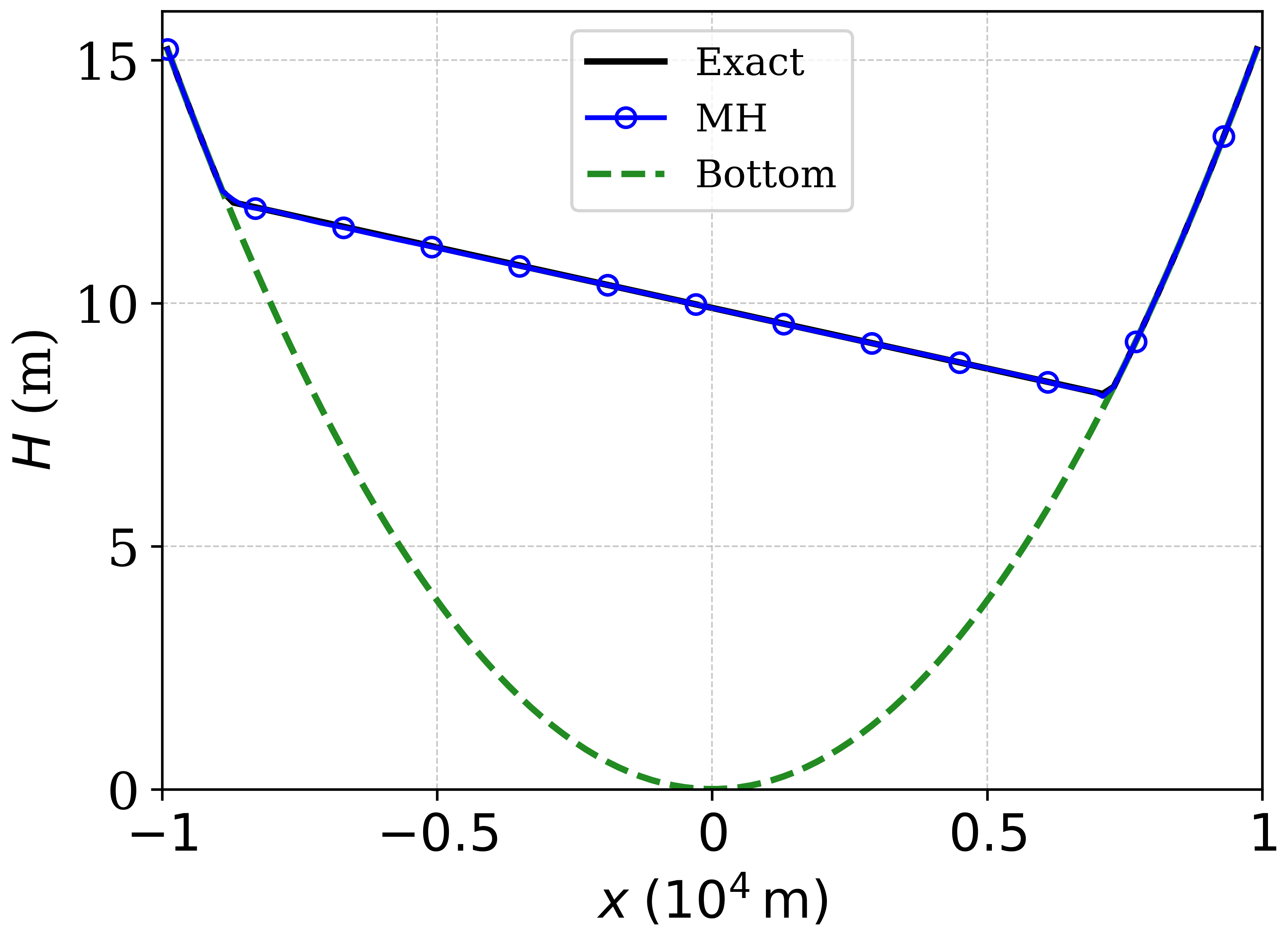}

\caption{Example~\ref{ex:parabolic_lake}.
Free-surface profiles along the centreline of the
parabolic basin at $t=0$ (left) and
$t=1800~\mathrm{s}=0.5T$ (right).}
\label{fig:olake_evolution}
\end{figure}

Figure~\ref{fig:olake_ic} illustrates the initial
configuration, in which the inclined free surface
initiates the motion of the lake within the basin.
Figure~\ref{fig:olake_evolution} compares the numerical
and analytical free-surface profiles after half a period.
The proposed MH--HR scheme accurately captures the
displacement of the lake and the associated wetting
and drying of the basin. The numerical solution remains
in good agreement with the analytical solution, without
visible spurious oscillations near the wet--dry interfaces.
Furthermore, non-negative water depths are maintained
throughout the simulation.

\end{example}
\begin{example}{Solitary wave run-up on a mild slope}
\label{ex:synolakis}

To assess the ability of the proposed scheme to capture
wave propagation, shoaling, and shoreline motion, we
consider the classical solitary-wave run-up benchmark
of Synolakis~\cite{synolakis1987,hwang2026} for both
breaking and non-breaking waves.
The computational domain is
\[
\Omega=[0,60]\times[0,5],
\]
with a planar beach of slope $1:19.85$ connected to
an offshore region of constant depth. The toe of the
slope is located at $x_{\mathrm{toe}}=22.5~\mathrm{m}$,
and the bottom topography is given by
\[
z(x)=
\begin{cases}
\dfrac{x_{\mathrm{toe}}-x}{19.85},
& x<x_{\mathrm{toe}},\\[1ex]
0,
& x\geq x_{\mathrm{toe}}.
\end{cases}
\]
The still-water depth is $h_0=1~\mathrm{m}$.
The initial solitary-wave profile is prescribed as
\[
\eta(x)
=
A\,\operatorname{sech}^{2}\!\bigl(k(x-x_0)\bigr),
\qquad
k=\sqrt{\frac{3A}{4h_0^3}},
\]
where $A$ denotes the incident wave amplitude and
the initial wave centre is located at
\[
x_0
=
x_{\mathrm{toe}}
+
\frac{1}{k}
\operatorname{arccosh}
\left(\frac{1}{\sqrt{0.05}}\right).
\]
The initial conditions are given by
\[
h(x,y,0)
=
\max\left\{h_0+\eta(x)-z(x),10^{-8}\right\},
\]
\[
u(x,y,0)
=
-\sqrt{gh_0}\frac{\eta(x)}{h_0+\eta(x)},
\qquad
v(x,y,0)=0.
\]
The negative horizontal velocity corresponds to wave
propagation towards the sloping beach.
Bottom friction is included using a Manning roughness
coefficient of $n=0.01$. The corresponding momentum
source terms are
\[
S_{f,x}
=
-gn^2u\frac{\sqrt{u^2+v^2}}{h^{1/3}},
\qquad
S_{f,y}
=
-gn^2v\frac{\sqrt{u^2+v^2}}{h^{1/3}}.
\]
These terms are treated through a separate semi-implicit
source update after the MH--HR hydrodynamic step.

The computational domain is discretized using a uniform
$300\times25$ Cartesian grid, with
$\Delta x=0.2~\mathrm{m}$ and
$\Delta y=0.2~\mathrm{m}$.
The boundary ghost cells are filled by symmetric
extension of the conservative variables and bottom
topography. The simulation is performed up to
$t=22.5~\mathrm{s}$.

We consider a non-breaking solitary wave with
$A/h_0=0.0185$ and a breaking solitary wave with
$A/h_0=0.30$. The numerical solutions are compared
with laboratory measurements at different values of
the dimensionless time
\[
t^*=t\sqrt{\frac{g}{h_0}}.
\]

For the non-breaking case, the comparison is performed
at $t^*=30,40,50,60,$ and $70$, as shown in
Figure~\ref{fig:synolakis_comparison}.

\begin{figure}[htbp]
\centering
\includegraphics[width=0.85\textwidth]
{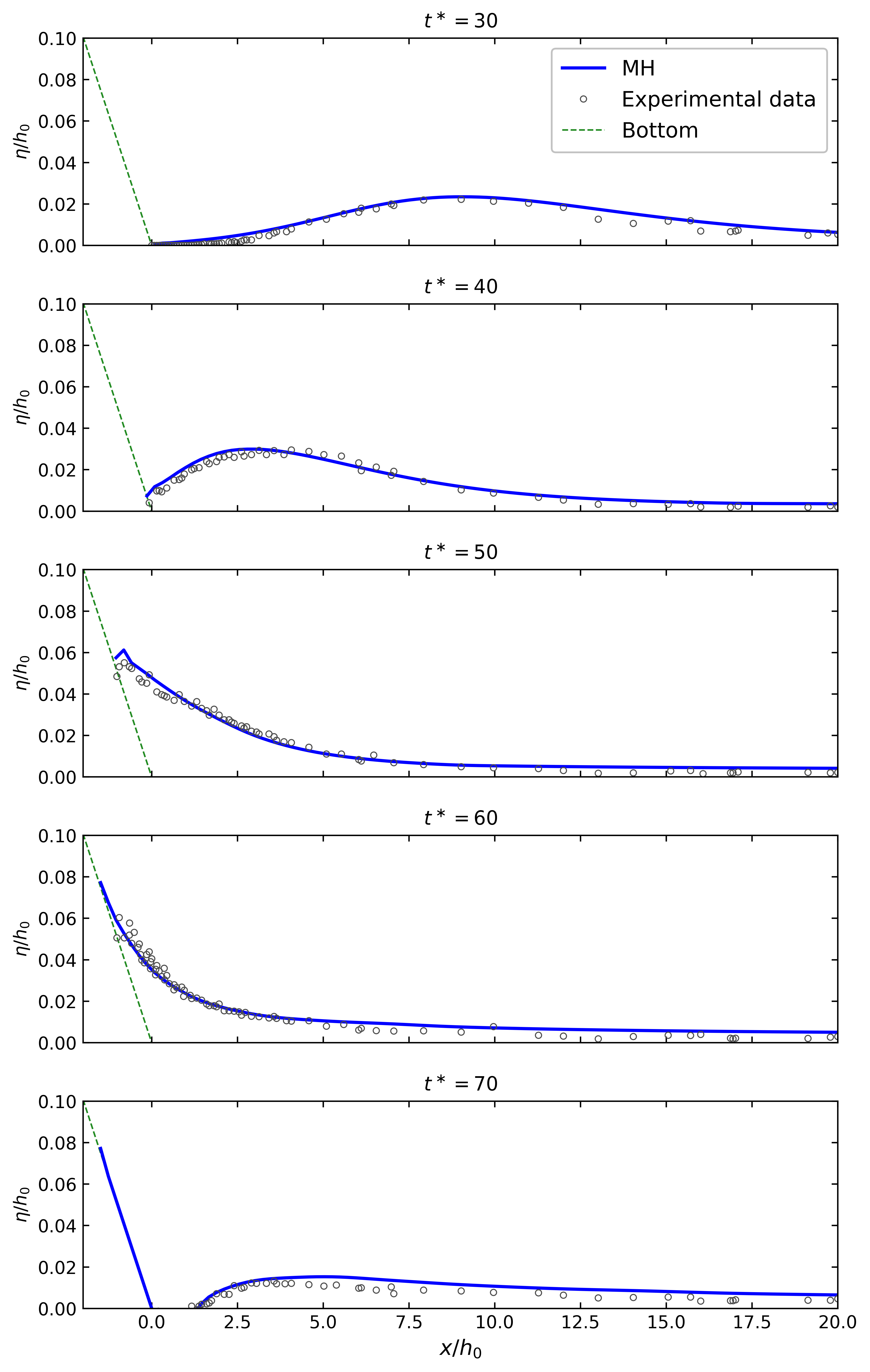}
\caption{Example~\ref{ex:synolakis}.
Comparison of the MH--HR numerical solution with
experimental measurements for the non-breaking
solitary wave with $A/h_0=0.0185$ at
$t^*=30,40,50,60,$ and $70$.
The horizontal coordinate and surface displacement
are normalized by the still-water depth $h_0$.
The green dashed line denotes the bottom topography.}
\label{fig:synolakis_comparison}
\end{figure}

For the breaking case, the corresponding comparison
at $t^*=15,20,25,$ and $30$ is presented in
Figure~\ref{fig:synolakis_H030_comparison}.

\begin{figure}[htbp]
\centering
\includegraphics[width=0.85\textwidth]
{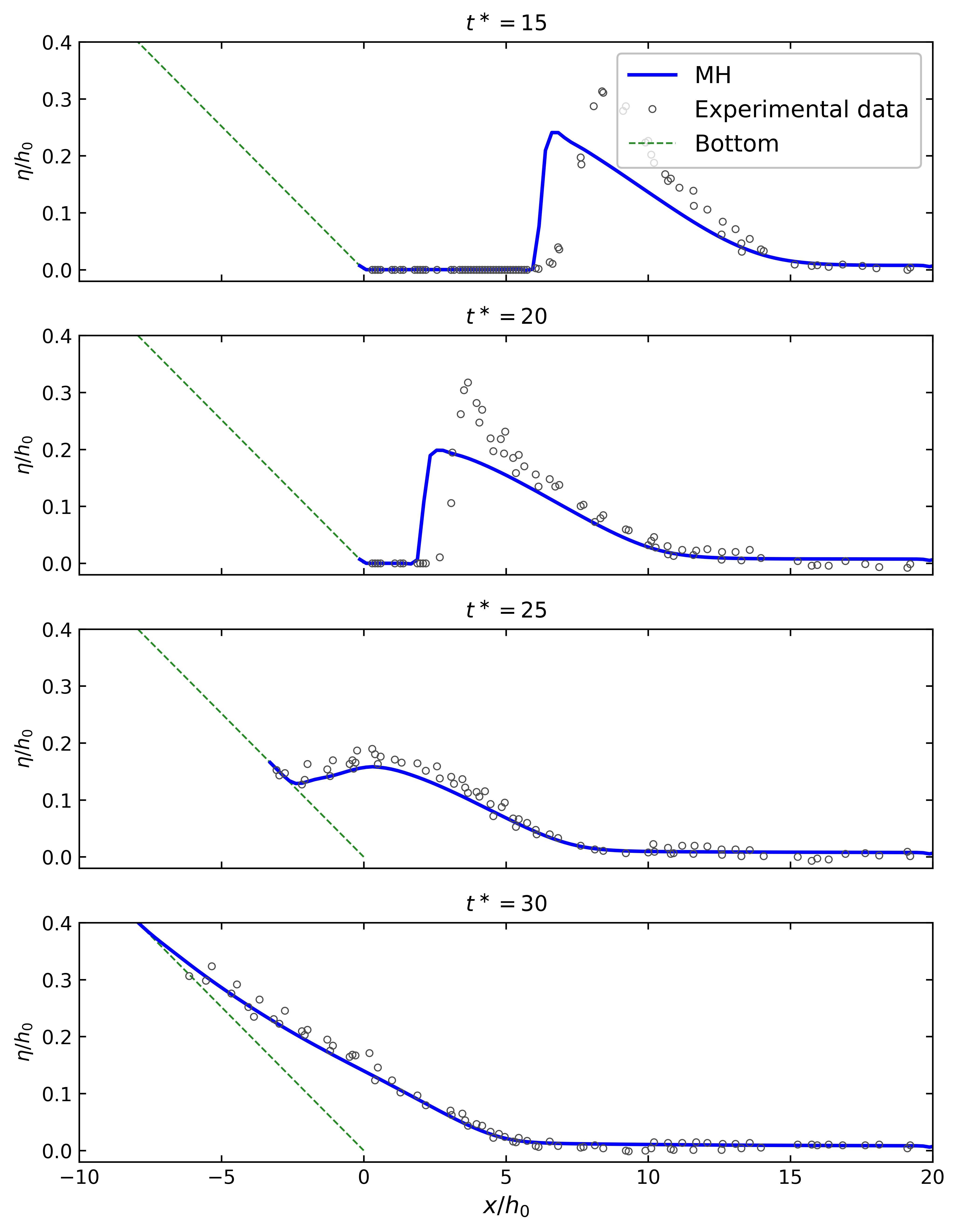}
\caption{Example~\ref{ex:synolakis}.
Comparison of the MH--HR numerical solution with
experimental measurements for the breaking solitary
wave with $A/h_0=0.30$ at $t^*=15,20,25,$ and $30$.
The horizontal coordinate and surface displacement
are normalized by the still-water depth $h_0$.
The green dashed line denotes the bottom topography.}
\label{fig:synolakis_H030_comparison}
\end{figure}

For the non-breaking case, the numerical solution
shows good agreement with the experimental measurements
throughout the comparison interval, capturing the
shoaling, run-up, and subsequent rundown of the
solitary wave. For the breaking case, the numerical
solution develops a steeper wavefront and propagates
faster than the experimental wave, exhibiting bore-like
behaviour. Similar discrepancies have been reported
in \cite{hwang2026} and are consistent with the
absence of higher-order dispersive effects in the
nonlinear shallow-water equations. Nevertheless,
the overall wave propagation and shoreline interaction
are well captured by the proposed scheme.

\end{example}

\begin{example}{Solitary wave over a conical island}
\label{ex:island}

We next consider the propagation of a solitary wave over
a conical island to assess the ability of the proposed
scheme to capture two-dimensional wave propagation and
wetting--drying over complex bathymetry.
This laboratory benchmark, introduced by Briggs
et al.~\cite{briggs1995}, has been widely used to validate
numerical models for shallow-water flows
\cite{YanTongChen2019_centralSWE,hwang2026}.
The experimental data are obtained from the benchmark
specifications of the National Tsunami Hazard Mitigation
Program (NTHMP)~\cite{NTHMP2024}.
The computational domain is
\[
\Omega=[0,25]\times[0,27.6]\ \mathrm{m},
\]
with the island centered at $(12.96,13.8)$.
The bottom topography is given by
\[
z(x,y)=
\begin{cases}
0.625, & r\leq 1.1,\\[1ex]
0.25(3.6-r), & 1.1<r\leq 3.6,\\[1ex]
0, & r>3.6,
\end{cases}
\qquad
r=\sqrt{(x-12.96)^2+(y-13.8)^2}.
\]
The still-water depth is $h_0=0.32~\mathrm{m}$,
and the incident solitary-wave amplitude is
$A=0.032~\mathrm{m}$, corresponding to $A/h_0=0.1$.
The wave is initially centered at
$(x_0,y_0)=(5,13.8)$ and propagates in the positive
$x$-direction.
The initial solitary-wave perturbation is prescribed as
\[
\eta(x)
=
A\,\operatorname{sech}^{2}\!\bigl(k(x-x_0)\bigr),
\qquad
k=\sqrt{\frac{3A}{4h_0^3}}.
\]
The corresponding initial conditions are
\[
h(x,y,0)
=
\max\left\{h_0+\eta(x)-z(x,y),10^{-8}\right\},
\]
\[
u(x,y,0)
=
\sqrt{g(h_0+\eta(x))}
\frac{\eta(x)}{h_0+\eta(x)},
\qquad
v(x,y,0)=0.
\]
Bed friction is included using a Manning roughness
coefficient of $n=0.016$, with the same semi-implicit
source treatment as in Example~\ref{ex:synolakis}.
The computational domain is discretized using a uniform
$200\times200$ Cartesian grid, with
$\Delta x=0.125~\mathrm{m}$ and
$\Delta y=0.138~\mathrm{m}$.
Transmissive boundary conditions are imposed on all four
boundaries by constant extrapolation of the conservative
variables and bottom topography.
The simulation is performed up to $t=20~\mathrm{s}$.
\begin{figure}[!htbp]
\centering

\begin{subfigure}{0.31\textwidth}
\centering
\includegraphics[width=\linewidth]
{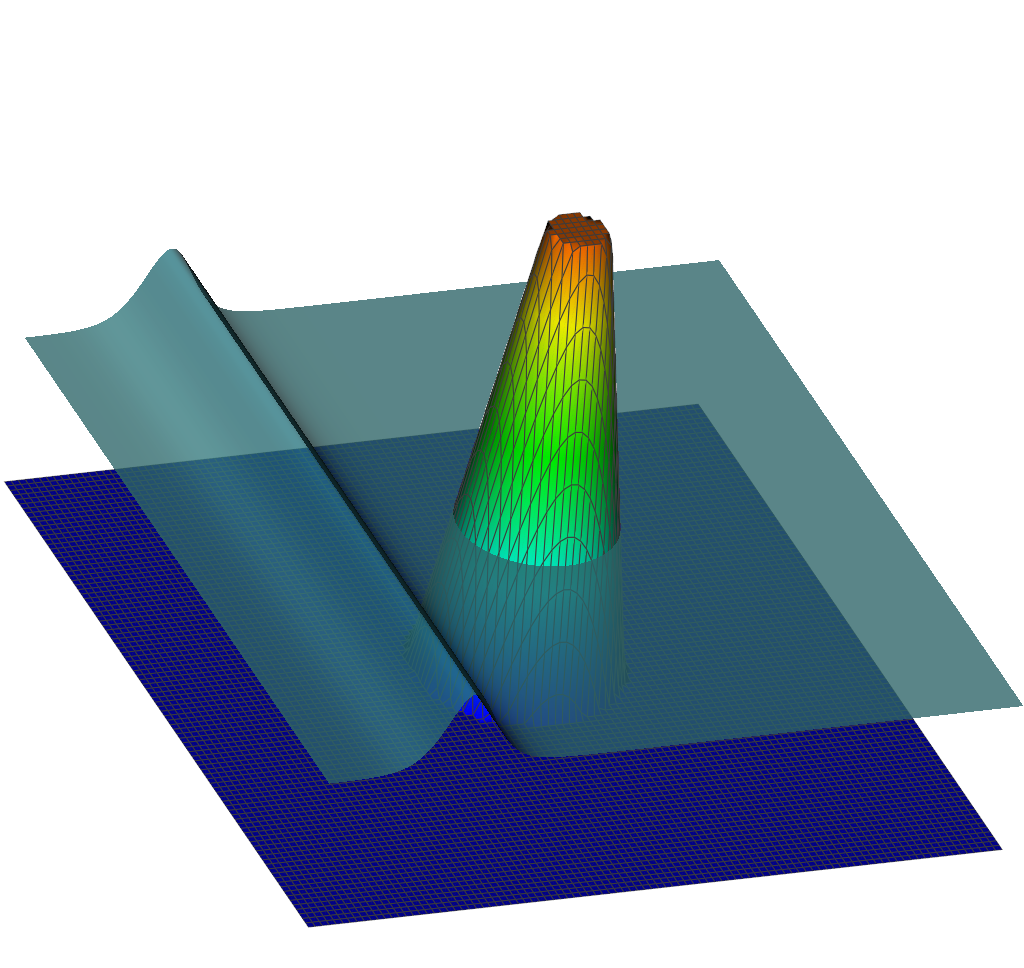}
\caption{$t=0$ s}
\end{subfigure}
\hfill
\begin{subfigure}{0.31\textwidth}
\centering
\includegraphics[width=\linewidth]
{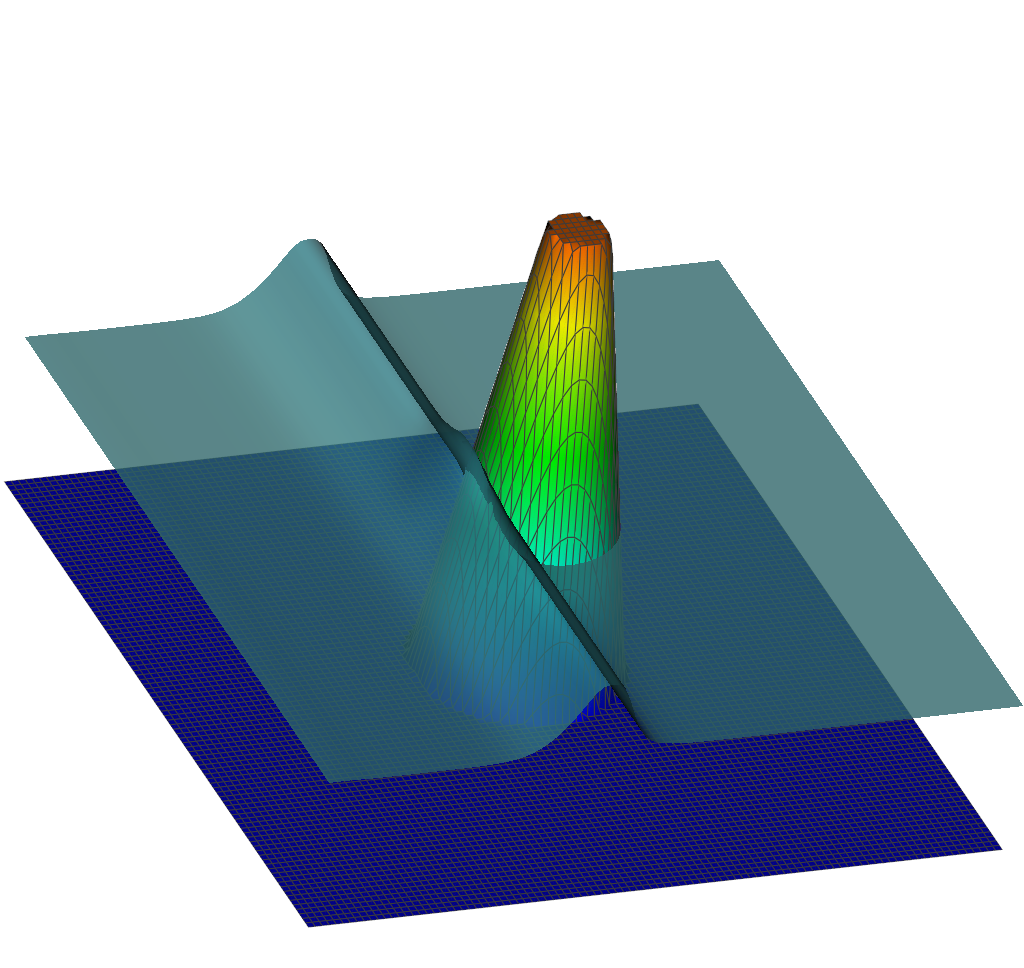}
\caption{$t=2$ s}
\end{subfigure}
\hfill
\begin{subfigure}{0.31\textwidth}
\centering
\includegraphics[width=\linewidth]
{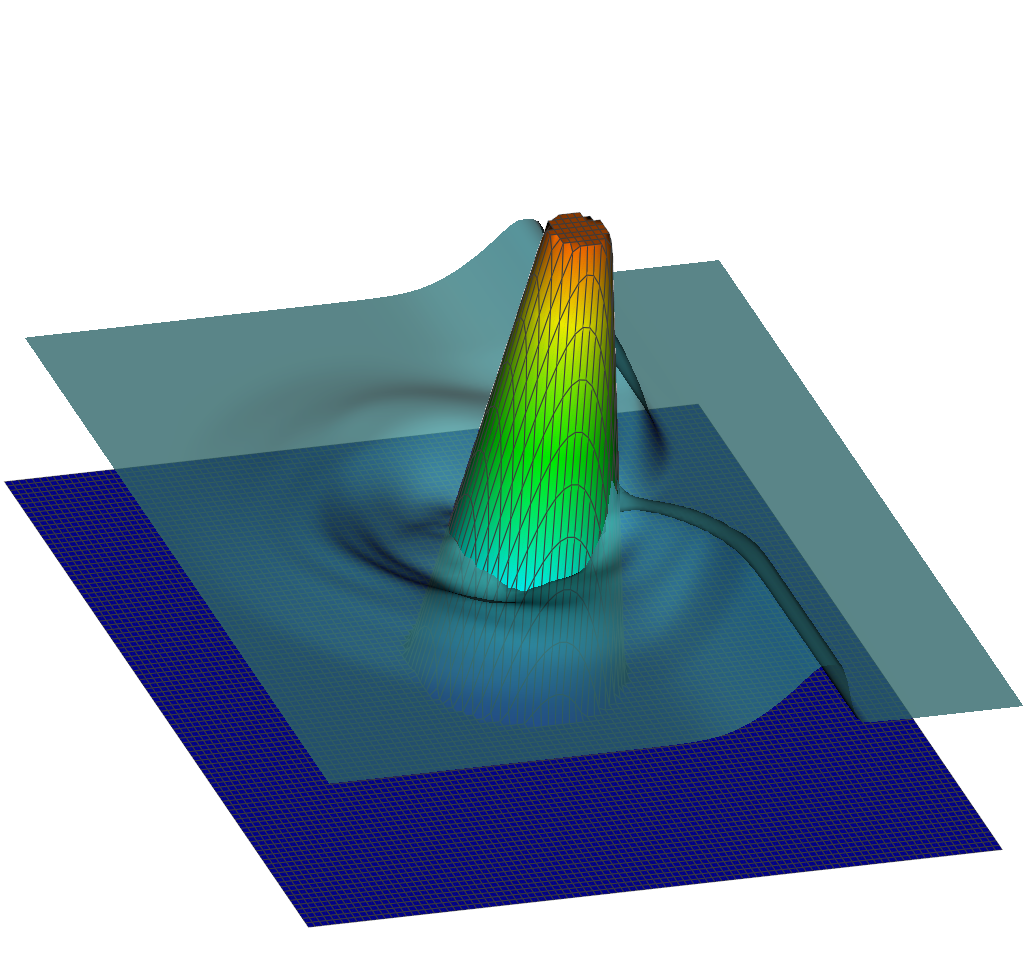}
\caption{$t=6$ s}
\end{subfigure}

\vspace{0.05cm}

\begin{subfigure}{0.31\textwidth}
\centering
\includegraphics[width=\linewidth]
{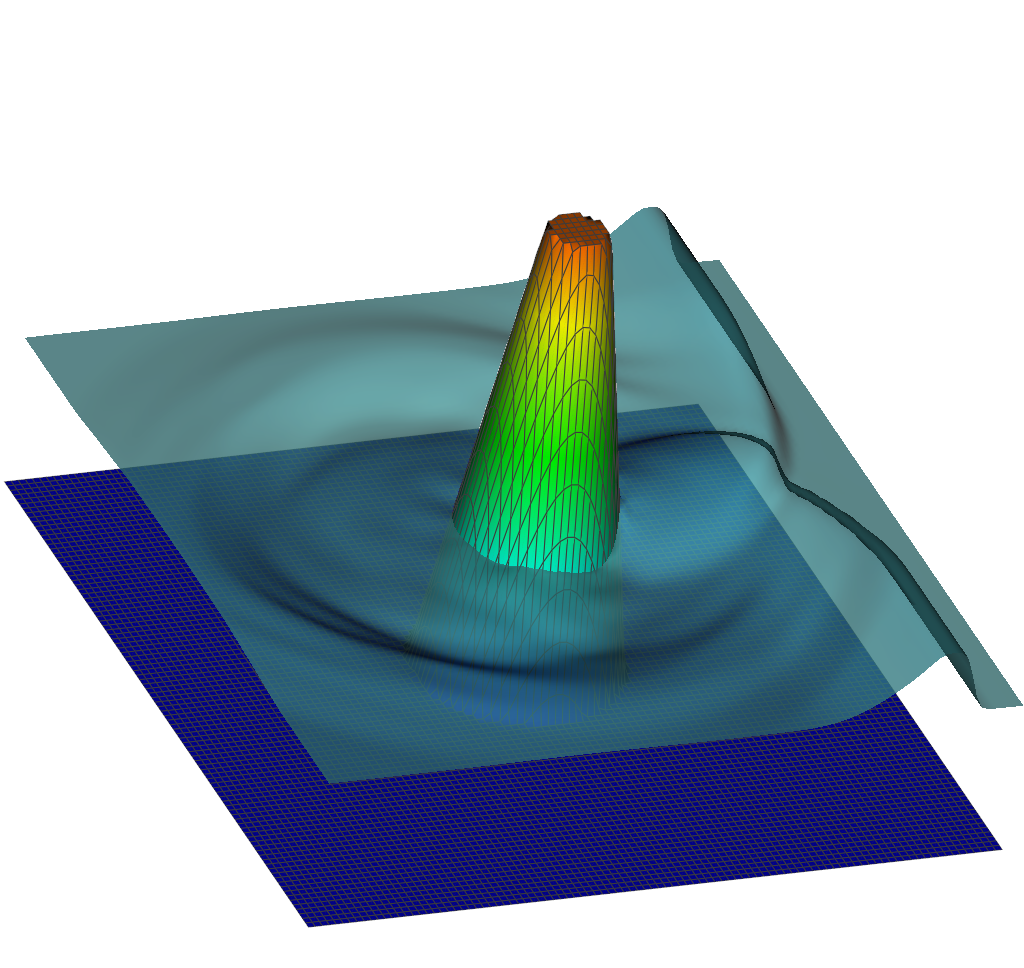}
\caption{$t=10$ s}
\end{subfigure}
\hfill
\begin{subfigure}{0.31\textwidth}
\centering
\includegraphics[width=\linewidth]
{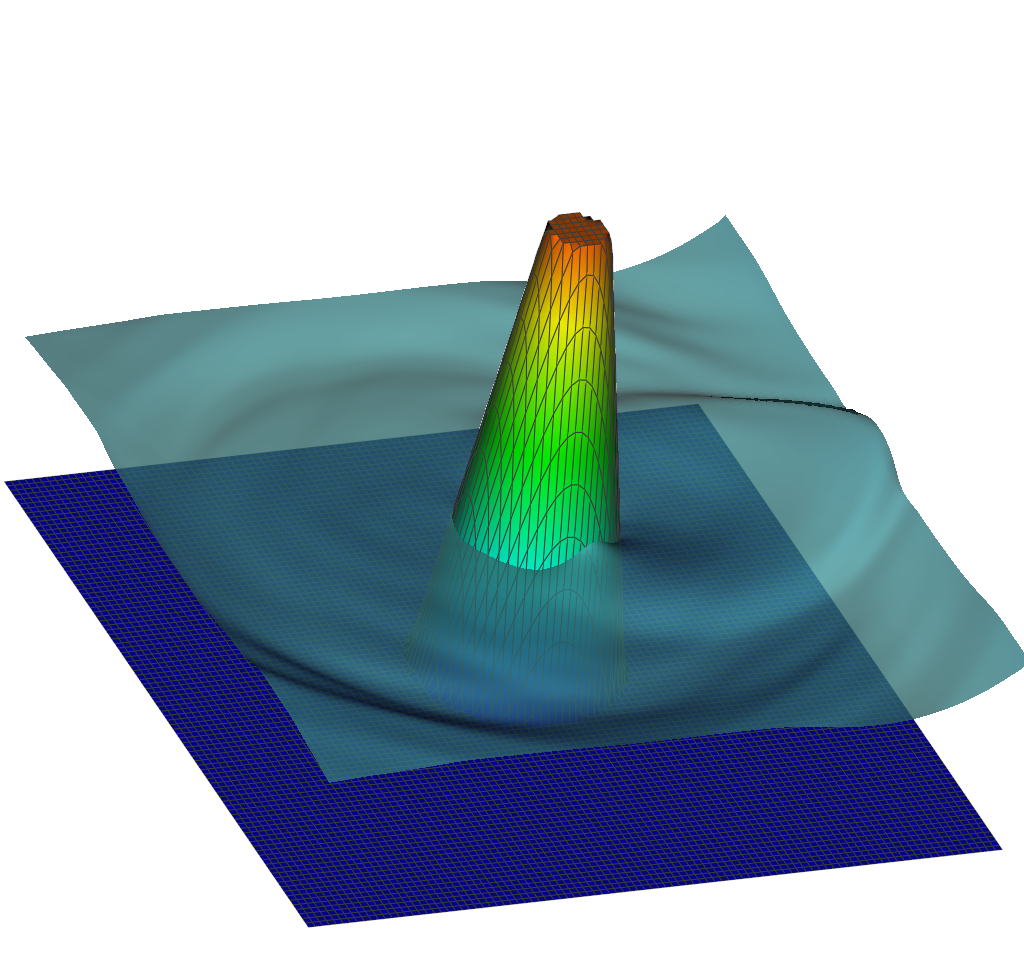}
\caption{$t=12$ s}
\end{subfigure}
\hfill
\begin{subfigure}{0.31\textwidth}
\centering
\includegraphics[width=\linewidth]
{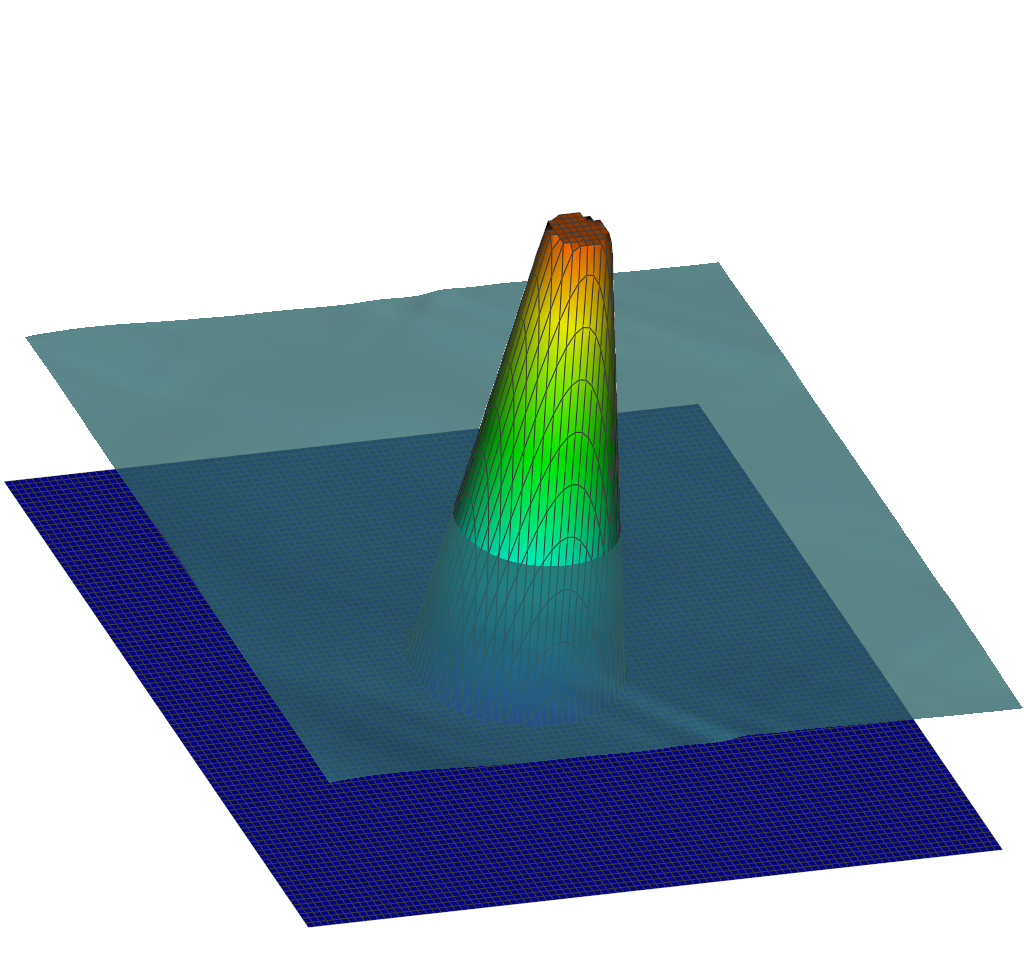}
\caption{$t=20$ s}
\end{subfigure}

\caption{Example~\ref{ex:island}.
Evolution of the free surface during the propagation
of a solitary wave over a conical island, computed
using the MH--HR scheme on a $200\times200$ grid.}
\label{fig:island_runup}
\end{figure}

Figure~\ref{fig:island_runup} illustrates the interaction
between the incident solitary wave and the conical island.
As the wave encounters the island, it undergoes shoaling
and run-up before splitting around the obstacle.
The resulting wavefronts interact in the downstream
region, producing a complex two-dimensional flow with
moving wet--dry interfaces along the island boundary.

\begin{figure}[!htbp]
\centering
\includegraphics[width=0.9\textwidth]
{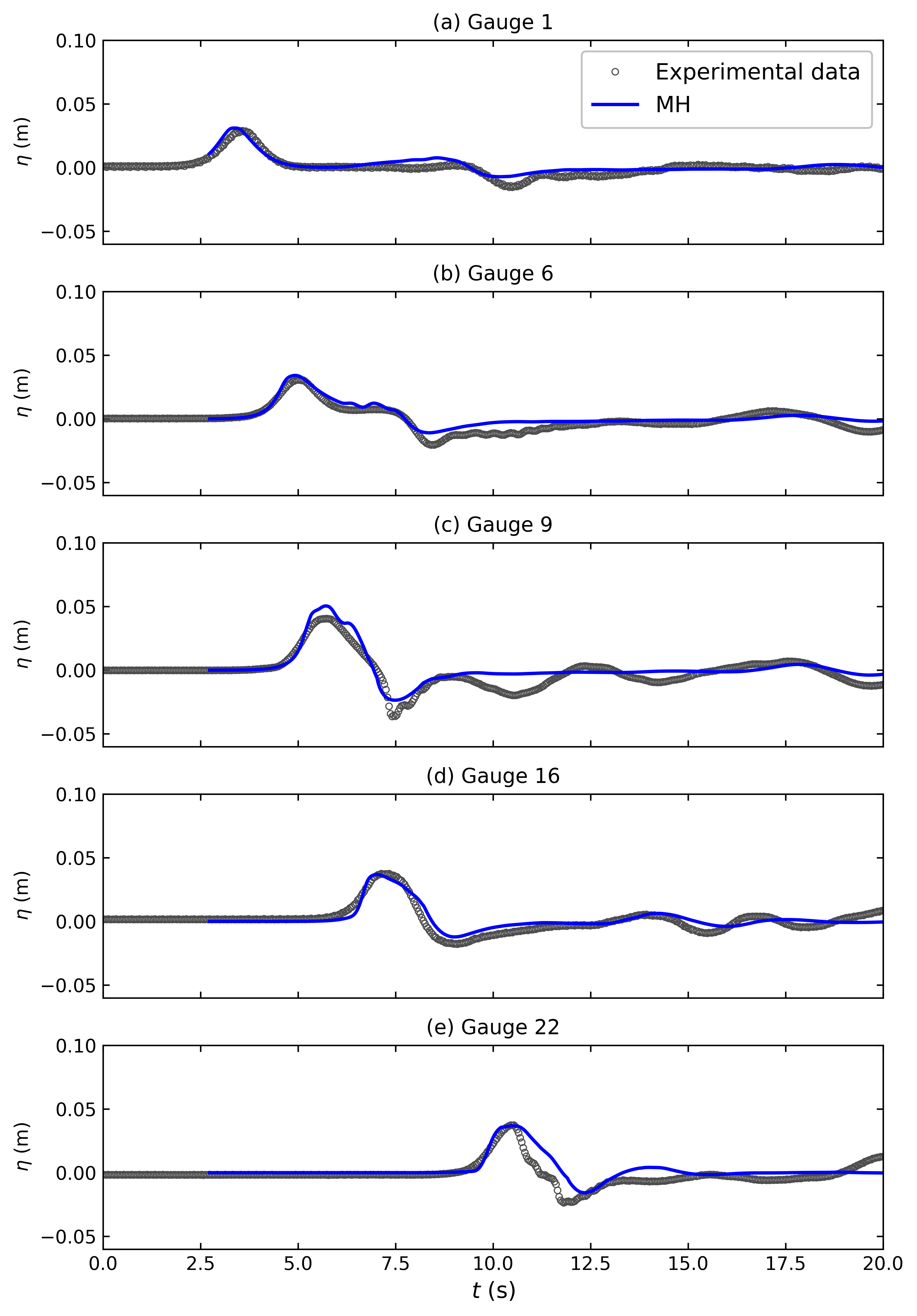}
\caption{Example~\ref{ex:island}.
Comparison of the computed free-surface displacements
with the laboratory measurements of Briggs et al.\
at gauges 1, 6, 9, 16, and 22.
Symbols denote the experimental data, while solid
lines represent the MH--HR numerical solution.}
\label{fig:island_gauges}
\end{figure}

Figure~\ref{fig:island_gauges} compares the computed
free-surface displacements with the experimental
measurements at five gauge locations.
The numerical solution reproduces the arrival times
and peak amplitudes of the leading wave with good
agreement. Some discrepancies are observed in the
subsequent wave structures, particularly at gauge 22
in the lee region of the island. These may be partly
attributed to the absence of dispersive effects in the
nonlinear shallow-water equations, since the experimental
wave conditions are dispersive \cite{hwang2026}.
Overall, the results demonstrate the ability of the
proposed MH--HR scheme to capture solitary-wave
interaction with complex bathymetry and the associated
wetting--drying processes.

\end{example}
\subsection{Accuracy and computational efficiency tests}

\begin{example}{Smooth accuracy test}
\label{ex:2d_accuracy}

The accuracy of the proposed MH--HR scheme is assessed
using a smooth two-dimensional test problem considered in
\cite{Li2017,wen2020entropy,YanTongChen2019_centralSWE}.
The initial conditions are prescribed as
\[
h(x,y,0)
=
10+\exp\!\left(\sin(2\pi x)\right)\cos(2\pi y),
\]
\[
hu(x,y,0)
=
\sin\!\left(\cos(2\pi x)\right)\sin(2\pi y),
\]
and
\[
hv(x,y,0)
=
\cos(2\pi x)\cos\!\left(\sin(2\pi y)\right).
\]
The bottom topography is given by
\[
z(x,y)=\sin(2\pi x)+\cos(2\pi y).
\]

The computational domain is $\Omega=[0,1]\times[0,1]$,
with periodic boundary conditions imposed in both
spatial directions. The solution is evolved to the
final time $t=0.05$, at which it remains smooth.
Since an exact solution is not available, a numerical
solution computed using a fifth-order finite-difference
WENO scheme coupled with a third-order SSP Runge--Kutta
time discretization on an $800\times800$ uniform mesh
is taken as the reference solution.

The refinement study is performed on uniform meshes of
$25\times25$, $50\times50$, $100\times100$, $200\times200$,
and $400\times400$ cells. The experimental orders of
convergence are calculated from the numerical errors
in the $L^1$, $L^2$, and $L^\infty$ norms for the conserved
variables $h$, $hu$, and $hv$.
The observed convergence orders of the MH and RK2
schemes are presented in Tables~\ref{tab:accuracy_orders}
and~\ref{tab:accuracy_orders_rk2}, respectively.

\begin{table}[!htbp]
\centering
\caption{Example~\ref{ex:2d_accuracy}.
Observed convergence orders of the MH scheme
for the smooth accuracy test at $t=0.05$.}
\label{tab:accuracy_orders}

\setlength{\tabcolsep}{5pt}
\renewcommand{\arraystretch}{1.2}

\begin{tabular}{c ccc ccc ccc}
\toprule
\multirow{2}{*}{Mesh}
& \multicolumn{3}{c}{$h$}
& \multicolumn{3}{c}{$hu$}
& \multicolumn{3}{c}{$hv$}
\\

\cmidrule(lr){2-4}
\cmidrule(lr){5-7}
\cmidrule(lr){8-10}

& $L^1$ & $L^2$ & $L^\infty$
& $L^1$ & $L^2$ & $L^\infty$
& $L^1$ & $L^2$ & $L^\infty$
\\
\midrule

$25\times25$
& -- & -- & --
& -- & -- & --
& -- & -- & --
\\

$50\times50$
& 1.98 & 1.76 & 1.20
& 2.34 & 2.25 & 1.93
& 1.97 & 1.81 & 1.33
\\

$100\times100$
& 2.14 & 2.06 & 1.71
& 2.15 & 2.15 & 2.10
& 2.21 & 2.10 & 1.77
\\

$200\times200$
& 2.14 & 2.19 & 2.03
& 2.14 & 2.14 & 1.89
& 2.16 & 2.18 & 1.94
\\

$400\times400$
& 2.17 & 2.27 & 2.24
& 2.17 & 2.15 & 1.63
& 2.27 & 2.30 & 2.24
\\

\bottomrule
\end{tabular}
\end{table}

\begin{table}[!htbp]
\centering
\caption{Example~\ref{ex:2d_accuracy}.
Observed convergence orders of the RK2 scheme
for the smooth accuracy test at $t=0.05$.}
\label{tab:accuracy_orders_rk2}

\setlength{\tabcolsep}{5pt}
\renewcommand{\arraystretch}{1.2}

\begin{tabular}{c ccc ccc ccc}
\toprule
\multirow{2}{*}{Mesh}
& \multicolumn{3}{c}{$h$}
& \multicolumn{3}{c}{$hu$}
& \multicolumn{3}{c}{$hv$}
\\

\cmidrule(lr){2-4}
\cmidrule(lr){5-7}
\cmidrule(lr){8-10}

& $L^1$ & $L^2$ & $L^\infty$
& $L^1$ & $L^2$ & $L^\infty$
& $L^1$ & $L^2$ & $L^\infty$
\\
\midrule

$25\times25$
& -- & -- & --
& -- & -- & --
& -- & -- & --
\\

$50\times50$
& 1.84 & 1.66 & 1.24
& 2.05 & 2.05 & 2.16
& 2.00 & 1.74 & 1.23
\\

$100\times100$
& 1.91 & 1.83 & 1.49
& 2.01 & 2.02 & 2.04
& 1.98 & 1.86 & 1.48
\\

$200\times200$
& 1.98 & 1.95 & 1.79
& 2.04 & 2.03 & 2.03
& 1.99 & 1.94 & 1.77
\\

$400\times400$
& 1.97 & 1.98 & 1.95
& 2.04 & 2.03 & 2.10
& 2.02 & 1.99 & 1.95
\\

\bottomrule
\end{tabular}
\end{table}

As in the one-dimensional accuracy test, both schemes
exhibit approximately second-order convergence in the
$L^1$ and $L^2$ norms. The convergence rates in the
$L^\infty$ norm generally approach second order under
mesh refinement. The observed orders on the finest mesh
may be influenced by the finite resolution of the
reference solution. The MH scheme produces smaller
errors in all three norms at every tested resolution
for all conserved variables.

\end{example}

\begin{example}{Computational efficiency}
\label{ex:2d_efficiency}

The computational efficiency of the proposed MH--HR
scheme is compared with that of the MUSCL--SSP-RK2
scheme for the smooth problem considered in
Example~\ref{ex:2d_accuracy}.
Both schemes employ the same mesh resolutions, spatial
reconstruction, numerical flux, hydrostatic reconstruction,
source-term discretization, and CFL number.
The errors are evaluated against the same reference
solution, and the CPU times are measured using the
computational setup and timing procedure of the
one-dimensional efficiency study.
Figure~\ref{fig:accuracy_efficiency} presents the
$L_1$ errors in $h$, $hu$, and $hv$ as functions of
CPU time on logarithmic scales.

\begin{figure}[!htbp]
\centering

\begin{subfigure}[b]{0.32\textwidth}
    \centering
    \includegraphics[width=\textwidth]
    {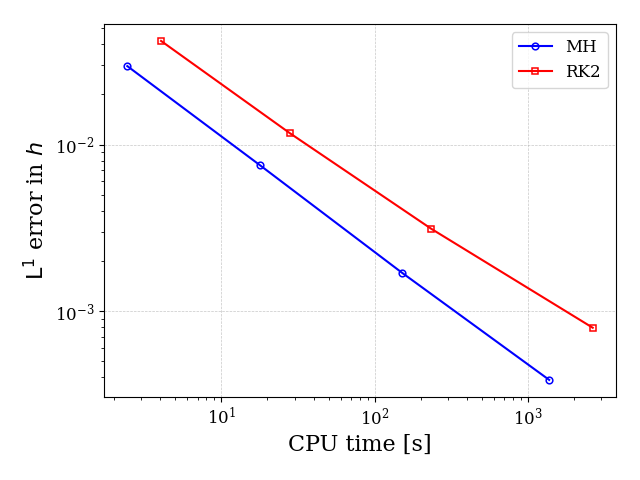}
    \caption{$h$}
    \label{fig:accuracy_cpu_h}
\end{subfigure}
\hfill
\begin{subfigure}[b]{0.32\textwidth}
    \centering
    \includegraphics[width=\textwidth]
    {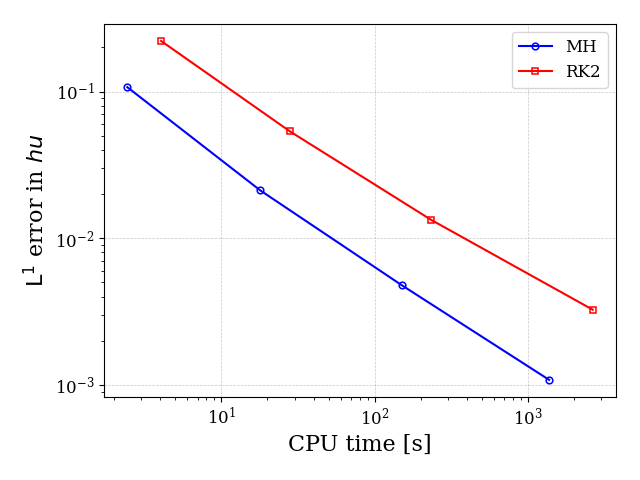}
    \caption{$hu$}
    \label{fig:accuracy_cpu_hu}
\end{subfigure}
\hfill
\begin{subfigure}[b]{0.32\textwidth}
    \centering
    \includegraphics[width=\textwidth]
    {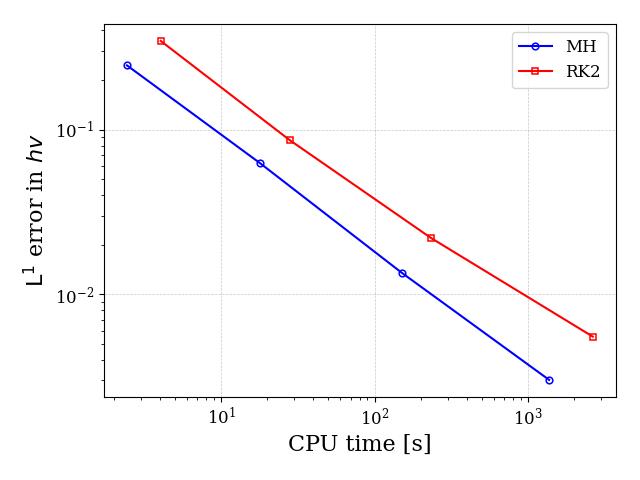}
    \caption{$hv$}
    \label{fig:accuracy_cpu_hv}
\end{subfigure}

\caption{Example~\ref{ex:2d_efficiency}.
Comparison of computational efficiency of the MH and
SSP-RK2 schemes for the smooth accuracy test at $t=0.05$:
$L_1$ errors in (a) $h$, (b) $hu$, and (c) $hv$
versus CPU time.}
\label{fig:accuracy_efficiency}
\end{figure}

The MH--HR scheme achieves smaller errors
relative to the reference solution while requiring less
CPU time, demonstrating that the computational advantage
of the MUSCL--Hancock approach is retained in the
two-dimensional formulation.

\end{example}

\section{Conclusion}
\label{sec:conclusion}

In this work, we propose a second-order finite volume framework
for the shallow water equations based on the MUSCL--Hancock
predictor--corrector method combined with hydrostatic
reconstruction on two-dimensional
Cartesian grids. Theoretical analysis establishes the lake-at-rest
well-balanced property, positivity preservation under
the prescribed time-step restrictions, and formal
second-order consistency in smooth, strictly wet regions.
The performance of the scheme was assessed through a
comprehensive collection of one- and two-dimensional benchmark
problems involving lake-at-rest equilibria, smooth wave
propagation, dam-break flows, wetting--drying processes,
solitary-wave run-up, and wave interaction with complex
bathymetry. The numerical results demonstrate that the proposed
method accurately preserves equilibrium solutions, captures
rarefaction waves while controlling spurious oscillations,
and remains robust in the presence of moving wet--dry
interfaces. Good agreement with analytical solutions,
laboratory measurements, and standard benchmark results
further supports the accuracy and reliability of the proposed
framework.
The comparison with the second-order MUSCL--SSP-RK2
formulation shows that the proposed MH--HR scheme achieves comparable or better accuracy while requiring
only a single Riemann solve per interface per time step, compared with two for
SSP-RK2. Consequently, the proposed method reduces computational
cost for the tested cases while maintaining comparable
accuracy and robustness.
Overall, the theoretical properties and numerical results
indicate that the proposed MH--HR framework provides an
accurate, robust, and computationally efficient approach
for simulating shallow water flows over complex bathymetry
involving wetting--drying phenomena. The well-balanced property
of the present formulation is restricted to lake-at-rest
equilibria, and the reconstruction locally reduces to first
order near wet--dry interfaces. Bed friction, included in
the solitary-wave benchmarks, is treated through a separate
source update and is not covered by the present theoretical
analysis.
Future work will focus on extending the present framework
to preserve more general steady states, incorporating
adaptive mesh refinement and higher-order reconstruction
techniques, and considering more general shallow water
models involving Coriolis effects and dispersive terms.
\bibliographystyle{siam}
\bibliography{ref}
\end{document}